\pdfoutput=1
\documentclass[12pt,a4paper]{article}
\usepackage[T1]{fontenc}
\usepackage{amsmath,amssymb,amsthm,mathtools}
\usepackage[sc]{mathpazo}
\usepackage[left=27mm,right=27mm,top=25mm,bottom=27mm,
  headheight=15pt,headsep=8mm,footskip=12mm]{geometry}
\usepackage{microtype}
\usepackage{xcolor}
\usepackage{enumitem}
\usepackage{titlesec,fancyhdr,needspace,etoolbox}
\usepackage{xurl}
\usepackage[hidelinks]{hyperref}
\usepackage{bookmark}
\hypersetup{pdftitle={Varying-prime rigidity for p-adic exponentials and abelian formal groups},pdfauthor={Ali Bleybel}}
\makeatletter
\renewcommand{\l@section}{\@dottedtocline{1}{0em}{2em}}
\makeatother

\allowdisplaybreaks[2]
\setlist[enumerate]{leftmargin=*,itemsep=4pt,topsep=6pt}
\newif\ifappendixpart
\apptocmd{\appendix}{\appendixparttrue}{}{}
\titleformat{\section}{\normalfont\Large\bfseries}
  {\ifappendixpart Appendix~\fi\thesection.}{0.6em}{}
\titleformat{\subsection}{\normalfont\normalsize\bfseries}
  {\thesubsection.}{0.6em}{}
\titlespacing*{\section}{0pt}{2.0\baselineskip}{0.7\baselineskip}
\titlespacing*{\subsection}{0pt}{1.2\baselineskip}{0.35\baselineskip}
\fancypagestyle{plain}{\fancyhf{}\fancyfoot[C]{\small\thepage}}

\newtheoremstyle{spacious}{10pt}{10pt}{\itshape}{0pt}
  {\bfseries}{.}{\newline}{}
\newtheoremstyle{spaciousdefinition}{10pt}{10pt}{\normalfont}{0pt}
  {\bfseries}{.}{\newline}{}
\newtheoremstyle{spaciousremark}{8pt}{8pt}{\normalfont}{0pt}
  {\itshape}{.}{0.5em}{}
\theoremstyle{spacious}
\newcommand{\Q}{\mathbb Q}
\newcommand{\Z}{\mathbb Z}
\newcommand{\N}{\mathbb N}
\newcommand{\Cp}{\mathbb C_p}
\newcommand{\E}{\mathcal E}
\newcommand{\U}{\mathcal U}
\newcommand{\Ga}{\mathbb G_a}
\newcommand{\Gm}{\mathbb G_m}
\newcommand{\cO}{\mathcal O}
\newcommand{\fm}{\mathfrak m}
\DeclareMathOperator{\td}{trdeg}
\DeclareMathOperator{\ldim}{ldim}
\DeclareMathOperator{\acl}{acl}
\DeclareMathOperator{\Frac}{Frac}
\DeclareMathOperator{\Span}{span}
\DeclareMathOperator{\rr}{rr}
\DeclareMathOperator{\Mat}{Mat}
\DeclareMathOperator{\dom}{dom}
\newtheorem{theorem}{Theorem}[section]
\newtheorem{proposition}[theorem]{Proposition}
\newtheorem{lemma}[theorem]{Lemma}
\newtheorem{corollary}[theorem]{Corollary}
\theoremstyle{spaciousdefinition}

\theoremstyle{spaciousremark}
\newtheorem{remark}[theorem]{Remark}
\numberwithin{equation}{section}
\makeatletter
\newcommand{\ReserveSpace}[1]{\if@nobreak\else\Needspace{#1}\fi}
\makeatother
\AtBeginEnvironment{theorem}{\ReserveSpace{5\baselineskip}}
\AtBeginEnvironment{proposition}{\ReserveSpace{5\baselineskip}}
\AtBeginEnvironment{lemma}{\ReserveSpace{5\baselineskip}}
\AtBeginEnvironment{corollary}{\ReserveSpace{5\baselineskip}}
\AtBeginEnvironment{definition}{\ReserveSpace{4\baselineskip}}
\AtBeginEnvironment{proof}{\ReserveSpace{3\baselineskip}}
\pretocmd{\section}{\Needspace{7\baselineskip}}{}{}
\pretocmd{\subsection}{\ReserveSpace{8\baselineskip}}{}{}
\AtBeginEnvironment{thebibliography}{\Needspace{10\baselineskip}\small\raggedright}
\apptocmd{\thebibliography}{\setlength{\itemsep}{0.35\baselineskip}\setlength{\parsep}{0pt}}{}{}

\begin{document}
\thispagestyle{plain}
\begin{center}
{\fontsize{22}{27}\selectfont\bfseries
Varying-prime rigidity\\[3pt]
for $p$-adic exponentials\\[3pt]
and abelian formal groups\par}
\vspace{11pt}
{\large Ali Bleybel\par}
\vspace{4pt}
{\small Lebanese University, Faculty of Sciences, Beirut, Lebanon\par}
{\small\href{mailto:bleybel@ul.edu.lb}{bleybel@ul.edu.lb}\par}
\vspace{8pt}
{\small 15 October 2026 \quad (revised 23 December 2026)\par}
\end{center}
\vspace{6pt}
\begin{center}
\begin{minipage}{0.92\textwidth}
\small
\setlength{\parindent}{0pt}
\textbf{Abstract.}\enspace
Let $V/\overline{\Q} \subset (\Ga\times\Gm)^n$ be a closed subvariety of
dimension $d < n$. We prove that for all sufficiently large primes $p$,
the additive coordinates of every exponential point
$(x,\exp_p x) \in V(\Cp)$ on the full convergence domain $D_p^n$ lie in
finitely many fixed rational $d$-dimensional subspaces. The proof passes
to an ultraproduct of $\cO_{\Cp}/(p)$ to retain the degree-$p$ Frobenius
term of the logarithm at the boundary $1/(p-1)$, combined with a finite
valuation filtration and Ax's theorem. When $\dim V \le n$, there is a
constant $B_V > 0$ such that every exponential point outside finitely many
fixed rational hyperplanes satisfies $v_p(x_i) \le B_V/(p-1)$ for all $i$
and $v_p(x_i) - 1/(p-1) \le B_V/(p(p-1))$ for some $i$ (sharp via
$Y = 1 + X$, which also refutes Theorem 1.1 of our 2018 paper); we also obtain a uniform approximation theorem
and an eventual count $Ap + B$ for curves. The method extends to formal
exponentials of geometrically simple abelian varieties with
$\operatorname{End}(A_{\overline{\Q}}) = \Z$ and to CM elliptic curves,
where restricted $p$-powers govern boundary contact counts.
\end{minipage}
\end{center}
\vspace{0.5\baselineskip}
\begingroup\footnotesize\setlength{\parindent}{0pt}
\par
\endgroup

\clearpage
\begingroup
\setcounter{tocdepth}{1}
\small
\tableofcontents
\endgroup
\clearpage

\section{Introduction and main results}

We denote by $\Cp$ the completion of an algebraic closure of $\Q_p$, with valuation $v_p$ normalized by $v_p(p) = 1$. The $p$-adic exponential $\exp_p$ is defined by
\[
 \exp_p(a) = \sum_{m\ge 0} \frac{a^m}{m!}
\]
for all $a$ in
\[
 D_p = \{a \in \Cp : v_p(a) > 1/(p-1)\}
\]
and maps $(D_p,+)$ homomorphically into $\Cp^\times$. Write $\exp_p x$ coordinatewise for $x \in D_p^n$, and take coordinates $(X_1,\ldots,X_n,Y_1,\ldots,Y_n)$ on $(\Ga \times \Gm)^n$. For a variety $V$ defined over $\overline{\Q}$, $V(\Cp)$ is defined using any embedding $\overline{\Q} \hookrightarrow \Cp$; the bounds below do not depend on these choices. All rational linear ranks and subspaces are over standard $\Q$.

\begin{theorem}\label{thm:main}
Let $n \ge 1$ and let $V/\overline{\Q} \subset (\Ga \times \Gm)^n$ be a closed algebraic subvariety with $\dim V < n$. There exist some $p_0(V) > 0 $ and a finite set $\mathcal{Q}_V \subset \Z^n \setminus \{0\}$ such that, for every prime $p > p_0(V)$ and every $x \in D_p^n$,
\[
 (x, \exp_p x) \in V(\Cp) \implies q \cdot x = 0 \quad \text{for some } q \in \mathcal{Q}_V.
\]
\end{theorem}

Here $p_0(V)$ and $\mathcal{Q}_V$ depend only on $V$, and are not computed by the compactness proof; we do not assume $V$ to be smooth or irreducible, nor do we impose any ramification condition. On the graph of $\exp_p$, the linear equation $q \cdot X = 0$ is equivalent to $Y^q = 1$, which we call a rational character relation. Corollary~\ref{cor:rational-subspaces} refines Theorem~\ref{thm:main} to finitely many fixed rational subspaces of dimension $d = \dim V$, i.e., finitely many systems of $n-d$ independent rational character relations.

When $\dim V = n$, finitely many rational hyperplanes need not cover all exponential points on $V(\Cp)$. Even so, Corollaries~\ref{cor:fixed-depth} and~\ref{cor:boundary-distance} show that there is a constant $B_V > 0$ such that, outside a finite union of fixed rational hyperplanes, every additive coordinate satisfies $v_p(x_i) \le B_V/(p-1)$ and at least one satisfies $v_p(x_i) - 1/(p-1) \le B_V/(p(p-1))$. By Proposition~\ref{prop:scalar-sharpness}, the $1/(p(p-1))$ order is best possible in every arity.

The proof works in a nonprincipal ultraproduct. Let $\U$ be a nonprincipal ultrafilter on an infinite set of primes, and put
\[
 \E = \prod_p \Cp / \U, \qquad \Gamma = \prod_p \Q / \U, \qquad v([a_p]) = [v_p(a_p)], \qquad \alpha = [1/(p-1)],
\]
with $v(0) = \infty$. (In \cite{Bleybel2018} we wrote $K_{\U}$ for this ultraproduct; we use $\E$ here to keep the notation lighter alongside the coarsened valuations below.) Coordinatewise exponentiation gives a partial homomorphism $E([a_p]) = [\exp_p(a_p)]$ on $\{a \in \E : v(a) > \alpha\}$. Let $\acl_{\E}$ denote relative field-theoretic algebraic closure in $\E$, and set
\[
 H_\alpha = \{\gamma \in \Gamma : |\gamma| \le N\alpha \text{ for some standard } N \ge 1\}, \qquad w_\infty = v \bmod H_\alpha.
\]
Theorem~\ref{thm:main} and its corollaries are deduced from the following rank inequality.

\begin{theorem}\label{thm:ultrarank}
Let $x_i = [x_{i,p}]$ and $y_i = [\exp_p(x_{i,p})]$ with $x_{i,p} \in D_p$ for $1 \le i \le n$. Put $F = \acl_{\E}\Q(x,y)$, and let $\ell$ be the ordered rank of $w_\infty(F^\times)$, with $\ell = 0$ when $w_\infty|_F$ is trivial. Then
\begin{equation}\label{eq:full-ell-bound}
 \td_{\Q}\Q(x,y) \ge \ldim_{\Q}(x_1,\ldots,x_n) + \ell.
\end{equation}
In particular,
\begin{equation}\label{eq:main-rank}
 \ldim_{\Q}(x_1,\ldots,x_n) \le \td_{\Q}\Q(x,y).
\end{equation}
Moreover, if some nonzero $a \in \Span_{\Q}(x_1,\ldots,x_n)$ satisfies
\begin{equation}\label{eq:deep}
 v(a) > N\alpha \qquad \text{for every standard } N \ge 1,
\end{equation}
then
\begin{equation}\label{eq:deep-rank}
 \ldim_{\Q}(x_1,\ldots,x_n) + 1 \le \td_{\Q}\Q(x,y).
\end{equation}
\end{theorem}

At a fixed prime $p$, Eterovi\'c and Vermeulen \cite[Theorem~1.2]{EV} show that the $p$-adic Schanuel conjecture implies a finite cover by proper rational subspaces for any variety $V/\overline{\Q}$ of dimension less than $n$ (applied componentwise). The main work in this paper was carried out in September--October 2026, prior to the December 2026 preprint by OpenAI \cite{OpenAI2026} announcing a proof of the $p$-adic Schanuel conjecture together with a finer fixed-prime description of the intersection with the exponential graph. Even granting that announced result, the component argument gives a uniform list on the top rank stratum $d = \dim V < n$ (where the $\overline{\Q}$-locus of a point must be an irreducible component of $V$, covering curves in particular, while rank zero is trivial); it does not by itself give a uniform list for the intermediate ranks $0 < r < d$. Theorem~\ref{thm:main}, by contrast, yields a single finite list independent of $p$ across all rank strata simultaneously; its proof is independent of \cite{OpenAI2026} and supplies the valuation-rank term $\ell$ in Theorem~\ref{thm:ultrarank}. Note that since $v$ is trivial on algebraic extensions of $\Q$, we have $\dom E \cap \acl_{\E}(\Q) = \{0\}$, so Theorem~\ref{thm:ultrarank} cannot be specialized at fixed nonzero algebraic arguments and does not settle any prescribed prime.

\subsection{Formal groups, restricted powers, and geometric consequences}
The same strategy extends to a fixed geometrically simple abelian variety
$A/\Q$ of dimension $g$ with $\operatorname{End}(A_{\overline\Q}) = \Z$.
Fix a rational basis of $\operatorname{Lie}(A)$. The formal exponential
map converges on the universal polydisc $D_p^g$; note that the convergence domain
might strictly contain $D_p^g$. We denote the $n$-tuples of argument
vectors in the ultraproduct $\prod_p \operatorname{Lie}(A)(\Cp)^n/\U$
by $z = [(z_p)_p]$ (with $z_{i,p} \in D_p^g$). Similarly,
$P = [(\operatorname{Exp}_{A,p} z_p)_p]$ denotes the image of $z$ under
the ultraproduct of the individual exponentials. Set
\[
 r = \dim_{\Q}\Span_{\Q}\{z_1,\ldots,z_n\}, \qquad
 d = \td_{\Q}\Q(z, P),
\]
so that $r$ is the rational linear rank of the $n$ vectors
$z_1,\ldots,z_n$ (rather than of their $gn$ scalar coordinates) and $d$
is the transcendence degree of the field $\Q(z, P)$. By
Theorem~\ref{ab:rank}, $d \ge gr$; this inequality can be strengthened
to $d \ge gr + 1$ whenever a nonzero rational combination vanishes under
the boundary coarsening or the reduced restricted $p$-power operator
vanishes (with $r > 0$). By compactness
(Theorem~\ref{ab:finite-relations}), for any fixed closed subvariety
\[
 V/\Q \subseteq \operatorname{Lie}(A)^n \times A^n, \qquad \dim V < gn,
\]
there is a finite list of integer rows annihilating the additive
coordinates of all graph points on the universal polydisc for sufficiently
large $p$; at primes where the restricted-power operator vanishes (the
supersingular primes in the elliptic case), the weak bound $\dim V \le gn$
already suffices.

In an integral invariant basis of the Lie algebra, writing
\[
 D_i^{[p]} = \sum_j (H_p)_{ji} D_j,
\]
the matrix $H_p$ records the degree-$p$ Frobenius correction surviving
the logarithmic reduction. Even though $H_p$ varies with $p$, its
transcendence contribution can be absorbed into the chosen coefficient
field; when $H_p = 0$ the correction disappears and gives the extra
$+1$ in the rank bound, whereas a nonzero nilpotent $H_p$ can still
contribute a genuine Frobenius term.

Section~\ref{sec:p-curvature} turns this operator into an explicit tool
for counting intersections near the boundary. A nonzero transverse
restricted-power pairing at a one-parameter contact of order $m \ge 2$
produces exactly $p - m$ nonzero simple intersections, and a coupled
two-variable computation yields a fixed surface in the tangent bundle of
$\operatorname{Jac}(y^2 = x^5 - 1)$ having $2(p - 2)$ nonzero simple
exponential points for large $p \equiv 2,3 \pmod 5$ and none for large
$p \equiv 4 \pmod 5$ (with no endomorphism-ring assumption needed for
the contact count, even though this Jacobian has CM). Higher nilpotent
contact is treated in Appendix~\ref{app:finite-jets}, where finitely many
polynomial tests on $H_p$ determine both the root count with
multiplicity and the interior Newton slopes.

For one-dimensional groups, Section~\ref{sec:formal-counting} establishes
scalar zero bounds, and Section~\ref{sec:exceptional-geometry} works out
the geometric consequences on supersingular elliptic curves (without CM)
and on fixed-margin multiplicative domains $v_p(x_i) \ge c/(p-1)$
($c > 1$). In either setting, a fixed surface has no nonzero exponential
points at large primes unless it contains a matched subgroup surface, and
in arbitrary dimension every nonzero graph point lies where projection to
the Lie coordinates fails to be quasi-finite. Successive integer
elimination reduces to finitely many matched subgroup intersections, and a
threefold example shows that these terminal intersections need not break
up into finitely many cosets.

\subsection{The two parts of the proof}
At the boundary scale $\alpha$, we normalize at each odd prime by a
$(p-1)$-st root $\lambda_p$ of $p$, reduce the logarithmic series
modulo $p$, and pass to a separated quotient of the ultraproduct. Only
the degree-$p$ logarithmic term survives as a Frobenius correction $Z$,
and after a rank-one coarsening the corrected coordinates satisfy
\[
 Y = \exp(X - \lambda Z), \qquad Y\exp(-X) = \exp(-\lambda Z)
\]
in a compatible Hahn embedding (using the notation of
Section~\ref{sec:boundary}), while a suitable coefficient field absorbs
the transcendence degree added by $Z$. The factor $\exp(-\lambda Z)$
measures the exact boundary discrepancy between the transported and formal
exponentials (for $Y = 1 + X$, it is $(1 + X)\exp(-X)$), retaining
the information that a naive global Taylor identification would lose.

Because reduction to the boundary ring can kill rational directions among
the original additive coordinates, a separate valuative Ax lemma factors
the remaining valuation on a field of finite transcendence degree into
finitely many rank-one places; applying Ax's differential theorem at each
step and telescoping recovers every lost direction. In this approach the
fixed-depth bounds emerge as corollaries rather than inputs, and formal
Hahn exponentials are only ever invoked at rank-one stages where the
Taylor remainders are cofinal.

\subsection{Related results and moving coefficients}
We take the opportunity to correct Theorem~1.1 of~\cite{Bleybel2018},
which fails on the full convergence domain once $\dim V = n$:
Proposition~\ref{prop:scalar-sharpness} and the accompanying grid
construction give counterexamples in every arity. That earlier proof
relied on the global Hahn-exponential compatibility claimed in
\cite[Theorem~3.1]{Bleybel2018}, whose first-omitted-term valuation
identity (including any eventual form of it) breaks down near the
boundary: choosing for each odd prime $p$ a nonzero solution
$a_p \in D_p$ of $\exp_p(a_p) = 1 + a_p$, one has for every fixed
$N \ge 2$ and every prime $p > N + 1$,
\[
 v_p\!\left(\exp_p(a_p) - \sum_{j=0}^{N}\frac{a_p^j}{j!}\right)
 = v_p\!\left(-\sum_{j=2}^{N}\frac{a_p^j}{j!}\right)
 = 2v_p(a_p) < (N+1)v_p(a_p),
\]
because the quadratic term is uniquely minimal.
Keeping the valued-ultraproduct framework of~\cite{Bleybel2018}, we
replace that global claim by the modulo-$p$ boundary reduction and
rank-one Taylor identifications developed below, yielding
Theorem~\ref{thm:main} on the full domain and recovering the weak bound
$\dim V \le n$ under the depth and boundary-distance conditions of
Sections~\ref{subsec:depth-bounds} and~\ref{sec:consequences}.

On the differential and valued-field side, we rely on Ax's
theorem~\cite{Ax} (in formulation~(SD) of~\cite{KMS}), the compatible
Hahn-field embeddings of~\cite{FKK}, and Kirby's semiabelian differential
Ax theorem~\cite[Theorem~3.8]{Kirby} for abelian varieties; for the
Hasse interpretation of the restricted $p$-power on elliptic curves see
\cite[Section~3.2.2]{Howe}, and for weak Schanuel properties via
exponential derivations see~\cite{Kirby2010} and
\cite[Corollary~3.13]{EV}.

Finally, Section~\ref{sec:formal-counting} establishes exact scalar zero
counts $r + (p-1)k - m$ (counted with multiplicity away from zero) at
large primes with $h_p \ne 0$ and zero when $h_p = 0$, and
Sections~\ref{subsec:exponential-polynomials}--\ref{subsec:successive-elimination}
apply the subspace theorem to exponential-polynomial systems, an eventual
exact linear count $Ap + B$ on curves with effectively computable
coefficients $A, B$ (Theorem~\ref{thm:curve-exact-linear} and
Remark~\ref{rem:compute-AB}), and higher-dimensional elimination. Appendix~\ref{app:moving}
examines rational coefficients varying with $p$, showing that a single
moving parameter causes no rank loss in~\eqref{eq:main-rank}, giving an
Abhyankar criterion for polynomial-height coefficients, and connecting the
remaining arithmetic question to the companion note~\cite{BleybelHeight}.
Appendix~\ref{app:artin-hasse} records the exact Taylor estimates and
obstructions for Artin--Hasse series.

\section{Preliminaries}\label{sec:tools}

For a valued field $(L,u)$, we write $\cO_u$, $\fm_u$, and $Lu$ for its valuation ring, maximal ideal, and residue field. A coefficient field for $(L,u)$ is a subfield $C \subset \cO_u$ mapped isomorphically onto $Lu$ by reduction; in particular, $u|_C = 0$.

\begin{lemma}\label{lem:ultraproduct-residue}
The ultraproduct $\E$ is an algebraically closed valued field of equal characteristic zero, with value group $v\E = \prod_p \Q/\U$ and residue field $\E v \simeq \prod_p \overline{\mathbb{F}}_p/\U$. The valuation $v$ is trivial on standard $\Q$.
\end{lemma}

\begin{proof}
By \L o\'s's theorem, $\E$ is algebraically closed, and every rational value occurs in $\Cp$. Coordinatewise reduction gives a surjection $\cO_v \to \prod_p \overline{\mathbb{F}}_p/\U$ with kernel $\fm_v$. Any fixed positive integer is nonzero in $\overline{\mathbb{F}}_p$ for almost all $p$, so $\operatorname{char}(\E v) = 0$; likewise, any fixed nonzero rational has valuation $0$ for almost all $p$.
\end{proof}

\begin{lemma}\label{lem:coeff}
Let $(L,u)$ be an algebraically closed valued field of equal characteristic zero. If $K \subset L$ is a subfield on which $u$ is trivial, then there exists a coefficient field $C \subset L$ containing $K$.
\end{lemma}

\begin{proof}
Identify $K$ with its image in $Lu$, and lift a transcendence basis $B$ of $Lu/K$ to a subset $\widetilde{B} \subset \cO_u$. Every nonzero polynomial over $K$ evaluated at elements of $\widetilde{B}$ has nonzero residue, so $u$ is trivial on $K(\widetilde{B})$. Let $C$ be the relative algebraic closure of $K(\widetilde{B})$ in $L$. Since algebraic extensions of a trivial valuation remain trivial, $u$ is trivial on $C$, and $C$ is algebraically closed. Its image in $Lu$ is therefore an algebraically closed subfield containing $K(B)$, and since $Lu/K(B)$ is algebraic, this image must be all of $Lu$.
\end{proof}

Observe that whenever $\td_{\Q} L$ is finite and $C$ is a coefficient field containing $\Q$, we have
\begin{equation}\label{eq:coeff-td}
 \td_C L = \td_{\Q} L - \td_{\Q} Lu.
\end{equation}
Furthermore, for any coefficient field $C$ of $(L,u)$, the equal-characteristic-zero embedding theorem yields a valued field embedding over $C$,
\begin{equation}\label{eq:hahn-embedding}
 L \hookrightarrow C((t^{\Gamma_u})), \qquad \Gamma_u = u(L^\times).
\end{equation}
To see this, note that $L$ is Henselian and that the divisible group $\cO_u^\times$ is injective over $\Z$, so the exact sequence $1 \to \cO_u^\times \to L^\times \to \Gamma_u \to 0$ splits. The resulting multiplicative section has trivial factor set, and Theorems~5.25 and~3.15 of \cite{FKK} apply directly.

\begin{lemma}\label{lem:taylor-identification}
Suppose that $u$ has a nontrivial Archimedean value group. Let $b, e \in L$ with $u(b) > 0$, and assume that
\[
 u\!\left(e - \sum_{k=0}^N \frac{b^k}{k!}\right) \ge (N+1) u(b) \qquad \text{for all } N \ge 0.
\]
Then, in any valued embedding \eqref{eq:hahn-embedding}, the image of $e$ coincides with the formal exponential of the image of $b$.
\end{lemma}

\begin{proof}
In the Hahn field $C((t^{\Gamma_u}))$, the formal exponential of the image of $b$ is well defined and satisfies the same Taylor bounds. Consequently, the difference between this formal exponential and the image of $e$ has valuation at least $(N+1) u(b)$ for every $N \ge 0$. Because $\Gamma_u$ is Archimedean, the sequence $((N+1)u(b))_{N \ge 0}$ is cofinal in $\Gamma_u$, so the difference must vanish.
\end{proof}

By the same argument, the logarithmic Taylor polynomials for $1+b$ identify formal logarithms in \eqref{eq:hahn-embedding} (neither argument requires completeness of $L$).

\begin{lemma}\label{lem:formal-ax}
Let $C$ be an algebraically closed field of characteristic zero, let $\Gamma'$ be an Archimedean ordered abelian group, and let $b_1,\ldots,b_s \in C((t^{\Gamma'}))$ be $\Q$-linearly independent elements of positive valuation, with $s > 0$. After a possible extension of the coefficient field to a larger field $C'$, we have
\begin{equation}\label{eq:formal-ax}
 s + 1 \le \td_{C'} C'(b_1,\ldots,b_s,\exp b_1,\ldots,\exp b_s).
\end{equation}
If $\Gamma'$ has finite rational rank, one may take $C' = C$.
\end{lemma}

\begin{proof}
Let $C'$ be an extension of $C$ admitting an injective additive homomorphism $\theta : \Gamma' \to (C',+)$, and define a map $D$ on $C'((t^{\Gamma'}))$ by
\[
 D\!\left(\sum_\gamma c_\gamma t^\gamma\right) = \sum_\gamma c_\gamma \theta(\gamma) t^\gamma.
\]
Since $D$ does not enlarge supports, it is well defined and commutes with summable families. The additivity of $\theta$ ensures that $D$ satisfies the Leibniz rule, while injectivity implies that its field of constants is precisely $C'$. Differentiating term by term gives $D(\exp b) = (\exp b)\, Db$ for every element $b$ of positive valuation.

Observe that any nontrivial $\Q$-linear combination of $b_1,\ldots,b_s$ has positive valuation and therefore cannot lie in $C'$. Thus $b_1,\ldots,b_s$ are $\Q$-linearly independent modulo $C'$ (equivalently, $Db_1,\ldots,Db_s$ are $\Q$-linearly independent), so applying Ax's differential theorem \cite{Ax} in the formulation~(SD) of \cite{KMS} yields inequality~\eqref{eq:formal-ax}. Finally, if $\Gamma'$ has finite rational rank, we may choose $\theta$ with image inside $\overline{\Q} \subset C$, as $(\overline{\Q},+)$ has infinite $\Q$-dimension; in that case we can take $C' = C$.
\end{proof}

Note that Ax's theorem is applied inside the ambient Hahn differential field, so the subfield generated by $b_1,\ldots,b_s$ and their exponentials need not itself be closed under $D$; moreover, enlarging the coefficient field can only decrease the transcendence degree of a fixed tuple.

\section{A valuative Ax lemma}\label{sec:valuative}

\begin{lemma}\label{lem:valuative}
Let $F$ be an algebraically closed field of finite transcendence degree $d$ over $\Q$, and let $w$ be a valuation on $F$ trivial on $\Q$. Let $A \subset \cO_w$ be a finite-dimensional $\Q$-vector space with a homomorphism $E : (A,+) \to (\cO_w^\times,\cdot)$ such that, for all $a \in A$ and $N \ge 0$,
\begin{align}
 w(E(a) - 1) &= w(a), \label{eq:val-isometry}\\
 w\!\left(E(a) - \sum_{k=0}^N \frac{a^k}{k!}\right) &\ge (N+1)w(a). \label{eq:val-taylor}
\end{align}
Let $\bar{A}$ be the image of $A$ in $Fw$, and put $s = \dim_{\Q} \ker(A \to \bar{A})$. Then the ordered rank $\ell$ of $w(F^\times)$ is finite (with $\ell = 0$ if $w$ is trivial). Writing $\rr(w(F^\times)) = \dim_{\Q}(w(F^\times) \otimes_{\Z} \Q)$, we have $\ell \le \rr(w(F^\times)) \le d$, and
\begin{equation}\label{eq:valuative-bound}
 d \ge \td_{\Q} Fw + s + \ell.
\end{equation}
\end{lemma}

\begin{proof}
Elements of $F^\times$ with $\Q$-linearly independent values are algebraically independent over $\Q$, since distinct monomials in them have distinct valuations. Hence $\rr(w(F^\times)) \le d$. Each strict inclusion of convex subgroups increases the rational rank, so $\ell \le \rr(w(F^\times))$ is finite. Taking the coarsest nontrivial valuation repeatedly gives a chain of rank-one residue places
\begin{equation}\label{eq:residue-chain}
 F = F_0 \dashrightarrow F_1 \dashrightarrow \cdots \dashrightarrow F_\ell = Fw,
\end{equation}
where each $F_i$ is algebraically closed and of finite transcendence degree over $\Q$.

At a single step, let $u$ be the rank-one coarsening, $\rho$ its residue map, and $\bar{w}$ the induced valuation on the residue field. If $\rho(a) = \rho(b)$ for $a,b \in A$, then \eqref{eq:val-isometry} gives $u(E(a-b)-1) = u(a-b) > 0$, so $\bar{E}(\rho(a)) := \rho(E(a))$ is a well-defined homomorphism into the $\bar{w}$-units. If $\rho(a) \ne 0$, then $w(a) = w(E(a)-1)$ lies in the residual convex subgroup, so \eqref{eq:val-isometry} descends to $\bar{w}$. Each Taylor remainder in \eqref{eq:val-taylor} is $u$-integral: if its $u$-value is positive it reduces to $0$, and otherwise its $\bar{w}$-value equals its original value in the residual convex subgroup, so \eqref{eq:val-taylor} descends as well (for $\rho(a) = 0$, $\bar{E}(0) = 1$ and both are immediate).

Let $A_i, E_i$ be the descended data on $F_i$, and set $B_i = \ker(A_i \to A_{i+1})$, $s_i = \dim_{\Q} B_i$, and $d_i = \td_{\Q} F_i$. Then
\begin{equation}\label{eq:kernel-telescope}
 \sum_{i=0}^{\ell-1} s_i = s.
\end{equation}
For each $0 \le i < \ell$, pick a coefficient field $C_i \subset F_i$ for the rank-one valuation using Lemma~\ref{lem:coeff}; by \eqref{eq:coeff-td}, $\td_{C_i} F_i = d_i - d_{i+1}$. When $s_i > 0$, a $\Q$-basis $b_1,\ldots,b_{s_i}$ of $B_i$ consists of elements of positive valuation. By Lemma~\ref{lem:taylor-identification}, each $E_i(b_j)$ is identified with the formal exponential of $b_j$ in a compatible Hahn embedding. Since the value group has finite rational rank, Lemma~\ref{lem:formal-ax} applies with constant field $C_i$ and yields
\[
 s_i + 1 \le \td_{C_i} C_i(b, E_i(b)) \le d_i - d_{i+1}.
\]
When $s_i = 0$, any nonzero element of positive valuation is transcendental over $C_i$, so $1 \le d_i - d_{i+1}$ still holds. Summing over $i = 0,\ldots,\ell-1$ and using \eqref{eq:kernel-telescope} gives \eqref{eq:valuative-bound}.
\end{proof}

In particular, $s > 0$ implies $\ell \ge 1$ and $d \ge \td_{\Q} Fw + s + 1$. Note that summing the numerical bounds across the chain lets us choose a different coefficient field and derivation at each rank-one step.

\section{Reduction at the convergence boundary}\label{sec:boundary}

Consider the ultraproduct tuple $(x,y)$ from Theorem~\ref{thm:ultrarank}. On $D_p$, $\exp_p$ is an isometry,
\begin{equation}\label{eq:padic-isometry}
 v_p(\exp_p(a) - 1) = v_p(a) \qquad (a \in D_p),
\end{equation}
with inverse $\log_p$ \cite{Conrad}.

\subsection{Primewise logarithmic reduction}

For each odd prime $p$, choose $\lambda_p \in \Cp$ satisfying $\lambda_p^{p-1} = p$, and introduce the normalized coordinates
\[
 u_{i,p} = x_{i,p}/\lambda_p, \qquad w_{i,p} = (y_{i,p}-1)/\lambda_p,
\]
both of which have positive valuation. Expanding $\log_p(1 + \lambda_p w_{i,p}) = \lambda_p u_{i,p}$ yields the convergent identity
\begin{equation}\label{eq:normalized-log}
 u_{i,p} = \sum_{k \ge 1} \frac{(-1)^{k+1} \lambda_p^{k-1}}{k} w_{i,p}^k.
\end{equation}
We claim that for every $k > p$,
\begin{equation}\label{eq:log-tail-modp}
 v_p(\lambda_p^{k-1}/k) = \frac{k-1}{p-1} - v_p(k) > 1.
\end{equation}
To verify this, observe that if $v_p(k) = 0$ then $k \ge p+1$, while if $v_p(k) = 1$ then $k \ge 2p$, and in both cases \eqref{eq:log-tail-modp} is immediate. If $v_p(k) = a \ge 2$, then $k \ge p^a$, so
\[
 \frac{k-1}{p-1} - a \ge \frac{p^a - 1}{p-1} - a = 1 + p + \cdots + p^{a-1} - a \ge p - 1 > 1.
\]
For odd $p$, the coefficient of $w_{i,p}^p$ is $(-1)^{p+1}\lambda_p^{p-1}/p = 1$. Excluding $p = 2$ and reducing \eqref{eq:normalized-log} in the quotient ring $R_p = \cO_{\Cp}/(p)$ therefore gives
\begin{equation}\label{eq:primewise-reduction}
 \bar{u}_{i,p} = \sum_{k=1}^{p-1} \frac{(-1)^{k+1} \bar{\lambda}_p^{k-1}}{k} \bar{w}_{i,p}^k + \bar{w}_{i,p}^p.
\end{equation}
Thus reducing modulo the principal ideal $(p)$, rather than modulo the maximal ideal, preserves the nilpotent boundary data needed below.

\subsection{The separated quotient and its valuation}

Put
\[
 R = \prod_p R_p / \U, \qquad \lambda = [\bar{\lambda}_p], \qquad J = \bigcap_{N \ge 1} \lambda^N R, \qquad S = R/J.
\]
Both $R$ and $S$ have characteristic zero and contain $\Q$. The factorwise Frobenius map
\[
 \Phi : R \to R, \qquad [a_p] \longmapsto [a_p^p]
\]
is a unital $\Q$-algebra endomorphism. Since $\lambda_p^p = p \lambda_p$, we have $\Phi(\lambda) = 0$, so $\Phi$ kills $J \subset \lambda R$ and descends to $S$.

Let $\mathcal{A} = \prod_p \cO_{\Cp}/\U$ and
\[
 P_\infty = \{a \in \mathcal{A} : v(a) > N\alpha \text{ for every standard } N \ge 1\}.
\]
For any fixed standard $N \ge 1$, we have $N < p-1$ for almost all $p$, whence $(p) \subset (\lambda_p^N)$; the preimage of $\lambda^N R$ in $\mathcal{A}$ is therefore $\{a \in \mathcal{A} : v(a) \ge N\alpha\}$. Intersecting over all standard $N \ge 1$ removes the distinction between strict and non-strict inequalities, giving an isomorphism
\begin{equation}\label{eq:separated-identification}
 S \simeq \mathcal{A}/P_\infty.
\end{equation}
Observe that $P_\infty$ is a prime ideal of $\mathcal{A}$, since the sum of two nonnegative values bounded by standard multiples of $\alpha$ is again bounded by a standard multiple of $\alpha$. It follows that $S$ is a valuation domain and $\lambda \ne 0$ in $S$.

With the convex subgroup and coarsened valuation
\begin{equation}\label{eq:coarsening}
 H_\alpha = \{\gamma \in \Gamma : |\gamma| \le N\alpha \text{ for some standard } N \ge 1\}, \qquad w_\infty = v \bmod H_\alpha,
\end{equation}
we have
\begin{equation}\label{eq:M-residue}
 M := \Frac(S) = \E w_\infty.
\end{equation}
To see this, lift any nonzero element of $\E w_\infty$ to an element of $\E$ with valuation in $H_\alpha$; multiplying by a suitable standard power of $\lambda$ makes it integral, hence a quotient of elements of $S$, while the other inclusion is clear. Thus $M$ is algebraically closed and carries the residual valuation $v_H$ with value group $H_\alpha$ and valuation ring $S$.

Denote by $U_i, W_i \in S$ the images of $u_{i,p}, w_{i,p}$, and set
\[
 X_i = \lambda U_i, \qquad Y_i = 1 + \lambda W_i, \qquad Z_i = \Phi(W_i).
\]
For every standard $N \ge 1$, \eqref{eq:primewise-reduction} gives
\begin{equation}\label{eq:boundary-congruences}
 X_i - \lambda Z_i - \sum_{k=1}^N \frac{(-1)^{k+1}(Y_i-1)^k}{k} \in \lambda^{N+1} S.
\end{equation}
For any $q \in \Z^n$ (with negative exponents allowed, as $y_i$ and $Y_i$ are units), \eqref{eq:padic-isometry} shows that $q \cdot x$ and $y^q - 1$ have equal valuation and thus lie in $P_\infty$ simultaneously, so
\begin{equation}\label{eq:relation-kernel}
 q \cdot X = 0 \iff Y^q = 1.
\end{equation}

\subsection{The boundary rank estimate}

\begin{proposition}\label{prop:boundary}
For the reduced coordinates $X_i, Y_i$ defined above, we have
\begin{equation}\label{eq:boundary-rank}
 \ldim_{\Q}(X_1,\ldots,X_n) \le \td_{\Q}\Q(X,Y).
\end{equation}
\end{proposition}

\begin{proof}
Set $b = \td_{\Q}\Q(X,Y)$, and coarsen $v_H$ by the convex subgroup
\[
 \Delta = \{\gamma \in H_\alpha : N|\gamma| < \alpha \text{ for every standard } N \ge 1\}.
\]
Because $H_\alpha$ is the convex hull of $\alpha$ and $\Delta$ is its subgroup of infinitesimals relative to $\alpha$, the resulting valuation $\nu$ on $M$ is Archimedean and satisfies $\nu(\lambda) > 0$. If $a \in S$ satisfies $\nu(a) > 0$, then $a^m \in \lambda S$ for some standard $m \ge 1$; since $\Phi(\lambda) = 0$ and $S$ is a domain, it follows that
\begin{equation}\label{eq:phi-kills}
 a \in S,\ \nu(a) > 0 \implies \Phi(a) = 0.
\end{equation}

Let $r = \td_{\Q}\Q(Z)$, choose a transcendence basis $Z_I$ of $\Q(Z)/\Q$ from among the coordinates $Z_1,\ldots,Z_n$, and set $K_0 = \Q(W_I)$ (taking $K_0 = \Q$ if $r = 0$). For any nonzero rational polynomial $P$, we have $\Phi(P(W_I)) = P(Z_I) \ne 0$. Hence the tuple $W_I$ is algebraically independent over $\Q$, and \eqref{eq:phi-kills} implies $\nu(P(W_I)) = 0$. Consequently $\nu$ is trivial on $K_0$ and $\td_{\Q} K_0 = r$. By Lemma~\ref{lem:coeff}, we may choose a coefficient field $C \subset M$ for $\nu$ containing $K_0$.

Now consider the field $L = \Q(\lambda, U, W, Z)$. Since $\Q(\lambda, U, W) = \Q(\lambda, X, Y)$, we have $\td_{\Q} L \le b + 1 + r$. Using $K_0 \subset C$ (without requiring $C \subset L$), the compositum inequality gives
\begin{equation}\label{eq:boundary-cancellation}
 \td_C C(L) \le \td_{K_0} L \le b + 1.
\end{equation}
Pass to a compatible Hahn embedding of $(M,\nu)$ over $C$. By the congruence~\eqref{eq:boundary-congruences}, the difference between $X_i - \lambda Z_i$ and the $N$-th partial sum of the formal logarithm of $Y_i$ has $\nu$-value at least $(N+1)\nu(\lambda)$ for every $N \ge 1$. Cofinality of $((N+1)\nu(\lambda))_{N \ge 1}$ in the Archimedean value group therefore yields
\begin{equation}\label{eq:boundary-log}
 \log Y_i = X_i - \lambda Z_i =: T_i, \qquad Y_i = \exp(T_i).
\end{equation}
Every nonzero $T_i$ has positive $\nu$-valuation. Put $s = \ldim_{\Q}(T_1,\ldots,T_n)$. If $s > 0$, we apply Lemma~\ref{lem:formal-ax} to a $\Q$-basis chosen from among $T_1,\ldots,T_n$; although the value group of $\nu$ may have infinite rational rank and thus require an extension of the coefficient field $C$, such an extension cannot increase the upper bound in \eqref{eq:boundary-cancellation}. We obtain $s + 1 \le b + 1$, and hence $s \le b$ (which is trivial when $s = 0$). Finally, injectivity of the formal exponential gives $q \cdot T = 0 \iff Y^q = 1$ for all $q \in \Z^n$. Comparing with \eqref{eq:relation-kernel} and clearing denominators, we see that $T$ and $X$ have the same $\Q$-linear relation kernel, so $\ldim_{\Q} X = s \le b$.
\end{proof}

\begin{remark}
Notice that the endomorphism $\Phi$ is defined only on $R$ and $S$: because it kills the nonzero element $\lambda$, it cannot extend to $M$. Accordingly, identity~\eqref{eq:boundary-log} applies to the Frobenius-corrected tuple $T$, rather than to the transported exponential of $X$.
\end{remark}

\begin{lemma}\label{lem:frobenius-fixed-field}
The fixed ring $S^\Phi$ is a field, and the valuation $v_H$,
hence also $\nu$, is trivial on it.
\end{lemma}
\begin{proof}
Let $a\in S$ be nonzero and fixed by $\Phi$, and choose
integral representatives $a_p$. Its value belongs to
$H_\alpha$. If $v_H(a)>0$, then $v_p(a_p)>0$ for
$\U$-many primes, and
\[
 v_p(a_p^p-a_p)=v_p(a_p).
\]
The difference cannot belong to $P_\infty$, since $a\ne0$
in $S=\mathcal A/P_\infty$. This contradicts $\Phi(a)=a$.
Thus $v_H(a)=0$. Its inverse lies in $S$ and is also fixed,
because $\Phi$ is a unital ring homomorphism. This proves both
assertions.
\end{proof}

\subsection{Relation to tilting}\label{subsec:tilting}
The construction admits an exact presentation through the tilts of the
individual fields $\Cp$. Choose compatible $p$-power roots of
$\lambda_p$, giving $\lambda_p^\flat\in\Cp^\flat$ with
$(\lambda_p^\flat)^\sharp=\lambda_p$, and put
$p_p^\flat=(\lambda_p^\flat)^{p-1}$, so
$(p_p^\flat)^\sharp=p$. The sharp map modulo $p$ gives a ring
isomorphism
\[
 \theta_p:\cO_{\Cp^\flat}/(p_p^\flat)
       \xrightarrow{\ \sim\ }\cO_{\Cp}/(p)
\]
taking the class of $\lambda_p^\flat$ to that of $\lambda_p$
and commuting with Frobenius; see
\cite[Lemma~3.2.1(iii)--(iv)]{JahnkeKartas}. Define
\[
 R^\flat=\prod_p\bigl(\cO_{\Cp^\flat}/(p_p^\flat)\bigr)/\U,
 \qquad J^\flat=\bigcap_{N\ge1}(\lambda^\flat)^N R^\flat.
\]
Here $\lambda^\flat=[\overline{\lambda_p^\flat}]\in R^\flat$.
The ultraproduct of the $\theta_p$ identifies each ideal in this
intersection with $\lambda^N R$, and therefore induces
\[
 R^\flat/J^\flat\simeq S.
\]
This identification intertwines factorwise Frobenius with $\Phi$.
Thus the Frobenius term in \eqref{eq:primewise-reduction} has the same
interpretation in the truncated tilted valuation rings.

The coarsenings must be distinguished. In the notation above, set
\[
 \Delta_\alpha=\{\gamma\in\Gamma:N|\gamma|<\alpha
                  \text{ for every standard }N\ge1\}.
\]
Then $w_\infty=v\bmod H_\alpha$ is the finest coarsening making
$\lambda$ a unit, whereas $w_\alpha=v\bmod\Delta_\alpha$ is
the coarsest coarsening with $w_\alpha(\lambda)>0$: the subgroups
$H_\alpha$ and $\Delta_\alpha$ are respectively the smallest
convex subgroup containing $\alpha$ and the largest one omitting it.
The rank-one valuation $\nu$ on $M=\E w_\infty$ has value group
$H_\alpha/\Delta_\alpha$; composing $w_\infty$ with $\nu$
gives $w_\alpha$. This is the standard decomposition described in
\cite[Section~2.3.4]{JahnkeKartas}. In particular, $S$ is the valuation
ring for the residual valuation $v_H$ on $M$, rather than the
residue ring of $w_\alpha$.

For an ultrapower of a fixed perfectoid field, Jahnke--Kartas prove that
the analogous coarsening retaining a chosen parameter positive is tame,
and that its residue field, with the induced valuation, contains an
elementary image of the tilt \cite[Theorem~6.2.3]{JahnkeKartas}.
Their construction uses a nonstandard iterate of Frobenius
\cite[Theorem~6.1.3 and its proof]{JahnkeKartas}. Here the residue
characteristic varies, and $R$ and $S$ have characteristic zero;
their fixed-field theorem is therefore not being applied to this
ultraproduct. The quotient presentation above explains the
characteristic-$p$ origin of the surviving correction, but
Proposition~\ref{prop:boundary} still requires the logarithmic identity,
the coefficient-field estimate \eqref{eq:boundary-cancellation}, and Ax's
inequality. Tilting alone does not supply that transcendence estimate.

\section{Proof of the main theorems}\label{sec:proof-main}

\subsection{Lifting the boundary estimate}

For the ultraproduct tuple $(x,y)$ of Theorem~\ref{thm:ultrarank}, put
\[
 F = \acl_{\E}\Q(x,y), \qquad d = \td_{\Q} F, \qquad A = \Span_{\Q}(x_1,\ldots,x_n).
\]
Then $F$ is algebraically closed and $d = \td_{\Q}\Q(x,y)$. The ultraproduct exponential $E$ is defined on $A$ because fixed rational denominators are $p$-adic units for almost all primes $p$. Moreover, if $ma = \sum_{i=1}^n q_i x_i$ with $m \ge 1$ and $q_i \in \Z$, then
\begin{equation}\label{eq:exp-algebraic}
 E(a)^m = \prod_{i=1}^n y_i^{q_i},
\end{equation}
so $E(A) \subset F^\times$ and $E : A \to F^\times$ is a homomorphism. Let $w = w_\infty|_F$. Then $w$ is trivial on $\Q$, every element of $A$ is $w$-integral, every element of $E(A)$ is a $w$-unit, and the isometry condition~\eqref{eq:val-isometry} holds.

To verify the Taylor estimate~\eqref{eq:val-taylor}, observe that for $a_p \in D_p$, the bound $v_p(k!) \le (k-1)/(p-1)$ implies that $k v_p(a_p) - (k-1)/(p-1)$ is increasing in $k$, and hence bounds every omitted term as well as the convergent tail:
\begin{equation}\label{eq:factorial-loss}
 v_p\!\left(\exp_p(a_p) - \sum_{k=0}^N \frac{a_p^k}{k!}\right) \ge (N+1)v_p(a_p) - \frac{N}{p-1}.
\end{equation}
Passing to the ultraproduct and coarsening by $H_\alpha$ eliminates the term $N\alpha$, which establishes \eqref{eq:val-taylor} (including when $w(a) = 0$).

Let $\bar{A}$ be the image of $A$ in $Fw$, let $s = \dim_{\Q}\ker(A \to \bar{A})$, and let $\ell$ be the ordered rank of $w(F^\times)$. Applying Lemma~\ref{lem:valuative} gives
\[
 d \ge \td_{\Q} Fw + s + \ell.
\]
Since $Fw$ embeds into $M = \E w_\infty$ with the coordinates $x,y$ reducing to $X,Y$, we have $\bar{A} = \Span_{\Q} X$, and Proposition~\ref{prop:boundary} yields
\[
 \dim_{\Q} \bar{A} \le \td_{\Q}\Q(X,Y) \le \td_{\Q} Fw.
\]
Combining these inequalities gives $d \ge \dim_{\Q} A + \ell$, proving \eqref{eq:full-ell-bound} and \eqref{eq:main-rank}. If a nonzero $a \in A$ satisfies \eqref{eq:deep}, then $w(a) > 0$, so $\ell \ge 1$ and \eqref{eq:deep-rank} follows.

\subsection{A finite set of standard characters}

To prove Theorem~\ref{thm:main}, argue by contradiction. Enumerate $\Z^n \setminus \{0\} = \{q_1, q_2, \ldots\}$. If the theorem fails, there are primes $p_1 < p_2 < \cdots$ and points $(x^{(j)}, \exp_{p_j} x^{(j)}) \in V(\mathbb{C}_{p_j})$ with $q_k \cdot x^{(j)} \ne 0$ for all $1 \le k \le j$. Take a nonprincipal ultrafilter $\U$ on $\{p_j\}$ and form the ultraproduct tuple $(x,y)$. No fixed nonzero integer relation survives, so $\ldim_{\Q}(x_1,\ldots,x_n) = n$. Meanwhile, a number field $K_V$ of definition for $V$ embeds into $\E$ (even if the embeddings $\overline{\Q} \hookrightarrow \mathbb{C}_{p_j}$ vary with $j$), giving
\[
 \td_{\Q}\Q(x,y) = \td_{K_V} K_V(x,y) \le \dim V < n,
\]
which contradicts Theorem~\ref{thm:ultrarank}.

\begin{corollary}\label{cor:rational-subspaces}
Let $V/\overline{\Q} \subset (\Ga \times \Gm)^n$ be a nonempty closed variety with $d = \dim V < n$. There exist $p_0(V) > 0$ and finitely many $d$-dimensional rational subspaces $L_1,\ldots,L_m \subset \Ga^n$ such that, for every prime $p > p_0(V)$ and every $x \in D_p^n$,
\[
 (x, \exp_p x) \in V(\Cp) \implies x \in \bigcup_{j=1}^m L_j(\Cp).
\]
Equivalently, one of finitely many systems $M_j x = 0$ holds, where $M_j \in \Mat_{n-d,n}(\Z)$ has rank $n-d$.
\end{corollary}

\begin{proof}
Enumerate the $d$-dimensional rational subspaces of $\Ga^n$ as $L_1, L_2, \ldots$ (repeating $\{0\}$ if $d = 0$) and argue by compactness as in the proof of Theorem~\ref{thm:main}. An ultraproduct point $(x,y)$ avoiding all $L_k$ satisfies $\ldim_{\Q} x \le \td_{\Q}\Q(x,y) \le d$ by Theorem~\ref{thm:ultrarank}. Thus $x$ satisfies $n-d$ independent $\Q$-linear relations whose common kernel is some $L_k$. By \L o\'s's theorem, this finite system transfers to the factors, contradicting avoidance for $j \ge k$. Clearing denominators yields the integer matrices $M_j$.
\end{proof}

\subsection{Depth bounds in dimension \texorpdfstring{$n$}{n}}\label{subsec:depth-bounds}

Set $\alpha_p = 1/(p-1)$ and $v_p(0) = \infty$. When $\dim V = n$, exponential points need not be covered by finitely many rational hyperplanes, so we bound the valuations of the remaining points.

\begin{corollary}\label{cor:fixed-depth}
Let $V/\overline{\Q} \subset (\Ga \times \Gm)^n$ have $\dim V \le n$. There exist $B_V > 0$, $p_0(V) > 0$, and a finite set $\mathcal{Q}_V \subset \Z^n \setminus \{0\}$ such that, for every prime $p > p_0(V)$ and $x \in D_p^n$ with $(x,\exp_p x) \in V(\Cp)$,
\[
 \max_i v_p(x_i) > B_V \alpha_p \implies q \cdot x = 0 \quad \text{for some } q \in \mathcal{Q}_V.
\]
In particular, for any fixed $r > 0$, the same list $\mathcal{Q}_V$ works under $\max_i v_p(x_i) \ge r$ once $p$ is large enough in terms of $V$ and $r$.
\end{corollary}

\begin{proof}
Include the standard basis vectors in $\mathcal{Q}_V$ so that any uncovered point has all coordinates nonzero, and enumerate the remaining vectors of $\Z^n \setminus \{0\}$. By the same compactness argument, failure yields primes $p_j$ and uncovered points with $\max_i v_{p_j}(x_i^{(j)}) > j\alpha_{p_j}$. Passing to a subsequence where the maximum occurs at a fixed index $i_0$, the ultraproduct coordinate $x_{i_0}$ is nonzero and satisfies \eqref{eq:deep}. Since $\ldim_{\Q}(x_1,\ldots,x_n) = n$, inequality~\eqref{eq:deep-rank} gives $\td_{\Q}\Q(x,y) \ge n+1$, contradicting $\dim V \le n$.
\end{proof}

\begin{corollary}\label{cor:boundary-distance}
Under the hypotheses of Corollary~\ref{cor:fixed-depth}, one may enlarge $\mathcal{Q}_V$, $B_V$, and $p_0(V)$ so that, for every prime $p > p_0(V)$ and every $x \in D_p^n$ with $(x,\exp_p x) \in V(\Cp)$ and $q \cdot x \ne 0$ for all $q \in \mathcal{Q}_V$,
\begin{equation}\label{eq:boundary-distance}
 0 < \min_i\bigl(v_p(x_i) - \alpha_p\bigr) \le \frac{B_V}{p(p-1)}.
\end{equation}
\end{corollary}

\begin{proof}
Arguing by compactness as above, failure gives primes $p_j$ and uncovered exponential points on $V(\mathbb{C}_{p_j})$ with
\[
 \delta_p := \min_i\bigl(v_p(x_i^{(j)}) - \alpha_p\bigr) > \frac{j\alpha_p}{p}, \qquad p = p_j.
\]
In the ultraproduct $(x,y)$, put $F = \acl_{\E}\Q(x,y)$ and $A = \Span_{\Q}(x_1,\ldots,x_n)$, so $\dim_{\Q} A = n$ and $\td_{\Q} F \le n$.

We check \eqref{eq:val-taylor} for the uncoarsened valuation $v|_F$. For nonzero $a \in A$, represent $a$ by a fixed $\Q$-linear combination $a_p$ of the $x_i^{(j)}$. For almost all $p$, the coefficients are $p$-integral and $a_p \ne 0$, so $r_p := v_p(a_p) \ge \alpha_p + \delta_p$. Fix $N \ge 0$. For $N < k < p$, $v_p(a_p^k/k!) = k r_p \ge (N+1)r_p$. For $k \ge p$, the factorial bound in \eqref{eq:factorial-loss} gives
\begin{align*}
 v_p(a_p^k/k!) - (N+1)r_p
 &\ge (k - N - 1)(r_p - \alpha_p) - N\alpha_p \\
 &\ge (p - N - 1)\delta_p - N\alpha_p > 0
\end{align*}
once $p \ge 2(N+1)$ and $j > 2N$. Hence the tail has valuation at least $(N+1)r_p$, proving \eqref{eq:val-taylor} (the case $a = 0$ is trivial).

By \eqref{eq:exp-algebraic} and \eqref{eq:padic-isometry}, $E(A)$ consists of $v$-units in $F$ and \eqref{eq:val-isometry} holds. Since every element of $A$ reduces to $0$ under $v$ and $v|_F$ is nontrivial, Lemma~\ref{lem:valuative} applies with $s = n$ and $\ell \ge 1$, giving $\td_{\Q} F \ge n + 1$, a contradiction.
\end{proof}

\subsection{Uniform approximation to rational subspaces}
\label{subsec:approximate-subspaces}

The rank inequality persists after discarding errors whose valuations
dominate a prescribed scale. This gives one finite family of rational
subspaces for every target precision, with a linear loss of precision.

\begin{lemma}
\label{lem:coarsening-stability}
Let $H\subseteq\Gamma$ be a convex subgroup containing
$H_\alpha$, put
\[
 u_H=v\bmod H,\qquad K_H=\E u_H,
\]
and let $v_H$ denote the residual valuation on $K_H$, whose
value group is $H$. Write $\rho_H$ for the residue map on
$\cO_{u_H}$. The exponential descends to a homomorphism
\[
 E_H:\rho_H(\operatorname{dom}E)\longrightarrow K_H^\times,
 \qquad E_H(\rho_H(a))=\rho_H(E(a)).
\]
For $x_i\in\operatorname{dom}E$, put
\[
 \bar x_i=\rho_H(x_i),\qquad
 \bar y_i=\rho_H(E(x_i)),\qquad
 F_H=\acl_{K_H}\Q(\bar x,\bar y).
\]
Let $w_H$ be the restriction of $v_H\bmod H_\alpha$ to
$F_H$, and let $\ell_H$ be its ordered rank. Then
\begin{equation}\label{eq:coarsened-ultrarank}
 \td_\Q\Q(\bar x,\bar y)
 \ge \ldim_\Q(\bar x_1,\ldots,\bar x_n)+\ell_H.
\end{equation}
In particular, if a nonzero element
$a\in\Span_\Q(\bar x_1,\ldots,\bar x_n)$ satisfies
$v_H(a)>N\alpha$ for every standard $N\ge1$, then the
right-hand side of \eqref{eq:coarsened-ultrarank} can be replaced by
$\ldim_\Q(\bar x)+1$.
\end{lemma}

\begin{proof}
Every argument in $\operatorname{dom}E$ is $u_H$-integral,
and its exponential is a unit. If $\rho_H(a)=\rho_H(b)$, the
exponential isometry gives
\[
 u_H(E(a-b)-1)=u_H(a-b)>0
\]
unless $a=b$, when the conclusion is immediate. Since
$E(a)=E(b)E(a-b)$, the formula for $E_H$ is well-defined;
it is a homomorphism. Its value at zero is one.

For a nonzero residue $a=\rho_H(\widetilde a)$, with
$\widetilde a\in\operatorname{dom}E$, the value
$v(\widetilde a)$ lies in $H$ and equals $v_H(a)$.
Thus the isometry descends to
\[
 v_H(E_H(a)-1)=v_H(a).
\]
The factorial-loss estimate \eqref{eq:factorial-loss} also descends:
\begin{equation}\label{eq:coarsened-factorial-loss}
 v_H\left(E_H(a)-\sum_{k=0}^{N}\frac{a^k}{k!}\right)
 \ge (N+1)v_H(a)-N\alpha\qquad(N\ge0).
\end{equation}
Indeed, the original lower bound belongs to $H$, so the
remainder is $u_H$-integral. If its $u_H$-value is positive,
its residue is zero; otherwise its residual value is its original
value in $H$. For $a=0$, the remainder is zero and the
assertion is immediate. Rational coefficients reduce unchanged.

Since $K_H$ is algebraically closed, setting
$A_H=\Span_\Q(\bar x_1,\ldots,\bar x_n)$ gives a descended exponential
taking values in $F_H$: whenever $ma=\sum_i q_i\bar x_i$ with
$m\ge 1$ and $q_i\in\Z$, we have
\[
 E_H(a)^m=\prod_i\bar y_i^{q_i},
\]
so no exponential map on all of $K_H$ is needed. Coarsening
\eqref{eq:coarsened-factorial-loss} by $H_\alpha$ eliminates
$N\alpha$, whence $(F_H,w_H,A_H,E_H)$ satisfies the isometry and
Taylor hypotheses of Lemma~\ref{lem:valuative}.

Let $s_H$ be the dimension of the kernel of
$A_H\to F_Hw_H$. Lemma~\ref{lem:valuative} gives
\[
 \td_\Q F_H\ge\td_\Q F_Hw_H+s_H+\ell_H.
\]
Composition of residue places identifies
\[
 K_H(v_H\bmod H_\alpha)
 \simeq\E(v\bmod H_\alpha)=M.
\]
Under this identification the final residues of $\bar x,\bar y$
are the same $X,Y$ obtained directly from $x,E(x)$ in
Section~\ref{sec:boundary}. Hence $F_Hw_H$ embeds in $M$,
and Proposition~\ref{prop:boundary} yields
\[
 \td_\Q F_Hw_H\ge\td_\Q\Q(X,Y)
 \ge\ldim_\Q X=\dim_\Q A_H-s_H.
\]
Combining these inequalities proves
\eqref{eq:coarsened-ultrarank}. A nonzero deep element as in the
last assertion has positive $w_H$-value, so $w_H$ is
nontrivial and $\ell_H\ge1$.
\end{proof}

\Needspace{17\baselineskip}
\begin{theorem}
\label{thm:approximate-subspaces}
Let $V/\overline\Q\subset(\Ga\times\Gm)^n$ be a nonempty
closed variety of dimension $d<n$. There exist an integer
$C\ge1$, a prime threshold $p_0$, and finitely many matrices
\[
 M_1,\ldots,M_m\in\operatorname{Mat}_{n-d,n}(\Z),
 \qquad\operatorname{rank}M_j=n-d,
\]
depending only on $V$, with the following property. For every
prime $p>p_0$, every integer $T\ge1$, and every
\[
 (x,y)\in V(\Cp),\qquad x\in D_p^n,
\]
one has
\begin{equation}\label{eq:approximate-subspaces}
 \min_{1\le i\le n}v_p(y_i-\exp_p(x_i))\ge CT
 \quad\Longrightarrow\quad
 \min_{1\le a\le n-d}v_p((M_jx)_a)\ge T
 \quad\text{for some }j.
\end{equation}
The matrices, the constant $C$, and the prime threshold are
independent of $T$. They are also uniform over the embeddings
of a number field of definition of $V$ into $\Cp$.
For $d=0$, the matrix family can be taken to consist of the
identity matrix $I_n$.
\end{theorem}

\begin{proof}
Enumerate the rational $d$-dimensional subspaces of $\Ga^n$
as $L_1,L_2,\ldots$, and choose an integer defining matrix
$M_j$ of rank $n-d$ for each. When $d=0$, repeat the
zero subspace and take every $M_j=I_n$.

If the assertion fails, choose strictly increasing primes $p_j$,
integers $T_j\ge1$, and points
$(x^{(j)},y^{(j)})\in V(\mathbb C_{p_j})$, with
$x^{(j)}\in D_{p_j}^n$, such that
\[
 \min_i v_{p_j}(y_i^{(j)}-\exp_{p_j}(x_i^{(j)}))\ge jT_j,
\]
whereas
\[
 \min_a v_{p_j}((M_kx^{(j)})_a)<T_j
 \qquad(1\le k\le j).
\]
Form a nonprincipal ultraproduct along these primes and set
\[
 \beta=[T_j],\qquad
 H_\beta=\{\gamma\in\Gamma:|\gamma|\le m\beta
                 \text{ for some standard }m\ge1\}.
\]
The inequality $\beta\ge1$ implies
$H_\alpha\subseteq H_\beta$. The exponential errors have
valuation greater than every standard multiple of $\beta$,
so they vanish under the residue map for
$u_\beta=v\bmod H_\beta$. Write $K_\beta=\E u_\beta$,
and let $\bar x,\bar y$ be the residues of the chosen tuples.
Then
\[
 \bar y=E_{H_\beta}(\bar x).
\]
Here $y$ is integral and each of its coordinates is a unit,
since it differs from an exponential value by an element of
positive valuation.

The coefficients of $V$ generate a number field, trivially
valued in the ultraproduct and preserved by reduction. The defining
equations therefore give
\[
 (\bar x,\bar y)\in V(K_\beta),\qquad
 \td_\Q\Q(\bar x,\bar y)\le d.
\]
For each fixed $k$, one row of $M_kx$ has value less than
$\beta$: there are only finitely many rows, so the ultrafilter
selects one of them. That row has nonzero $u_\beta$-residue.
Consequently $\bar x\notin L_k(K_\beta)$ for every standard
$k$.

On the other hand, Lemma~\ref{lem:coarsening-stability} gives
\[
 \ldim_\Q\bar x\le\td_\Q\Q(\bar x,\bar y)\le d.
\]
The rational relation kernel of $\bar x$ therefore has
dimension at least $n-d$, placing $\bar x$ in one of the
enumerated rational $d$-subspaces. This contradiction proves
the theorem, including the case $d=0$.
\end{proof}

Taking the rows of the matrices gives a finite list of individual
linear forms, independent of the target precision. The matrix
formulation retains the full dimension deficit. For real targets
$T\ge1$, replacing $C$ by $2C$ and applying the theorem
at $\lceil T\rceil$ gives the same conclusion. The empty
variety satisfies the assertion vacuously. As in the exact
theorem, this argument does not compute $C$, the matrices, or
the prime threshold.

\begin{corollary}
\label{cor:approximate-height}
With the matrices and constants of
Theorem~\ref{thm:approximate-subspaces}, there is a constant
$B_V\ge1$ such that every point satisfying its approximation
hypothesis and having $x\in\Q^n$ satisfies one of the following:
\[
 M_jx=0\text{ for some }j,
 \qquad\text{or}\qquad
 H([1:x_1:\cdots:x_n])\ge\frac{p^T}{B_V}.
\]
Here $H$ is the multiplicative projective height on rational points.
In particular, for rational maps $x=f(t)$ evaluated at rational
parameters, these are relations among the values $f_i(t)$.
\end{corollary}
\begin{proof}
Let $B_V$ be the maximum of the sums of absolute values of the
entries in any row of the finitely many matrices. Write
$[1:x]=[b:a_1:\cdots:a_n]$ with relatively prime integers and
$b>0$. Choose the matrix supplied by the approximation theorem.
If it does not annihilate $x$, one of its rows $q$ gives a
nonzero integer $q\cdot a$ with
\[
 v_p(q\cdot a)\ge T+v_p(b)\ge T.
\]
Consequently
$p^T\le|q\cdot a|\le B_V\max(b,|a_1|,\ldots,|a_n|)$,
which is the asserted height bound.
\end{proof}

\begin{corollary}
\label{cor:approximate-depth-subspaces}
Let $V/\overline\Q\subset(\Ga\times\Gm)^n$ have dimension
$1\le d\le n$. Fix positive real numbers $\rho_p$ such that
\[
 (p-1)\rho_p\longrightarrow\infty.
\]
There exist an integer $C\ge1$, a threshold $p_0$, and
finitely many integer matrices $M_j$ of size
$(n-d+1)\times n$ and rank $n-d+1$, depending on
$V$ and the prescribed sequence $(\rho_p)$, such that
\eqref{eq:approximate-subspaces} holds with $n-d+1$ rows
whenever, in addition,
\[
 v_p(x_i)\ge\rho_p\qquad(1\le i\le n).
\]
In particular, the assertion holds on every fixed-depth domain
$v_p(x_i)\ge r>0$. The matrices and $C$ are independent
of the target precision $T$.
\end{corollary}

\begin{proof}
Repeat the preceding contradiction argument, now enumerating the
rational $(d-1)$-dimensional subspaces. In the resulting
residue field $K_\beta$, every nonzero coordinate $\bar x_i$
has value greater than $N\alpha$ for every standard $N$:
the same inequalities hold before reduction because
$(p-1)\rho_p\to\infty$, and the value of a nonzero residue
is unchanged in the residual value group $H_\beta$.

If $\bar x\ne0$, the last assertion of
Lemma~\ref{lem:coarsening-stability} gives
\[
 \ldim_\Q\bar x+1
 \le\td_\Q\Q(\bar x,\bar y)\le d.
\]
If $\bar x=0$, its rational rank is zero and is already at
most $d-1$. In either case $\bar x$ belongs to a rational
$(d-1)$-subspace, contradicting its avoidance of every
enumerated subspace. For $d=0$, the appropriate conclusion is
instead Theorem~\ref{thm:approximate-subspaces} with $I_n$.
\end{proof}

The depth hypothesis in this corollary is imposed on every
coordinate. A single deep coordinate can disappear under the
coarsening that discards the approximation error; it then supplies
no additional rank in the residue field. Requiring every
coordinate to be deep ensures that any nonzero residual tuple
retains a deep direction.

The same compactness argument extends down to the boundary margin of
order $p^{-2}$, with constants depending only on $V$.

\begin{corollary}
\label{cor:approximate-boundary-threshold}
Let $V/\overline\Q\subset(\Ga\times\Gm)^n$ be a closed variety of
dimension $1\le d\le n$. There exist integers $C\ge1$, $M\ge1$, a
prime threshold $p_0$, and finitely many integer matrices $M_j$ of
size $(n-d+1)\times n$ and rank $n-d+1$, depending only on $V$,
such that \eqref{eq:approximate-subspaces} holds with $n-d+1$ rows for
every $p>p_0$, every integer $T\ge1$, and every
$(x,y)\in V(\Cp)$ with
\[
 v_p(x_i)\ge\frac{1+M/p}{p-1}\qquad(1\le i\le n).
\]
\end{corollary}

\begin{proof}
Enumerate the rational $(d-1)$-dimensional subspaces of $\Ga^n$ with
defining matrices $M_k$ of rank $n-d+1$ (repeating $\{0\}$ when
$d=1$). If the conclusion fails, diagonalize with $C=M=j$: choose
increasing primes $p_j$, integers $T_j\ge1$, and points
$(x^{(j)},y^{(j)})\in V(\mathbb C_{p_j})$ satisfying
$v_{p_j}(x_i^{(j)})\ge(1+j/p_j)/(p_j-1)$ and
$\min_i v_{p_j}(y_i^{(j)}-\exp_{p_j}(x_i^{(j)}))\ge jT_j$, while
$\min_a v_{p_j}((M_k x^{(j)})_a)<T_j$ for $1\le k\le j$.

Form the ultraproduct along $\{p_j\}$ and pass to the residue field
$K_\beta=\E u_\beta$ for $\beta=[T_j]\ge1$, with residual
valuation $v_{H_\beta}$ of value group $H_\beta\supseteq H_\alpha$,
as in Theorem~\ref{thm:approximate-subspaces}. Set
$F_\beta=\acl_{K_\beta}\Q(\bar x,\bar y)$ and
$A_\beta=\Span_\Q(\bar x_1,\ldots,\bar x_n)$. As in
Theorem~\ref{thm:approximate-subspaces}, $\bar y=E_{H_\beta}(\bar x)$,
$\td_\Q F_\beta\le d$, and $\bar x$ avoids every enumerated
$(d-1)$-subspace; in particular $\bar x\ne0$ and $A_\beta\ne0$.

Now use the residual valuation $w=v_{H_\beta}|_{F_\beta}$ itself
(without further coarsening by $H_\alpha$). Every fixed nonzero
rational combination $a_p$ of the coordinates $x_i^{(j)}$ satisfies
$v_p(a_p)\ge(1+\rho_p)/(p-1)$ with $\rho_p=j/p$ and
$p\rho_p=j\to\infty$ at almost all primes. As in the proof of
Proposition~\ref{prop:margin} (specifically \eqref{eq:margin-taylor}),
for every fixed $N\ge0$ we have
$v_p\bigl(\exp_p(a_p)-\sum_{k=0}^N a_p^k/k!\bigr)\ge(N+1)v_p(a_p)$ at
almost all primes. Since a remainder whose $u_\beta$-value is positive
reduces to zero in $K_\beta$ while a $u_\beta$-unit preserves its
value in $H_\beta$, both this Taylor bound and isometry descend
without loss to $(F_\beta,w,A_\beta,E_{H_\beta})$. Moreover, every
nonzero element of $A_\beta$ has positive $w$-value, so the residue
image of $A_\beta$ in $F_\beta w$ is zero and $w$ is nontrivial.
Lemma~\ref{lem:valuative} therefore gives
$d\ge\td_\Q F_\beta\ge\dim_\Q A_\beta+1$, forcing
$\ldim_\Q\bar x\le d-1$ and placing $\bar x$ in one of the
enumerated subspaces, a contradiction.
\end{proof}

\begin{remark}
\label{rem:precision-loss}
Even for a fixed rational curve of dimension strictly less than the
number of coordinates, an input precision of the form $T+N$ need not
force a rational relation to precision $T$, uniformly in $T$.
More generally, let $m\ge2$, put
\[
 E_m(T)=\sum_{k=0}^{m}\frac{T^k}{k!},
 \qquad
 V_m=\{X_2=X_1^2,\ Y_1=E_m(X_1),\ Y_2=E_m(X_2)\}
       \subset(\Ga\times\Gm)^2.
\]
This is a rational curve. Suppose an approximate rigidity statement
for $V_m$ uses a fixed finite list
$\mathcal Q\subset\Z^2\setminus\{0\}$ and requires input precision
$CT+N$ to obtain $v_p(q\cdot x)\ge T$ for some
$q\in\mathcal Q$, with $C$, $N$, the list, and the prime threshold
all independent of $T$. Then necessarily $C\ge(m+1)/2$.

Indeed, choose a prime $p>m+2$ above the proposed threshold and
dividing none of the nonzero entries of vectors in $\mathcal Q$.
For an integer $s\ge1$, set
\[
 t=p^s,\qquad x=(t,t^2),\qquad
 y=(E_m(t),E_m(t^2)).
\]
The tuple lies on $V_m$, both $y_i$ are units, and both $x_i$ lie
in $D_p$. The first omitted Taylor term uniquely has least valuation,
so
\[
 \min_i v_p\bigl(y_i-\exp_p(x_i)\bigr)=(m+1)s.
\]
For completeness, terms of degree $k$ with $m+1<k<p$ have strictly
larger valuation, while for $k\ge p$ Legendre's bound gives
$v_p(k!)\le(k-1)/(p-1)<k-m-1$.
On the other hand, for $q=(q_1,q_2)\in\mathcal Q$,
\[
 v_p(q\cdot x)=
 \begin{cases}
 s,&q_1\ne0,\\
 2s,&q_1=0.
 \end{cases}
\]
Taking $T=2s+1$, every proposed conclusion fails. If
$C<(m+1)/2$, then $(m+1)s\ge C(2s+1)+N$ for all sufficiently
large $s$, so the hypothesis holds. In particular, $m=2$ rules
out $C=1$, and hence rules out a uniform additive loss $T+N$.
The example shows that contact orders can force a multiplicative
precision loss. No effective general formula for $C$ is established
here.
\end{remark}

\section{Scalar intersections for one-dimensional algebraic groups}
\label{sec:formal-counting}

The scalar estimates admit a common formulation for one-dimensional
commutative algebraic groups. The additional datum is the restricted
$p$-power of an invariant vector field. For an elliptic curve this is
the Hasse invariant, and its vanishing removes the boundary roots
present in the multiplicative case.

Let $G/\Q$ be a smooth connected commutative algebraic group of
dimension one, with identity $e$, and let $D$ be a nonzero invariant
derivation over $\Q$. Identify $\operatorname{Lie}(G)$ with $\Ga$
using $D$, and write $\operatorname{Exp}_G(T)$ for the resulting formal
exponential. All assertions below concern the universal disc
\[
 D_p=\{T\in\Cp:v_p(T)>1/(p-1)\},\qquad v_p(p)=1.
\]
For elliptic curves this need not be the maximal convergence disc.

\begin{theorem}
\label{fg:scalar-theorem}
Let $F\in\Q(\Ga\times G)$ be regular at $(0,e)$, and suppose that
\[
 f(T)=F(T,\operatorname{Exp}_G(T))
     =\sum_{n\ge0}b_n\frac{T^n}{n!}
\]
is not identically zero. Put $m=\operatorname{ord}_0f<\infty$.
For all sufficiently large primes $p$, the function
$f_p(T)=F(T,\operatorname{Exp}_{G,p}(T))$ is defined and analytic on
$D_p$. On the reduction of $G$ write
\[
 D^p=h_pD,\qquad h_p\in\mathbb F_p.
\]
Then the following hold.
\begin{enumerate}[label=\textup{(\roman*)}]
\item The number of zeros of $f_p$ in $D_p$, counted with
  multiplicity, is at most $mp$.
\item If $m=0$, there are no zeros. If $m=1$, the only zero is
  $0$. If $m\ge2$, every nonzero zero $a$ satisfies
  \[
   \frac1{p-1}<v_p(a)\le\frac1{p-m}.
  \]
\item If $h_p=0$, there are no nonzero zeros. The origin has
  multiplicity $m$ when $m>0$.
\item Suppose $m\ge2$ and $c=(DF)(0,e)\ne0$, where $D$ acts
  on the $G$-coordinate. If $h_p\ne0$, there are exactly $p-m$
  nonzero zeros. They are simple, and each has valuation
  $1/(p-m)$.
\end{enumerate}
Here the excluded primes depend only on $G,D,F$. They include the
primes needed for an integral smooth model and the local expression
of $F$, those for which $b_m$ is not a unit, and the primes
$p\le m+1$. In \textup{(iv)} also exclude primes for which $c$
is not a unit.
\end{theorem}

\subsection{Integral derivatives and the characteristic-\texorpdfstring{$p$}{p} recurrence}

Spread out $G,e,D$ over $R=\Z[1/N]$, enlarging $N$ so that the
model is smooth of relative dimension one and $D$ is a basis of its
invariant tangent module. Choose a regular parameter $t$ at $e$ with
$Dt(e)=1$, and enlarge $N$ so that it is a formal coordinate along
the identity section. The formal flow gives
\[
 t(\operatorname{Exp}_G(T))
   =\sum_{n\ge1}\frac{(D^nt)(e)}{n!}T^n,
 \qquad (D^nt)(e)\in R.
\]
For every allowed $p$, factorial integrality implies convergence on
$D_p$. If $r=v_p(T)>1/(p-1)$, the terms of degree $n\ge2$ have
valuation at least
\[
 nr-v_p(n!)\ge nr-\frac{n-1}{p-1}>r.
\]
Thus $v_p(t(\operatorname{Exp}_{G,p}(T)))=v_p(T)$. The convergent
formal group identities define the exponential there, with image
in the formal neighborhood of $e$.

The hypothesis on $F$ permits, after a further fixed enlargement of
$N$, an expression for $F$ on an affine neighborhood of $(0,e)$
whose denominator has invertible value at that section. This
denominator remains a unit at every point of the above formal
neighborhood. Consequently $f_p$ is defined throughout $D_p$ and
agrees with its formal expansion. Put
\[
 \delta=\partial_T+D.
\]
The flow identity gives
\begin{equation}\label{fg:derivative-numerators}
 b_n=(\delta^nF)(0,e)\in R\qquad(n\ge0).
\end{equation}
Indeed, a derivation preserves the local ring obtained by inverting
functions whose values along the section are units. Repeated
derivatives therefore introduce no new exceptional primes. This
argument requires neither polynomial dependence on $T$ nor a bound
on its degree.

In characteristic $p$, the $p$-fold iterate of a derivation is a
derivation. Since $D$ is invariant, so is $D^p$; the space of
invariant derivations is one-dimensional over $\mathbb F_p$.
This gives the scalar $h_p$ in the theorem. On the rational function
field of $\Ga\times G$, the derivations $\partial_T$ and $D$
commute and $\partial_T^p=0$. Hence
\begin{equation}\label{fg:restricted-identities}
 \delta^p=h_pD,\qquad
 \delta^{p^2}=h_p\delta^p.
\end{equation}
The second identity uses $h_p^p=h_p$. Evaluation at the identity
and application of further powers of $\delta$ give
\begin{equation}\label{fg:coefficient-recurrence}
 b_{n+p(p-1)}\equiv h_pb_n\pmod p\qquad(n\ge p).
\end{equation}
If $h_p=0$, the first identity in
\eqref{fg:restricted-identities} gives the stronger conclusion
\begin{equation}\label{fg:nilpotent-coefficients}
 b_n\equiv0\pmod p\qquad(n\ge p).
\end{equation}

For $G=\Gm$ with $D=Y\partial_Y$ one has $h_p=1$, whereas
for $G=\Ga$ with $D=\partial_Y$ one has $h_p=0$. For an
elliptic curve with invariant differential $\omega$ dual to $D$,
the scalar is $\operatorname{Ha}(E,\omega)$; the identity
$D^p=\operatorname{Ha}(E,\omega)D$ is recalled explicitly in
\cite[\S3.2.2]{Howe}. In this case $h_p=0$ precisely at the
supersingular good primes.

\subsection{Counting by the first minimal coefficient}

\begin{proof}[Proof of Theorem~\ref{fg:scalar-theorem}]
The preceding discussion proves analyticity and integrality. Fix an
allowed prime, so that $p>m+1$ and $b_m$ is a unit.
First suppose $h_p\ne0$. Choose $\pi\in\Cp$ with
$\pi^{p-1}=p$, and write
\[
 f_p(\pi U)=\sum_{n\ge0}a_nU^n,\qquad
 a_n=\frac{b_n\pi^n}{n!}.
\]
If $s_p(n)$ denotes the base-$p$ digit sum, Legendre's formula
gives
\begin{equation}\label{fg:digit-valuation}
 v_p(a_n)=v_p(b_n)+\frac{s_p(n)}{p-1}.
\end{equation}
The finite values on the right lie in the nonnegative discrete set
$(p-1)^{-1}\Z$. They therefore have a minimum $\mu$, with
\[
 \mu\le\frac{m}{p-1}<1.
\]
Every minimizing index has $b_n$ a unit, since $b_n\in\Q$ and
$v_p(b_n)$ is an integer. Its digit sum is consequently the same
integer $s=(p-1)\mu\le m$.

We claim that the first minimizing index $K$ satisfies $K\le mp$.
For a minimizing index $n<p$ this is immediate. If $n\ge p$,
write $n_0=n\bmod p$ and put
\[
 n'=n_0+(s-n_0)p.
\]
The inequalities $s\le m<p-1$ show that
\[
 p\le n'\le sp\le mp,\qquad n'\le n,
 \qquad s_p(n')=s.
\]
Moreover $n-n'$ is divisible by both $p$ and $p-1$.
Repeated use of \eqref{fg:coefficient-recurrence}, starting at
$n'\ge p$, yields
\[
 b_n\equiv h_p^{(n-n')/(p(p-1))}b_{n'}\pmod p.
\]
As $h_p$ and $b_n$ are nonzero modulo $p$, $b_{n'}$ is a unit.
Thus $n'$ also minimizes \eqref{fg:digit-valuation}, proving the
claim.

Choose a sufficiently small positive rational $\varepsilon$ such
that
\[
 v_p(a_n)+n\varepsilon>\mu+K\varepsilon
 \qquad(0\le n<K).
\]
There are only finitely many constraints, and their unperturbed
inequalities are strict by the definition of $K$. For every
$n>K$, the same inequality follows from $v_p(a_n)\ge\mu$.
If $v_p(\beta)=\varepsilon$, the series $f_p(\pi\beta U)$ is
restricted and its coefficient of degree $K$ has uniquely largest
absolute value. Strassmann's theorem, including its division
argument for multiplicities, bounds its zeros in the closed unit
disc by $K$; see \cite[Theorem~10.1]{Conrad}. Any finite collection
of zeros in $D_p$ is contained in such a disc once $\varepsilon$
is small enough. This proves the bound $mp$ on the entire open
disc, with multiplicity.

For the localization assertion, if $m=0$ the constant term is a
unit and every positive-degree term has positive valuation on
$D_p$, so no zero is possible. Suppose $m\ge1$, $a\ne0$, and
$r=v_p(a)>1/(p-m)$. Terms with $m<n<p$ have value greater than
$mr$, whereas for $n\ge p$,
\[
 v_p(n!)\le\frac{n-1}{p-1}\le\frac{n-m}{p-m}
\]
implies
\[
 v_p\left(\frac{b_na^n}{n!}\right)>mr.
\]
The leading term is uniquely minimal. This proves \textup{(ii)}
without any condition on $h_p$, including the case $m=1$.

If $h_p=0$, use \eqref{fg:nilpotent-coefficients}. For a nonzero
$a\in D_p$, put $r=v_p(a)$. Again the terms $m<n<p$ have
valuation greater than $mr$. For $n\ge p$ one now has
\begin{align*}
 v_p\left(\frac{b_na^n}{n!}\right)-mr
 &\ge1+(n-m)r-\frac{n-1}{p-1}\\
 &>1+\frac{1-m}{p-1}>0.
\end{align*}
Thus no nonzero root exists. The multiplicity at zero is $m$.
This proves \textup{(iii)} and also \textup{(i)} in this case.

Finally, suppose the hypotheses of \textup{(iv)} hold with $h_p\ne 0$.
By the first identity in \eqref{fg:restricted-identities},
\begin{equation}\label{fg:degree-p-numerator}
 b_p\equiv h_p c \pmod p,
\end{equation}
so $b_p$ is a $p$-adic unit. For any $r > 1/(p-1)$ and $n > p$,
Legendre's formula yields
\begin{align*}
 v_p\left(\frac{b_n a^n}{n!}\right)-(pr-1)
 &\ge (n-p)r + 1 - v_p(n!) \\
 &> \frac{s_p(n)-1}{p-1} \ge 0,
\end{align*}
while every intermediate term with $m < n < p$ has valuation strictly
larger than $mr$. The minimum valuation can therefore be attained only
at degrees $m$ and $p$, and since these must tie at a nonzero root,
we get $r = 1/(p-m)$.

Choose $\rho^{p-m}=p$. The series
\[
 H(U)=\rho^{-m}f_p(\rho U)
\]
is restricted and integral, and only its coefficients of degrees
$m$ and $p$ are units. By Wilson's identity and
\eqref{fg:degree-p-numerator}, its reduction is
\[
 \overline H(U)=\overline{b_m/m!}\,U^m-h_p\bar c\,U^p.
\]
After removing $U^m$, this polynomial has exactly $p-m$ distinct
nonzero roots in $\overline{\mathbb F}_p$, because $p-m$ is prime
to $p$. Hensel's lemma lifts each uniquely to a simple unit root
of $H$. The valuation calculation shows that these account for
every nonzero root of $f_p$ in $D_p$.
\end{proof}

\begin{corollary}
\label{fg:finite-contact}
Suppose $F(0,e)=0$, $dF(0,e)\ne0$, and the smooth curve germ
$F=0$ is tangent to the formal exponential graph. Assume its
contact order $m$ with that graph is finite. At every sufficiently
large prime with $h_p\ne0$ there are exactly $p-m$ nonzero
intersections on $D_p$, all simple and of valuation $1/(p-m)$.
At every sufficiently large prime with $h_p=0$, the origin is
the only intersection.
\end{corollary}
\begin{proof}
Tangency means
\[
 F_T(0,e)+(DF)(0,e)=0.
\]
Thus $m\ge2$. Smoothness prevents both summands from vanishing,
so $(DF)(0,e)\ne0$. Apply
Theorem~\ref{fg:scalar-theorem}\textup{(iii)--(iv)}.
\end{proof}

The finite-contact hypothesis is essential in this generality:
for $G=\Ga$ and $F(T,Y)=Y-T$, the curve itself is the exponential
graph. For elliptic curves the corollary distinguishes ordinary
from supersingular good primes and requires no hypothesis on the
endomorphism ring. The non-CM hypothesis enters only in the
multivariable rigidity results below.

When the first transverse derivative $(DF)(0,e)$ vanishes, a simple
lexicographic jet minimization yields the exact number of nonzero zeros
in $D_p$ counted with multiplicity at all large primes with $h_p\ne0$.

\begin{proposition}
\label{prop:exact-scalar-count}
Keep the hypotheses and notation of Theorem~\ref{fg:scalar-theorem},
with $q=(0,e)$, $\delta=\partial_T+D$, $b_n=(\delta^n F)(q)$, and
$m=\operatorname{ord}_{T=0}F(T,\operatorname{Exp}_G T)<\infty$. Define
the pair of integers
\[
 (r,k)=\min_{\mathrm{lex}}\bigl\{(s,j):0\le j\le s\le m,\
 (\delta^{s-j}D^j F)(q)\ne0\bigr\}.
\]
For every sufficiently large prime $p$ with $h_p\ne0$, the exact number
of nonzero zeros of $f_p(T)=F(T,\operatorname{Exp}_{G,p}T)$ in $D_p$,
counted with multiplicity, is
\begin{equation}\label{fg:exact-scalar-count}
 r+(p-1)k-m.
\end{equation}
\end{proposition}

\begin{proof}
The pair $(m,0)$ is admissible since $(\delta^m F)(q)=b_m\ne0$, so the
minimum exists with $0\le k\le r\le m$; because $\delta$ and $D$ commute
and span the tangent space at $q$, the integer $r$ is the ordinary order
of vanishing of $F$ at $q$. Exclude $p\le m+1$, the bad primes of
Theorem~\ref{fg:scalar-theorem}, and the finitely many primes at which
any nonzero jet $(\delta^{s-j}D^j F)(q)$ with $0\le j\le s\le m$ fails
to be a $p$-adic unit.

Over $\mathbb F_p$, the operators $\bar\delta$ and $\bar D$ commute and
satisfy $\bar\delta^p=h_p\bar D$ and $\bar D^p=h_p\bar D$. Because
$h_p\in\mathbb F_p$ is fixed by Frobenius, induction gives
$\bar\delta^{p^i}=h_p^i\bar D$ for every $i\ge1$. Writing a nonnegative
integer in base $p$ as $n=\sum_{i\ge0}n_i p^i$ ($0\le n_i<p$) and
setting $s=\sum_{i\ge0}n_i$ and $j=\sum_{i\ge1}n_i$ (so $n_0=s-j$), we
obtain
\[
 \bar b_n
 = h_p^{\sum_{i\ge1}in_i}\,\overline{(\delta^{s-j}D^j F)(q)}
 \quad\text{in }\mathbb F_p.
\]
Choose $\pi\in\Cp$ with $\pi^{p-1}=p$. By Legendre's formula, the
degree-$n$ coefficient of $f_p(\pi U)$ has valuation
$v_p(b_n)+s/(p-1)$. At $n=m<p$ this value is $m/(p-1)<1$, so the global
minimum across all $n\ge0$ is strictly less than $1$ and can be attained
only by indices with $v_p(b_n)=0$ and $s\le m$. Since $h_p\ne0$ in
$\mathbb F_p$ and every nonzero tested jet is a unit, the formula for
$\bar b_n$ shows that the smallest achievable weight $s$ with
$v_p(b_n)=0$ is precisely $r$. Among all indices $n$ of weight $r$ with
$v_p(b_n)=0$, one has $j\ge k$ and
\[
 n = (r-j)+\sum_{i\ge1}n_i p^i \ge (r-j)+jp \ge (r-k)+kp =: K,
\]
with equality uniquely at $n=K$ (which has valid base-$p$ digits
$n_0=r-k<p$ and $n_1=k<p$ since $r\le m<p-1$).

Choose a rational $0<\varepsilon<1/((K+1)(p-1))$ and take
$\rho_\varepsilon\in\Cp$ of valuation $\varepsilon$. The degree-$n$
coefficient of the restricted series $f_p(\pi\rho_\varepsilon U)$ has
valuation
\[
 v_p(b_n)+\frac{s_p(n)}{p-1}+n\varepsilon.
\]
Before rescaling, each index $n<K$ lies at least $1/(p-1)$ above the
minimum, whereas $K\varepsilon<1/(p-1)$. For $n>K$, rescaling strictly
increases the valuation relative to index $K$. Thus $K$ is the unique
minimizing index, including when $K=0$. By the closed-disc Newton
polygon theorem \cite[Theorem~3.9]{Benedetto}, $f_p$ has exactly $K$
zeros, counted with multiplicity, on $\{T\in\Cp:v_p(T)\ge1/(p-1)+\varepsilon\}$.
These nested closed discs exhaust $D_p$ as $\varepsilon$ decreases to
zero, so $f_p$ has exactly $K$ zeros in $D_p$ counted with multiplicity.
Subtracting the multiplicity $m$ at the origin leaves
$K-m=r+(p-1)k-m$ nonzero zeros.
\end{proof}

When $m=0$ or $k=0$ we have $r=m$ and \eqref{fg:exact-scalar-count}
gives zero nonzero roots; when $m\ge2$ and $(DF)(q)\ne0$, the minimizing
pair is $(1,1)$ and the formula recovers $p-m$. As an example with
vanishing first transverse derivative, take $F(T,Y)=(Y-1-T)^2+T^3$ on
$\Ga\times\Gm$: here $m=3$ and $(r,k)=(2,2)$, giving $2p-3$ nonzero
zeros in $D_p$ (with multiplicity) for all sufficiently large $p$.

\section{Consequences and sharpness}\label{sec:consequences}

Section~\ref{subsec:depth-bounds} showed that, outside finitely many fixed rational hyperplanes, every coordinate satisfies $v_p(x_i) \le B_V/(p-1)$ and at least one satisfies $v_p(x_i) - 1/(p-1) \le B_V/(p(p-1))$ for a constant $B_V > 0$ depending only on $V$. We now give a finite subspace cover under a lower bound on the distance of every coordinate from the boundary, refine the covering dimension to $\dim V-1$, prove sharpness for every Taylor truncation $E_k$, and derive exact counting and elimination consequences. All varieties over $\overline\Q$ are defined over a number field, and adjoining their defining coefficients does not change transcendence degrees over $\Q$.

The same valuative lemma gives a refinement closer to the convergence
boundary. It needs only an additional Taylor estimate, not a new
lifting argument.

\begin{proposition}
\label{prop:margin}
Let $\rho_p>0$ satisfy $p\rho_p\to\infty$, and let
$V/\overline\Q\subset(\Ga\times\Gm)^n$ be fixed with
$\dim V\le n$. There are a finite set
$\mathcal Q_{V,\rho}\subset\Z^n\setminus\{0\}$ and a
threshold $p_0(V,\rho)$ such that all exponential points on
$V$ satisfying
\begin{equation}\label{eq:vanishing-margin}
 v_p(x_i)\ge\frac{1+\rho_p}{p-1}\qquad(1\le i\le n)
\end{equation}
satisfy one of these rational character relations once
$p>p_0(V,\rho)$. In particular, the conclusion holds for every
fixed $c>1$ on $v_p(x_i)\ge c/(p-1)$, by taking
$\rho_p=c-1$. Corollary~\ref{cor:finite-boundary-threshold}
below shows that the finite list can in fact be chosen independently
of the margin sequence.
\end{proposition}
\begin{proof}
Fix $N\ge0$. For all sufficiently large $p>N+1$,
\[
 \rho_p(p-N-1)\ge N.
\]
If $v_p(a)\ge(1+\rho_p)/(p-1)$, then
\begin{equation}\label{eq:margin-taylor}
 v_p\left(\exp_p(a)-\sum_{k=0}^{N}\frac{a^k}{k!}\right)
 \ge(N+1)v_p(a).
\end{equation}
Indeed, for $N+1\le k<p$, the denominator is a unit. For
$k\ge p$, the displayed condition gives
\[
 v_p(k!)\le\frac{k-1}{p-1}
 \le\frac{(1+\rho_p)(k-N-1)}{p-1}
 \le(k-N-1)v_p(a).
\]
Taking the convergent sum proves \eqref{eq:margin-taylor}. The prime
threshold may depend on $N$; all fixed Taylor inequalities
nevertheless hold in one nonprincipal ultraproduct.

For a nonzero ultraproduct tuple, set
$F=\acl_{\E}\Q(x,y)$ and $A=\Span_{\Q}x$. Use the
original valuation $v|_F$, with no coarsening. Every fixed
rational combination of the coordinates satisfies the same depth
bound at almost all primes, so $A\subset\fm_v$.
The exponential homomorphism on $A$ takes values in $F$,
because its values are algebraic over $\Q(y)$. The isometry
\eqref{eq:padic-isometry} and \eqref{eq:margin-taylor} allow us to
apply Lemma~\ref{lem:valuative}. The residue image of $A$ is
zero and the valuation on $F$ is nontrivial. Consequently,
\begin{equation}\label{eq:margin-rank}
 \td_{\Q}\Q(x,y)\ge\ldim_{\Q}x+1.
\end{equation}
The usual diagonal argument against a finite list of integer
relations proves the proposition. Zero tuples satisfy any nonzero
relation and are handled separately.
\end{proof}

\begin{corollary}
\label{cor:finite-boundary-threshold}
Let $V/\overline\Q\subset(\Ga\times\Gm)^n$ be fixed of
dimension $1\le d\le n$. There are an integer $M(V)\ge1$,
a prime threshold $p_0(V)$, and finitely many rational linear
subspaces $L_1,\ldots,L_m\subset\Ga^n$, each of dimension
$d-1$, such that
\[
 \begin{gathered}
 p>p_0(V),\qquad (x,\exp_p x)\in V(\Cp),\qquad
 v_p(x_i)\ge\frac{1+M(V)/p}{p-1}\quad(1\le i\le n)
 \\
 \Longrightarrow\qquad x\in\bigcup_{j=1}^m L_j(\Cp).
 \end{gathered}
\]
Thus the same finite list works for every sequence in
Proposition~\ref{prop:margin}, with only the prime threshold
depending on that sequence.
\end{corollary}
\begin{proof}
Enumerate the rational $(d-1)$-dimensional subspaces; when
$d=1$, repeat $\{0\}$. If the assertion fails, choose
increasing primes $p_j$ and exponential points on $V$ whose
additive tuples avoid the first $j$ subspaces and satisfy
\[
 v_{p_j}(x_i^{(j)})\ge
 \frac{1+j/p_j}{p_j-1}\qquad(1\le i\le n).
\]
This choice is possible by applying the failure with $M=j$,
the first $j$ subspaces, and an arbitrarily large prime
threshold. Along this sequence the margin satisfies
$p_j\rho_{p_j}=j\to\infty$. The Taylor and valuative
argument proving \eqref{eq:margin-rank} therefore gives
$\ldim_{\Q}x\le d-1$ for the nonzero ultraproduct tuple.
It lies in one rational $(d-1)$-dimensional subspace, whose
finitely many defining equations transfer to almost all factors.
This contradicts the diagonal choice. Finally, any sequence with
$p\rho_p\to\infty$ eventually has
$\rho_p\ge M(V)/p$.
\end{proof}

Notice that the compactness proof does not compute the fixed-variety
threshold $M(V)$ or the finite list (nor does it require an explicit
Taylor certificate). When $d=0$,
Corollary~\ref{cor:rational-subspaces} already forces $x=0$ for all
sufficiently large $p$, even on the full convergence domain.

\begin{corollary}
\label{cor:depth-subspaces}
Let $V/\overline\Q\subset(\Ga\times\Gm)^n$ be a closed
variety of dimension $1\le d\le n$.
\begin{enumerate}[label=\textup{(\roman*)}]
\item There are finitely many rational linear subspaces of dimension
$d-1$ whose union contains the zero tuple and, for every
$r>0$, the additive tuples of all exponential points on $V$
with at least one nonzero coordinate satisfying $v_p(x_i)\ge r$,
once $p>p_0(V,r)$.
\item There is a finite collection of rational linear subspaces of
dimension $d-1$ such that, for every positive sequence
$\rho_p$ with $p\rho_p\to\infty$, their union contains
all additive tuples of exponential points on $V$ satisfying
\eqref{eq:vanishing-margin}, once $p>p_0(V,\rho)$. In
particular, this applies to every fixed multiplicative margin
$v_p(x_i)\ge c/(p-1)$, $c>1$.
\end{enumerate}
The subspaces in \textup{(i)} are independent of $r$; those in
\textup{(ii)} are independent of the sequence $\rho$.
\end{corollary}
\begin{proof}
For \textup{(i)}, enumerate the rational subspaces of dimension
$d-1$ (repeating $\{0\}$ when $d=1$). If no finite subcollection
works uniformly in $r$, then for each $j\ge1$ there exist $r_j>0$
and arbitrarily large primes admitting a nonzero exponential point on
$V$ that avoids the first $j$ subspaces and has some nonzero
coordinate of valuation at least $r_j$. Choose strictly increasing
primes $p_j$ with $(p_j-1)r_j>j$. Passing to a subsequence on which
a fixed coordinate has this property, the corresponding ultraproduct
coordinate is nonzero and satisfies \eqref{eq:deep}.
Equation~\eqref{eq:deep-rank} then gives $\ldim_{\Q}x\le d-1$,
placing $x$ in one of the enumerated subspaces and contradicting the
diagonal choice as in Corollary~\ref{cor:rational-subspaces}.
Assertion \textup{(ii)} is
Corollary~\ref{cor:finite-boundary-threshold}.
\end{proof}

\subsection{Sharpness at the convergence boundary}
\label{subsec:scalar-sharpness}

The strict dimension inequality in the full-domain theorem cannot
be replaced by a weak inequality. Taylor truncation curves also show
that the finite boundary threshold must depend on the variety.

\begin{proposition}\label{prop:scalar-sharpness}
For every odd prime $p$, the equation $\exp_p(a)=1+a$ has
exactly $p-2$ nonzero solutions in $D_p$. All are simple and
satisfy
\[
 v_p(a)=\frac{1}{p-2}.
\]
More generally, fix $k\ge1$ and put
\[
 E_k(T)=\sum_{j=0}^{k}\frac{T^j}{j!},\qquad
 V_k=\{(X,Y)\in\Ga\times\Gm:Y=E_k(X)\}.
\]
For every prime $p>k+1$, the equation
$\exp_p(a)=E_k(a)$ has exactly $p-k-1$ nonzero roots in
$D_p$. All are simple and have valuation
\begin{equation}\label{eq:truncation-root-depth}
 v_p(a)=\frac{1}{p-k-1}
 =\frac{1+\rho_{k,p}}{p-1},\qquad
 \rho_{k,p}=\frac{k}{p-k-1},\qquad
 p\rho_{k,p}\longrightarrow k.
\end{equation}
\end{proposition}
\begin{proof}
Write
\[
 f_{k,p}(T)=\exp_p(T)-E_k(T)
          =\sum_{j\ge k+1}\frac{T^j}{j!}.
\]
Suppose $a\ne0$ is a root and put
$r=v_p(a)>1/(p-1)$ and $\eta=r-1/(p-1)>0$.
Among $k+1\le j<p$, the denominator is a unit, so only
$j=k+1$ can attain the minimum term valuation. Write $s_p(j)$
for the sum of the base-$p$ digits of $j$. Legendre's
formula gives, for $j\ge p$,
\[
 jr-v_p(j!)=j\eta+\frac{s_p(j)}{p-1}.
\]
Since $s_p(j)\ge1$, this value is strictly greater for every
$j>p$ than the value $p\eta+1/(p-1)=pr-1$ at $j=p$.
The convergent series can vanish only if its minimum term valuation
occurs at least twice. Hence
$(k+1)r=pr-1$, proving
$r=1/(p-k-1)$.

Choose $\pi\in\overline{\Q}_p$ with
$\pi^{p-k-1}=p$, and consider the restricted series
\[
 H_{k,p}(U)=\pi^{-(k+1)}f_{k,p}(\pi U).
\]
Its coefficient valuations tend to infinity, and the preceding
comparisons show that they are zero exactly in degrees $k+1$
and $p$. Wilson's congruence gives
\[
 \overline{H_{k,p}}(U)
   =\frac{U^{k+1}}{(k+1)!}-U^p
   \quad\hbox{in }\overline{\mathbb F}_p[U],
\]
because the degree-$p$ coefficient is
$p/p!=1/(p-1)!\equiv-1\pmod p$.
The nonzero residue roots are exactly
\[
 u^{p-k-1}=\frac{1}{(k+1)!}.
\]
There are $p-k-1$ of them, and each is simple: the derivative
of the reduced polynomial at such a root is $u^k/k!\ne0$.
Hensel's lemma for restricted series lifts each uniquely to a unit
root. Any two lifts in the same residue class would have a unit
difference quotient, so uniqueness holds among all units of
$\cO_{\Cp}$. The valuation computation shows that every
nonzero root in $D_p$ occurs in this way. Finally,
\[
 f'_{k,p}(a)=\exp_p(a)-E_{k-1}(a)
           =\frac{a^k}{k!}\ne0,
\]
so every nonzero root is simple. Taking $k=1$ gives the first statement.
\end{proof}

For any $n\ge1$, the fixed $n$-dimensional variety
\[
 V_{k,n}=\{Y_i=E_k(X_i):1\le i\le n\}
       \subset(\Ga\times\Gm)^n
\]
contains the exponential grid $S_{k,p}^{\,n}$, where
$S_{k,p}$ is the set of $p-k-1$ nonzero scalar roots.
A nonzero rational linear equation contains at most
$(p-k-1)^{n-1}$ grid points: fixing all coordinates except one
with a nonzero coefficient leaves at most one choice. Thus a fixed
list of $m$ such equations fails to cover the grid whenever
$p-k-1>m$. For $k=1$, this refutes the full-domain
conclusion at $\dim V=n$, with depth difference
\[
 \min_i\bigl(v_p(x_i)-\alpha_p\bigr)=\frac{1}{p-2}-\frac{1}{p-1}
 =\frac{1}{(p-2)(p-1)}\sim p^{-2}.
\]
In particular, the upper bound $B_V/(p(p-1))$ in Corollary~\ref{cor:boundary-distance} (\eqref{eq:boundary-distance}) cannot be improved to $o(p^{-2})$, even for this fixed variety.

More precisely, suppose $\rho_p>0$ and
$\limsup_{p\to\infty}p\rho_p=C<\infty$. Choose an integer
$k>C$. For all sufficiently large $p$,
$\rho_p<k/p<k/(p-k-1)=\rho_{k,p}$, so the entire grid
satisfies the proposed lower depth bound
$v_p(x_i)\ge(1+\rho_p)/(p-1)$. It admits no finite eventual
list of rational character relations. This shows why a theorem
uniform over all fixed varieties cannot replace
$p\rho_p\to\infty$ by an arbitrary bounded margin. It does
not contradict Corollary~\ref{cor:finite-boundary-threshold},
whose constant depends on $V$. Indeed, any such constant for
$V_k$ must satisfy $M(V_k)>k$, since
$p\rho_{k,p}>k$ at every relevant prime. At the endpoint
$p\rho_p\to k$, the limit alone does not say whether the
roots of $V_k$ meet the depth bound: the exact comparison is
$\rho_p\le\rho_{k,p}$.

\subsection{Exponential-polynomial equations}
\label{subsec:exponential-polynomials}

A system of exponential-polynomial equations with fixed rational
coefficients and integer linear frequencies can be written
\[
 P_j(x,\exp_p x)=0\qquad(1\le j\le r),
 \quad P_j\in\Q[X_1,\ldots,X_n,Y_1^{\pm1},\ldots,Y_n^{\pm1}].
\]
Let $V$ be its common algebraic zero locus. If $\dim V=d<n$,
Corollary~\ref{cor:rational-subspaces} confines all its exponential solutions,
for sufficiently large primes, to finitely many fixed rational subspaces
of additive dimension at most $d$. This reduces the equations to finitely
many systems in at most $d$ additive variables. The proof does not compute
these subspaces or the exceptional primes. For one equation in $n>1$
variables, the algebraic zero locus generally has dimension $2n-1$, so
this dimension hypothesis is not automatic.

\begin{corollary}
\label{cor:nonlinear-projection}
Let $n\ge2$, let $V/\Q\subset(\Ga\times\Gm)^n$ be a closed variety
of dimension at most one, and let $Z\subset\mathbb A^n$ be the Zariski
closure of its additive projection. Suppose that $Z$ contains no line
through the origin defined over $\Q$. Then, for all sufficiently large
primes, every exponential point on $V$ has additive tuple zero.
In particular, if $(0,1)\notin V$, there are no exponential points on $V$
at these primes.
\end{corollary}
\begin{proof}
The finite-subspace conclusion confines the additive tuple to finitely
many rational lines through zero (and possibly the zero subspace).
Each of their intersections with $Z$ is zero-dimensional, hence has
finitely many geometric points, all defined over $\overline{\Q}$.
Consequently, every additive coordinate belongs to a fixed finite set of
algebraic numbers. Outside a finite set of rational primes, every nonzero
number in this set is a $p$-adic unit under every embedding into $\Cp$.
No such number lies in $D_p$, so all additive coordinates must vanish.
\end{proof}

For a scalar equation, Proposition~\ref{prop:margin} implies that any
nonzero roots approach the convergence boundary as the prime grows.
An elementary Taylor estimate makes this localization effective for
fixed rational frequencies.

\begin{proposition}
\label{prop:scalar-localization}
Let $\lambda_1,\ldots,\lambda_s\in\Q$ be distinct, and let
$A_1,\ldots,A_s\in\Q[T]$ be nonzero. Set
\[
 f(T)=\sum_{j=1}^s A_j(T)e^{\lambda_jT}\in\Q[[T]],
 \qquad m=\operatorname{ord}_{T=0}f(T).
\]
The integer $m$ is finite and effectively computable. For all sufficiently
large primes, the corresponding $p$-adic exponential polynomial
$f_p(T)=\sum_j A_j(T)\exp_p(\lambda_jT)$ has no zeros in $D_p$ if
$m=0$, and has zero as its only zero in $D_p$ if $m=1$. If $m\ge2$,
every nonzero zero $a\in D_p$ satisfies
\[
 \frac1{p-1}<v_p(a)\le\frac1{p-m}.
\]
One may take every prime $p>m$ for which all coefficients of the $A_j$
and all $\lambda_j$ are $p$-integral and $f^{(m)}(0)$ is a $p$-adic unit.
\end{proposition}
\begin{proof}
Distinct formal exponentials are linearly independent over $\Q[T]$,
so $f\ne0$. Also, $f$ satisfies the monic constant-coefficient
linear differential equation
\[
 \prod_{j=1}^s\left(\frac d{dT}-\lambda_j\right)^{\deg A_j+1}f=0.
\]
Thus $m<\sum_j(\deg A_j+1)$, and finitely many rational derivatives
compute $m$ and the indicated exceptional primes.

Write $f(T)=\sum_{k\ge0}b_kT^k/k!$. Under the stated integrality
conditions, the product rule gives $b_k\in\Z_p$ for every $k$, and
$b_m$ is a unit. If $m=0$, reduction modulo the maximal ideal gives
$f_p(a)\equiv b_0\ne0$ for every $a\in D_p$.
Suppose $m\ge1$, $a\ne0$, and $v_p(a)=r>1/(p-m)$.
For $m<k<p$, the degree-$k$ term has value strictly larger than $mr$.
For $k\ge p$, Legendre's formula gives
\[
 v_p(k!)\le\frac{k-1}{p-1}\le\frac{k-m}{p-m},
 \qquad
 v_p\left(\frac{b_ka^k}{k!}\right)>mr.
\]
The convergent series therefore has a unique term of least valuation,
namely its degree-$m$ term, and cannot vanish. This proves the bound;
when $m=1$, it excludes every nonzero element of $D_p$.
\end{proof}

The same estimate gives a constructive result when the term of degree
$p$ has a unit numerator.

\Needspace{13\baselineskip}
\begin{corollary}
\label{cor:scalar-lifting}
In the preceding proposition, suppose $m\ge2$ and
\[
 c=\sum_{j=1}^s\lambda_jA_j(0)\ne0.
\]
For every sufficiently large prime $p$, the equation $f_p(a)=0$ has
exactly $p-m$ nonzero solutions in $D_p$, besides the root zero of
multiplicity $m$. The nonzero roots are simple, have valuation $1/(p-m)$,
and are obtained by Hensel lifting after the rescaling $a=\pi U$, where
$\pi^{p-m}=p$. It suffices to impose the preceding prime conditions,
$p>\max_j\deg A_j$, and $c\in\Z_p^\times$.
\end{corollary}
\begin{proof}
Write $f(T)=\sum_{k\ge0}b_kT^k/k!$. The stated prime conditions
make every $b_k$ integral and $b_m$ a unit. The product rule,
$p>\max_j\deg A_j$, and Fermat's identity on the rational
residues give
\[
 b_p\equiv\sum_j\lambda_jA_j(0)=c\pmod p.
\]
Thus $b_p$ is a unit. The degree-$m$/degree-$p$ comparison
and Hensel argument in the proof of
Theorem~\ref{fg:scalar-theorem}\textup{(iv)} use only these
integrality conditions and $p>m$. They show that every nonzero
root has valuation $1/(p-m)$, and that the rescaled series has
reduction
\[
 \overline{b_m/m!}\,U^m-\bar c\,U^p.
\]
Its $p-m$ nonzero simple residue roots lift uniquely and account
for all the nonzero roots.
\end{proof}

For $f(T)=P(T,e^T)$, with $P\in\Q[T,Y^{\pm1}]$, the coefficient
$c$ is $\partial_Y P(0,1)$. If $P=0$ is smooth at $(0,1)$ and tangent
there to the exponential graph, then $m\ge2$ and $c\ne0$:
indeed, $P_T(0,1)+P_Y(0,1)=0$, while the two derivatives cannot both
vanish. Thus the lifting criterion applies to every such smooth
algebraic tangency.

For $f(T)=e^T-1-T$, one has $m=2$ and $c=1$, recovering the roots
constructed in Proposition~\ref{prop:scalar-sharpness}. The lifting
criterion is an elementary complement to the ultraproduct results;
the latter alone do not compute the roots or the rational subspaces
in the multivariable reduction.

\subsection{Counting exponential points on curves}
\label{subsec:curve-counting}

The finite-subspace conclusion also yields an unconditional counting
bound for curves. We first record the one-variable estimate it needs.

\begin{lemma}
\label{lem:exp-polynomial-count}
Let
\[
 f(T)=\sum_{a\in A}P_a(T)\exp(aT),
 \qquad A\subset\Z\text{ finite},\qquad P_a\in\Q[T],
\]
be nonzero as a formal power series, and put $h=\operatorname{ord}_{T=0}f$.
For every sufficiently large prime $p$, the corresponding analytic
function $f_p$ has at most $hp$ distinct zeros in $D_p$.
In particular, it has no such zeros if $h=0$.
\end{lemma}
\begin{proof}
Apply Theorem~\ref{fg:scalar-theorem} to $G=\Gm$,
$D=Y\partial_Y$, and
$F(T,Y)=\sum_{a\in A}P_a(T)Y^a$.
This Laurent polynomial is regular near $(0,1)$, its formal
composition is $f$, and the restricted $p$-power coefficient is
$h_p=1$. The theorem gives the stated bound.
\end{proof}

\begin{corollary}
\label{cor:curve-counting}
Let $n\ge1$ and let $V/\Q\subset(\Ga\times\Gm)^n$ be a
fixed closed variety with $\dim V\le1$. There are constants
$C_V>0$ and $p_0(V)$ such that, for every prime $p>p_0(V)$,
\[
 \#\{x\in D_p^n:(x,\exp_p x)\in V(\Cp)\}\le C_Vp.
\]
\end{corollary}
\begin{proof}
For $\dim V=0$, Corollary~\ref{cor:rational-subspaces} leaves
only the zero tuple. The empty variety is immediate. Suppose therefore
that $\dim V=1$. For $n>1$, that corollary supplies finitely
many rational lines; for $n=1$, take the single line $\Ga$.
Choose primitive integer direction vectors $a_j\in\Z^n$.
On such a line write $x=a_jt$. Primitivity implies $t\in D_p$
whenever $x\in D_p^n$.

The map
\[
 \Ga\times\Gm\longrightarrow(\Ga\times\Gm)^n,
 \qquad (T,Z)\longmapsto(a_jT,Z^{a_j})
\]
is a closed embedding: an integer vector $b_j$ with
$b_j\cdot a_j=1$ recovers $T=b_j\cdot X$ and
$Z=Y^{b_j}$. Its two-dimensional image cannot be contained in
$V$. Consequently some rational equation of $V$ pulls back
to a nonzero Laurent polynomial $F_j(T,Z)$.

The exponential polynomial $f_j(T)=F_j(T,\exp T)$ is nonzero.
Indeed, the functions $\exp(aT)$, for distinct integers $a$,
are linearly independent over $\Q[T]$: applying the operators
$\prod_{b\ne a}(\partial_T-b)^{\deg P_b+1}$ isolates a nonzero
polynomial multiple of $\exp(aT)$.
Every exponential point on $V$ with additive tuple on the chosen
line gives a zero of $f_{j,p}$. Lemma~\ref{lem:exp-polynomial-count}
bounds their number by $h_jp$, where
$h_j=\operatorname{ord}_{T=0}f_j$. Sum over the finitely many lines.
\end{proof}

The preceding proof does not compute the prime threshold, which enters
through the compactness selection of the rational lines in
Corollary~\ref{cor:rational-subspaces} (although the coefficients of the
eventual linear count below are effectively computable; see
Remark~\ref{rem:compute-AB}). Combining
Proposition~\ref{prop:exact-scalar-count} with a squarefree reduction
upgrades the upper bound in Corollary~\ref{cor:curve-counting} to an
exact linear formula in $p$ for all sufficiently large primes.

\begin{theorem}
\label{thm:curve-exact-linear}
Let $n\ge1$ and let $V/\Q\subset(\Ga\times\Gm)^n$ be a fixed closed
variety of dimension at most one. There exist integers $A\ge0$ and
$B$ (depending only on $V$) such that, for every sufficiently large
prime $p$,
\begin{equation}\label{eq:curve-exact-linear}
 \#\{x\in D_p^n:(x,\exp_p x)\in V(\Cp)\} = Ap + B.
\end{equation}
In particular, if $V$ has nonzero exponential points in $D_p^n$ at
arbitrarily large primes, then $A\ge1$ and the count grows linearly at
every sufficiently large prime.
\end{theorem}

\begin{proof}
For $\dim V\le0$, Corollary~\ref{cor:rational-subspaces} leaves at
most the origin, giving $A=0$ and $B=\mathbf{1}_{(0,\mathbf{1})\in V}$.
Assume now that $\dim V=1$, and let $L_a=\Q a$ run over the finitely
many distinct rational lines furnished by
Corollary~\ref{cor:rational-subspaces} (or the whole line $\Ga$ if
$n=1$), with primitive direction vectors $a\in\Z^n$. For each $a$,
pull $V$ back along the closed embedding
$\psi_a:(T,Y)\mapsto(aT,Y^a)$ to obtain a closed subvariety
$W_a\subset\Ga\times\Gm$ of dimension at most one. Since $a$ is
primitive, $aT\in D_p^n$ if and only if $T\in D_p$. The isolated
(zero-dimensional) points of $W_a$ form a fixed finite algebraic set,
so all of their nonzero $T$-coordinates are $p$-adic units outside
finitely many primes and never lie in $D_p$ for large $p$.

Because $\Q[T,Y^{\pm1}]$ is a unique factorization domain and
$\operatorname{char}\Q=0$, the union of the one-dimensional components
of $W_a$ is defined over $\Q$ by a single squarefree Laurent
polynomial $P_a\in\Q[T,Y^{\pm1}]$ (taking $P_a=1$ when empty), which
remains squarefree over $\overline\Q$. By the exponential-polynomial
independence noted in Corollary~\ref{cor:curve-counting}, the formal
series $P_a(T,e^T)$ is nonzero.

Put $\delta=\partial_T+Y\partial_Y$ on $\overline\Q[T,Y^{\pm1}]$. We
claim that no irreducible nonunit $R\in\overline\Q[T,Y^{\pm1}]$
divides $\delta R$. Write $R=\sum_j R_j(T)Y^j$ with
$R_j\in\overline\Q[T]$. If $\delta R=0$, then $R_j'=-jR_j$ for
every $j$, which forces $R_j=0$ for $j\ne0$ and $R_0$ constant,
contradicting that $R$ is a nonunit. If $\delta R=SR\ne0$ for some
$S\in\overline\Q[T,Y^{\pm1}]$, comparing the smallest and largest
$Y$-exponents shows that $S$ must lie in $\overline\Q[T]$, because
$\delta$ does not enlarge the $Y$-support of $R$. Comparing the
coefficients of $Y^j$ then yields $R_j'=(S-j)R_j$; whenever
$R_j\ne0$, comparing $T$-degrees forces $S=j$ (constant) and
$R_j$ constant, so only a single monomial $cY^S$ survives and $R$
is again a unit.

Since $P_a$ is squarefree over $\overline\Q$, it follows that
$\gcd(P_a,\delta P_a)=1$ in $\overline\Q[T,Y^{\pm1}]$. Hence
$P_a=\delta P_a=0$ defines a fixed finite algebraic set in
$\Ga\times\Gm$, whose nonzero $T$-coordinates are $p$-adic units
for all sufficiently large $p$. Any multiple root $T\in D_p$ of
$P_a(T,\exp_p T)$ satisfies $P_a(T,\exp_p T)=(\delta P_a)(T,\exp_p T)=0$,
so for sufficiently large $p$ every nonzero root in $D_p$ is simple.

Multiplying $P_a$ by a suitable power $Y^M$ clears negative
$Y$-exponents without changing the zero locus on $\Gm$ or the triple
$(r_a,k_a,m_a)$ of Proposition~\ref{prop:exact-scalar-count} (since
$Y^M(0,1)=1$ and all derivatives of $P_a$ of total order less than
$r_a$ vanish at $(0,1)$). Applying
Proposition~\ref{prop:exact-scalar-count} with $G=\Gm$ ($h_p=1$)
gives exactly $r_a+(p-1)k_a-m_a$ distinct nonzero roots on $L_a$ for
large $p$. Since distinct lines $L_a$ meet only at the origin,
summing over $a$ yields
\[
 \#\{x\in D_p^n:(x,\exp_p x)\in V(\Cp)\}
 = \mathbf{1}_{(0,\mathbf{1})\in V}
   + \sum_a\bigl(r_a+(p-1)k_a-m_a\bigr)
 = Ap + B,
\]
with $A=\sum_a k_a\ge0$ and
$B=\mathbf{1}_{(0,\mathbf{1})\in V}+\sum_a(r_a-k_a-m_a)$. Finally,
if $A=0$ then every $k_a=0$, which forces $r_a=m_a$ and leaves no
nonzero solutions for large $p$, proving the final dichotomy.
\end{proof}

For the fixed diagonal curve $X_i=X_1, Y_i=Y_1$ ($2\le i\le n$),
$Y_1=1+X_1$, Proposition~\ref{prop:scalar-sharpness} gives $1+(p-2)=p-1$
points for every odd prime $p$ (matching the eventual formula of
Theorem~\ref{thm:curve-exact-linear}); for the squarefree plane curve
$(Y-1-X)^2+X^3=0$ from the remark after
Proposition~\ref{prop:exact-scalar-count}, including the origin gives
$2p-2$ distinct exponential points for all sufficiently large $p$.

\begin{remark}
\label{rem:compute-AB}
Although the preceding proof of Theorem~\ref{thm:curve-exact-linear} does
not compute the prime threshold, the coefficients $A$ and $B$ are
effectively computable from defining equations of $V/\Q$. Let
$Z\subset\Ga^n$ be the Zariski closure of the additive projection of
$V$. Since $\dim Z\le1$, the rational lines through the origin
contained in $Z$ form a finite set of irreducible components of $Z$,
computable by elimination and decomposition over $\Q$. Any other
rational line $L$ in the finite cover used in
Theorem~\ref{thm:curve-exact-linear} meets $Z$ in a finite algebraic
set, every nonzero point of which has a $p$-adic unit coordinate for
all sufficiently large $p$ and hence cannot lie in $D_p^n$.
Conversely, any additional rational line component of $Z$ through the
origin contributes only actual graph points of $V$. For the count away
from the origin we may therefore sum over the rational line components of
$Z$ through zero, choosing one primitive direction $a$ per line; we
count the origin separately. For each such direction $a$, taking the
squarefree part of the greatest common divisor in $\Q[T,Y^{\pm1}]$ of
the nonzero pullbacks of the defining equations of $V$ along
$(T,Y)\mapsto(aT,Y^a)$ yields $P_a$ up to a unit.
Proposition~\ref{prop:scalar-localization} then gives an effective upper
bound on the derivative search for $m_a$, and
Proposition~\ref{prop:exact-scalar-count} determines $(r_a,k_a)$ from
finitely many rational jets, computing $A=\sum_a k_a$ and
$B=\mathbf{1}_{(0,\mathbf{1})\in V}+\sum_a(r_a-k_a-m_a)$.
\end{remark}

\begin{corollary}
\label{cor:curve-counting-depth}
Let $n\ge1$ and let $V/\Q\subset(\Ga\times\Gm)^n$ have dimension at most one.
For every $c>1$, there is $p_0(V,c)$ such that, for $p>p_0(V,c)$,
\[
 \#\{x\in\Cp^n:(x,\exp_p x)\in V,\quad
            v_p(x_i)\ge c/(p-1)\text{ for all }i\}\le1.
\]
The only possible tuple is $x=0$. The same conclusion holds at any
fixed positive depth $v_p(x_i)\ge r>0$. Consequently, for each integer
$e\ge1$, it holds on the full exponential domain in every finite
extension $K/\Q_p$ of ramification index at most $e$, uniformly in $K$,
for sufficiently large $p$ depending on $V$ and $e$.
\end{corollary}
\begin{proof}
The finite-subspace version of the positive-margin rank inequality
covers these additive tuples by rational subspaces of dimension at
most $\dim V-1=0$ when $\dim V=1$; for dimension zero, the
full-domain finite-subspace result already gives the zero subspace.
This proves the first assertion. A fixed positive depth satisfies any
chosen fixed margin once $p$ is large. Finally, every nonzero element
of positive valuation in an extension of ramification index at most
$e$ has valuation at least $1/e$.
\end{proof}

\subsection{Successive elimination and higher-dimensional counts}
\label{subsec:successive-elimination}

The finite list of relations can be used repeatedly. At each step,
one either cuts down the algebraic variety or detects a relation
holding identically on a component. Put $G=\Ga\times\Gm$ in this
subsection. For a primitive vector $q\in\Z^r\setminus\{0\}$, write
\[
 H_q=\{(X,Y)\in G^r:q\cdot X=0,\ Y^q=1\}.
\]

\begin{proposition}
\label{prop:successive-elimination}
Let $V/\Q\subset G^n$ be nonempty, with $d=\dim V<n$.
There are finitely many closed embeddings over $\Q$
\[
 \psi_j:G^{r_j}\longrightarrow G^n,
 \qquad 0\le r_j\le d,
\]
obtained from integer unimodular coordinate changes and insertion of
coordinate pairs $(0,1)$, such that each
$W_j=\psi_j^{-1}(V)$ is nonempty and satisfies $\dim W_j=r_j$.
For all sufficiently large primes, every exponential point of $V$
is the image under some $\psi_j$ of an exponential point of $W_j$.
Conversely, each such image is an exponential point of $V$.
Here $G^0$ is a point, mapped to $(0,1)$.
The list may be empty if there are eventually no exponential points.
\end{proposition}
\begin{proof}
Consider a nonempty variety $Z/\Q\subset G^r$ of dimension $e<r$.
Theorem~\ref{thm:main} covers its exponential points, for all
sufficiently large primes, by finitely many relations $q\cdot x=0$.
Divide each integer vector by its greatest common divisor. On the
exponential graph this primitive relation also gives $y^q=1$.
Choose $M\in\mathrm{GL}_r(\Z)$ with last row $q$. The automorphism
\[
 X'=MX,\qquad Y'_i=\prod_{k=1}^rY_k^{M_{ik}}
\]
is defined over $\Q$, preserves the exponential graph, and sends
$H_q$ to $\{X'_r=0,Y'_r=1\}$. Both $M$ and $M^{-1}$ preserve
$D_p^r$, since their entries are integers.
Deleting the last pair therefore identifies $Z\cap H_q$ with a
variety $Z'/\Q\subset G^{r-1}$ of dimension
\[
 e'=\dim(Z\cap H_q)\le e\le r-1.
\]
Empty intersections are discarded. If $e'<r-1$, repeat the argument;
if $e'=r-1$, retain this branch. A nonzero relation on the remaining
coordinates is independent of the relations already eliminated.

Each step lowers $r$, so the resulting tree has finite depth and
finite branching. Taking the maximum of its finitely many prime
thresholds gives the stated uniform threshold. Along every branch,
the variety dimension never exceeds the number of remaining pairs;
a nonempty terminal branch thus has dimension $r_j$, including
$r_j=0$. Since dimensions never increase, $r_j\le d$.
Composing the inverse coordinate changes with the insertions gives
$\psi_j$ and the claimed correspondence of exponential points.
\end{proof}

For an irreducible component $Z$, the absence of a dimension drop
has the precise meaning
\[
 \dim(Z\cap H_q)=\dim Z
 \quad\Longleftrightarrow\quad Z\subseteq H_q.
\]
Thus both $q\cdot X=0$ and $Y^q=1$ hold identically on that component.
The elimination then removes an identically related coordinate pair.
For a proper intersection, the algebraic dimension decreases. If
$\delta=r-e$ denotes the difference between the number of pairs and
the variety dimension, then
\[
 \delta'=(r-1)-e'=\delta-1+(e-e').
\]
Consequently $\delta$ decreases only at a containment step. The
terminal equality $\dim W_j=r_j$ identifies the cases to which the
strict-dimension theorem no longer applies; it does not itself imply
finiteness or infinitude of their exponential intersections.

\begin{corollary}
\label{cor:surface-counting}
Let $V/\Q\subset G^n$ be irreducible of dimension $d<n$, and suppose
$V\not\subset H_q$ for every primitive $q\in\Z^n\setminus\{0\}$.
There is a fixed proper closed subvariety $Z/\Q\subsetneq V$, possibly
empty, of dimension at most $d-1$, containing all exponential points
of $V$ for all sufficiently large primes.

In particular, if $d=2$ and $n\ge3$, there are constants $C_V>0$
and $p_0(V)$ such that
\[
 \#\{x\in D_p^n:(x,\exp_p x)\in V(\Cp)\}\le C_Vp
 \qquad(p>p_0(V)).
\]
For these surfaces and each fixed $c>1$, the only possible such point with
$v_p(x_i)\ge c/(p-1)$ for all $i$ is $(0,1)$, once $p$ is
sufficiently large depending on $V$ and $c$.
\end{corollary}
\begin{proof}
Let $\mathcal Q_V$ be the finite list from Theorem~\ref{thm:main},
with its vectors made primitive, and set
\[
 Z=\bigcup_{q\in\mathcal Q_V}(V\cap H_q).
\]
Every intersection is proper by hypothesis. Irreducibility gives
$Z\subsetneq V$ and $\dim Z\le d-1$, while the theorem places
all the required exponential points in $Z$. For $d=2$, apply
Corollary~\ref{cor:curve-counting} to this fixed variety of dimension
at most one. The positive-margin assertion follows from
Corollary~\ref{cor:curve-counting-depth}.
\end{proof}

The surface $\{X_2=X_3=0,\ Y_2=Y_3=1\}\subset G^3$ contains
the full one-variable exponential graph. Hence a general surface
count needs a hypothesis excluding such containments.

\Needspace{7\baselineskip}
Finite intersections can also grow faster than linearly in $p$.
The $d$-dimensional variety in $G^{d+1}$ given by
\[
 Y_i=1+X_i\quad(1\le i\le d),\qquad
 X_{d+1}=0,\quad Y_{d+1}=1
\]
has exactly $(p-1)^d$ exponential points for every odd prime, by
Proposition~\ref{prop:scalar-sharpness}. These examples explain why
successive elimination gives a reduction to the dimension-equality
cases rather than a general higher-dimensional point bound.

The same elimination gives a counting criterion in every dimension.
For a rational linear subspace $L\subset\Ga^n$ of dimension $r$, set
\[
 T_L=\{Y\in\Gm^n:Y^q=1\text{ for all }q\in L^\perp\cap\Z^n\},
 \qquad H_L=L\times T_L\subset G^n.
\]
The lattice $L\cap\Z^n$ is saturated. Choosing an integer basis and
extending it to a basis of $\Z^n$ identifies $H_L$ with $G^r$ by
an integer coordinate change compatible with exponentiation.

\begin{corollary}
\label{cor:all-dimension-counting}
Let $V/\Q\subset G^n$ be a closed variety with $2\le d=\dim V<n$.
Suppose that
\begin{equation}\label{eq:subgroup-intersection-condition}
 \dim(V\cap H_L)<\dim L
 \quad\text{for every rational }L\text{ with }2\le\dim L\le d.
\end{equation}
Then there are $C_V>0$ and $p_0(V)$ such that
\[
 \#\{x\in D_p^n:(x,\exp_p x)\in V(\Cp)\}\le C_Vp
 \qquad(p>p_0(V)).
\]
For each fixed $c>1$, the only possible exponential point satisfying
$v_p(x_i)\ge c/(p-1)$ for all $i$ is $(0,1)$, for sufficiently large
$p$ depending on $V$ and $c$.
\end{corollary}
\begin{proof}
Apply Proposition~\ref{prop:successive-elimination}. The image of
each terminal embedding $\psi_j$ is $H_{L_j}$ for a rational
$r_j$-dimensional subspace $L_j$: this holds for a coordinate
insertion and is preserved by each integer coordinate change.
Consequently
\[
 \dim(V\cap H_{L_j})=\dim W_j=r_j.
\]
Condition~\eqref{eq:subgroup-intersection-condition} rules out every
$r_j\ge2$, since $r_j\le d$. All remaining $W_j$ are curves or
points. Apply Corollary~\ref{cor:curve-counting} to the finitely
many curves and include the possible zero-dimensional branch in
the bound. Integer coordinate changes and insertions preserve the
positive-margin domains in both directions on their images, so
Corollary~\ref{cor:curve-counting-depth} proves the last assertion.
\end{proof}

There is a simple sufficient geometric condition for
\eqref{eq:subgroup-intersection-condition}. Suppose the additive
projection $\pi_a:V\to\Ga^n$ has finite fibers, and its Zariski
closure $Z=\overline{\pi_a(V)}$ contains no rational linear
$2$-plane through zero. For any rational $L$ of dimension $r\ge2$,
one then has $L\not\subset Z$ and hence
\[
 \dim(V\cap H_L)\le\dim(Z\cap L)\le r-1.
\]
The first inequality follows from the finite-fiber hypothesis.
Thus the criterion involves algebraic geometry of the fixed variety,
independently of its exponential points.

These hypotheses occur in every dimension $d\ge2$. In $G^{d+1}$,
consider the irreducible $d$-dimensional variety
\begin{equation}\label{eq:all-dimension-example}
 X_{d+1}=\sum_{i=2}^d X_i^2,
 \qquad Y_i=1+X_i\quad(1\le i\le d+1).
\end{equation}
Its additive projection is injective, with closure the displayed
paraboloid. If a rational linear subspace $L$ is contained in that
paraboloid, scaling a vector $v\in L(\Q)$ shows
\[
 v_{d+1}=0,\qquad \sum_{i=2}^d v_i^2=0.
\]
Thus $v_2=\cdots=v_d=0$, and $L$ is contained in the $X_1$-axis.
In particular, the closure contains no rational linear $2$-plane,
and Corollary~\ref{cor:all-dimension-counting} applies.
The axis supplies exactly $p-1$ exponential points for every odd
prime, by Proposition~\ref{prop:scalar-sharpness}. Hence the whole
variety has at least $p-1$ such points, and the linear order of the
bound is sharp in every dimension covered by the corollary.

The hypothesis in the surface corollary alone does not suffice in
higher dimension. For instance, the threefold in $G^4$ given by
\[
 X_3=X_2^2,\qquad X_4=X_2^3,\qquad
 Y_i=1+X_i\quad(i=2,3,4)
\]
leaves $(X_1,Y_1)$ unrestricted. No nonzero rational additive linear
form vanishes identically, since $X_1,t,t^2,t^3$ are linearly
independent as polynomials. Nevertheless, its locus $X_2=0$
contains the full first-coordinate exponential graph. Condition
\eqref{eq:subgroup-intersection-condition} excludes this case:
for $L=\operatorname{span}(e_1,e_2)$, the intersection $V\cap H_L$
contains $H_{\operatorname{span}(e_1)}$ and has dimension at least
$2=\dim L$.

\begin{remark}
There is a methodological connection with counting rational points on
subvarieties of abelian varieties. If $C/\Q$ is a smooth projective
curve of genus $g\ge2$, embedded in its Jacobian $J$, then
\[
 C(\Q)\subset C(\Q_p)\cap\overline{J(\Q)}^{\,p}.
\]
The $p$-adic logarithm places this closure in a linear subspace of
$\operatorname{Lie}(J)(\Q_p)$ of dimension at most
$\operatorname{rank}J(\Q)$. When that rank is less than $g$,
annihilating linear forms give analytic functions on $C$ whose zeros
can be counted. For good reduction and $p>2g$, Coleman's bound is
$\#C(\Q)\le\#C(\mathbb F_p)+2g-2$; see
\cite[Sections~4--5]{McCallumPoonen}.

Caro--Pasten~\cite[Sections~1.2 and~6--8]{CaroPasten} also use
one-parameter analytic subgroups, coefficient estimates, and reduction
modulo $p$ to count points on certain surfaces in abelian varieties.
The analogous steps here are finite rational-line reduction and
the scalar estimate of Section~\ref{sec:formal-counting}. The elliptic
formal-group estimates in Section~\ref{sec:elliptic} extend this
connection to powers of a fixed non-CM elliptic curve. The conclusions
still concern $\Cp$-points on an exponential graph. A rational-point
application would also require control of the logarithms of the
relevant arithmetic subgroup; no such arithmetic rank hypothesis is
imposed here.
\end{remark}

\section{Abelian rigidity on the universal polydisc}
\label{sec:abelian}\label{sec:elliptic}

For an abelian variety, the logarithmic term of degree $p$ is
controlled by the restricted $p$-power operation on its invariant
vector fields. Its matrix enters the boundary correction, but its
entries can be absorbed into a prescribed coefficient field. The
resulting inequality counts rationally independent \emph{vector}
arguments, with a contribution equal to the dimension of the abelian
variety for each such argument.

Fix a geometrically simple abelian variety $A/\Q$, of dimension
$g\ge1$, and fix $n\ge1$. Assume that
\[
 \operatorname{End}(A_{\overline{\Q}})=\Z.
\]
Choose a rational basis of $\operatorname{Lie}(A)$, identifying it
with $\Ga^g$. Outside a fixed finite set of primes, the variety,
its identity, and this basis extend to a smooth abelian scheme with
an integral basis of invariant vector fields. Exclude these primes
and $2$. Write
\[
 D_p^g=\{a\in\Cp^g:\min_jv_p(a_j)>1/(p-1)\},
 \qquad
 \operatorname{Exp}_{A,p}:D_p^g\longrightarrow A(\Cp).
\]
The exponential is defined by its formal power series. This is a
universal convergence polydisc; no assertion about a larger domain
of convergence is needed.

Let $H_p\in M_g(\mathbb F_p)$ denote the restricted-power matrix
in the chosen basis, with the convention
\begin{equation}\label{ab:restricted-matrix}
 D_i^{[p]}=\sum_{j=1}^gH_{ji,p}D_j.
\end{equation}
Here $D_i^{[p]}$ is the $p$-fold iterate of the reduced invariant
derivation. Its identification with the first logarithmic correction
will be proved below.

\begin{theorem}
\label{ab:finite-relations}\label{ell:finite-relations}
Let $V/\Q\subseteq\operatorname{Lie}(A)^n\times A^n$ be a fixed
closed subvariety with $\dim V<gn$. There are a finite set
$\mathcal Q_V\subset\Z^n\setminus\{0\}$ and a prime threshold
such that, for every sufficiently large allowed prime $p$, every
point
\[
 (z,P)\in V(\Cp),\qquad z_i\in D_p^g,\qquad
 P_i=\operatorname{Exp}_{A,p}(z_i)
\]
satisfies, for some $q\in\mathcal Q_V$,
\[
 \sum_iq_i z_i=0,\qquad \sum_i[q_i]P_i=e.
\]
On restricting to primes with $H_p=0$, the same conclusion holds
under the weaker hypothesis $\dim V\le gn$.
For a non-CM elliptic curve, the condition $H_p=0$ is precisely
supersingular reduction.
\end{theorem}

The compactness proof does not compute the finite list or prime
threshold. The last clause
makes no infinitude assertion about primes with $H_p=0$.

Let $\U$ be a nonprincipal ultrafilter on an unbounded set of
allowed primes, and put $\E=\prod_p\Cp/\U$ and
$\alpha=[1/(p-1)]$. For $1\le i\le n$, take
\[
 z_i=[z_{i,p}]\in\E^g,\qquad
 P_i=[\operatorname{Exp}_{A,p}(z_{i,p})],\qquad z_{i,p}\in D_p^g.
\]
Fields of points are computed using all coordinate ratios in a fixed
projective chart containing the identity.

\begin{theorem}
\label{ab:rank}\label{ell:rank}
Set
\[
 r=\dim_{\Q}\operatorname{Span}_{\Q}\{z_1,\ldots,z_n\},
 \qquad d=\td_{\Q}\Q(z_1,\ldots,z_n,P_1,\ldots,P_n).
\]
Here $r$ is the rational rank of the $n$ vectors in $\E^g$,
rather than that of their $gn$ scalar coordinates. Then
\[
 d\ge gr.
\]
If $r>0$, one has $d\ge gr+1$ in either of the following cases:
\begin{enumerate}[label=\textup{(\roman*)}]
 \item some nonzero $a\in\operatorname{Span}_{\Q}\{z_i\}$
 satisfies $v(a_j)>N\alpha$ for every coordinate $j$ and every
 standard positive integer $N$;
 \item $H_p=0$ for $\U$-many primes.
\end{enumerate}
\end{theorem}

\subsection{Integral coordinates and multivariate Taylor estimates}

Choose a projective embedding of $A$ and an affine projective chart
containing $e$. Subtract the identity values from all its coordinate
ratios, obtaining functions $f_1,\ldots,f_M$ with
$f_\ell(e)=0$. Choose regular local parameters
$t_1,\ldots,t_g$ near $e$ whose differentials are dual to the
chosen Lie basis. After excluding finitely many further primes these
choices are integral and the parameters are \'etale at
the identity. The completed local ring of the model is therefore
$\Z_p[[t_1,\ldots,t_g]]$. We retain all the $f_\ell$ when
taking residues: the local parameters alone need not distinguish the
identity from other points in the chart.

The corresponding integral invariant vector fields
$D_1,\ldots,D_g$ commute and satisfy
$D_i(t_j)(e)=\delta_{ij}$. For a multi-index
$\beta\in\N^g$, put $|\beta|=\sum_i\beta_i$,
$\beta!=\prod_i\beta_i!$, and $D^\beta=\prod_iD_i^{\beta_i}$.
For a retained chart function or local parameter $f$, write
\begin{equation}\label{ab:formal-taylor}
 f(\operatorname{Exp}_A z)
 =\sum_{\beta\in\N^g}e_{f,\beta}z^\beta,
 \qquad e_{f,\beta}=\frac{(D^\beta f)(e)}{\beta!}.
\end{equation}
All the numerators are integral at every allowed prime, independently
of $\beta$. If $m=|\beta|>0$, Legendre's formula gives
\[
 v_p(e_{f,\beta})\ge-v_p(\beta!)\ge-\frac{m-1}{p-1}.
\]
The last inequality uses that the sum of the base-$p$ digits of the
entries of a nonzero multi-index is at least one.

Given $a\in D_p^g$ with $\rho = \min_j v_p(a_j)$, the degree-$m$
terms have valuation at least $m\rho - (m-1)/(p-1) \to \infty$, which
establishes convergence; the homomorphism law and inverse logarithm then
follow from the corresponding formal identities. Moreover, for every
$N \ge 0$,
\begin{equation}\label{ab:taylor-loss}
 v_p\left(f(\operatorname{Exp}_{A,p}a)
       -\sum_{|\beta|\le N}e_{f,\beta}a^\beta\right)
 \ge (N+1)\rho - \frac N{p-1}.
\end{equation}
Since the parameter series begin linearly with $a_j$ and every higher
term has valuation strictly exceeding $\rho$, we obtain the isometry
\begin{equation}\label{ab:isometry}
 \min_j v_p\bigl(t_j(\operatorname{Exp}_{A,p}a)\bigr)
 = \min_j v_p(a_j).
\end{equation}
Every retained chart coordinate also satisfies
\begin{equation}\label{ab:chart-bound}
 v_p\bigl(f_\ell(\operatorname{Exp}_{A,p}a)\bigr)\ge\rho.
\end{equation}
These formulas include the zero argument, with $v_p(0)=\infty$.
Each fixed Taylor polynomial has rational coefficients independent
of $p$.

\subsection{The logarithmic correction and restricted powers}

Write the normalized logarithm as
\[
 \ell_A(t)=\sum_{|\beta|\ge1}a_\beta t^\beta,
 \qquad a_\beta\in\Q^g,
\]
with linear term the identity. The differentials $d\ell_j$ are
integral invariant differentials. Thus
$\beta_i a_{j,\beta}\in\Z_p$ whenever $\beta_i>0$, and
\begin{equation}\label{ab:log-denominators}
 v_p(a_{j,\beta})
 \ge-\min_{\beta_i>0}v_p(\beta_i)\ge-v_p(|\beta|).
\end{equation}
For the second inequality, the common power of $p$ dividing all
nonzero $\beta_i$ divides their sum. In degrees below $p$ all
coefficients are integral. In degree $p$, only the pure monomials
$t_i^p$ can have a nonintegral coefficient. In fact,
\begin{equation}\label{ab:log-restricted}
 H_{ji,p}=p\,a_{j,p e_i}\pmod p.
\end{equation}
To verify the convention, compare the coefficient of $z_i^p$ in
$\ell_A(t(\operatorname{Exp}_A z))=z$, multiply by $p$,
and reduce modulo $p$. Composition terms of logarithmic degrees
$2,\ldots,p-1$ are integral, since the exponential coefficients
they use have degrees below $p$. The mixed logarithmic terms of
degree $p$ are integral as well. The surviving equation is
\[
 p\,a_{j,p e_i}+\frac{D_i^p(t_j)(e)}{(p-1)!}=0\pmod p.
\]
Wilson's theorem gives $p\,a_{j,p e_i}=D_i^p(t_j)(e)\pmod p$.
In characteristic $p$, the iterate $D_i^p$ is an invariant
derivation. Evaluating its expansion in the invariant basis on the
parameters gives \eqref{ab:restricted-matrix}, proving
\eqref{ab:log-restricted}. For an elliptic curve this scalar is the
Hasse coefficient, and it vanishes precisely at supersingular primes;
see \cite[\S3.2.2]{Howe}.

Choose $\lambda_p^{p-1}=p$, and set
\[
 u_{i,p}=z_{i,p}/\lambda_p,\qquad
 w_{i,p}=t(P_{i,p})/\lambda_p.
\]
All entries have positive value, by \eqref{ab:isometry}. Normalizing
the logarithm gives
\[
 u_{i,p}=\sum_{|\beta|\ge1}
       a_\beta\lambda_p^{|\beta|-1}w_{i,p}^\beta.
\]
For $k=|\beta|>p$, \eqref{ab:log-denominators} and
\eqref{eq:log-tail-modp} show that
$v_p(a_{j,\beta}\lambda_p^{k-1})>1$. In degree $p$, the
integral mixed terms vanish modulo $p$. Consequently, in
$R_p=\cO_{\Cp}/(p)$,
\begin{equation}\label{ab:normalized-reduction}
 \bar u_{i,p}
 =\sum_{1\le|\beta|<p}
   a_\beta\bar\lambda_p^{|\beta|-1}\bar w_{i,p}^{\beta}
  +H_p\bar w_{i,p}^{(p)},
\end{equation}
where $(p)$ denotes entrywise Frobenius. This calculation retains
the full coupled matrix; it requires no diagonalization.

\subsection{Formal abelian Ax and the boundary rank}

\begin{lemma}
\label{ab:formal-ax}\label{ell:formal-ax}
Let $C$ be an algebraically closed field containing $\Q$, and
let $\Gamma'$ be an Archimedean ordered abelian group. Suppose
$a_1,\ldots,a_s\in C((t^{\Gamma'}))^g$ are rationally
independent vectors, all their nonzero coordinates have positive
valuation, and $s>0$. After a possible algebraically closed
coefficient-field extension $C\subset C'$,
\[
 gs+1\le\td_{C'}C'(a_1,\ldots,a_s,
          \operatorname{Exp}_Aa_1,\ldots,\operatorname{Exp}_Aa_s).
\]
If $\Gamma'$ has finite rational rank, one may take $C'=C$.
\end{lemma}
\begin{proof}
Use the Euler derivation from Lemma~\ref{lem:formal-ax}, determined
by an injective additive map $\theta:\Gamma'\to C'$. Its
constants are exactly $C'$, and termwise differentiation gives
the exponential differential equation of $A^s$. Its rank for
this one derivation is one, since at least one scalar argument is
nonzero and has positive valuation. If the asserted inequality
failed, \cite[Theorem~3.8]{Kirby}, applied to the group $A^s$ of
dimension $gs$, would put the point in a constant translate of
the tangent bundle of a proper algebraic subgroup $B\subset A^s$.

There is a nonzero integer row annihilating $\operatorname{Lie}(B)$.
Indeed, geometric simplicity and Poincar\'e reducibility make the
quotient by $B^0$ isogenous to a nonzero power of $A$. A
nonzero homomorphism from that quotient to $A$, obtained by
clearing the denominators of an inverse isogeny and then projecting
to a factor, composes with the quotient map to an integer row because
$\operatorname{End}(A_{\overline{\Q}})=\Z$. Endomorphisms do
not enlarge under algebraically closed extensions in characteristic
zero; see \cite[Proposition~12.1 and Corollary~20.4]{MilneAV}. Thus $\sum_iq_i a_i$ would be a constant vector for some
nonzero $q\in\Z^s$. Each of its coordinates is zero or has
positive valuation, so the constant vector must be zero. This
contradicts rational independence. For finite rational rank one
can choose the image of $\theta$ in $\overline{\Q}\subset C$, as in
Lemma~\ref{lem:formal-ax}.
\end{proof}

Use the separated quotient and valuations of
Section~\ref{sec:boundary}:
\[
 R=\prod_pR_p/\U,\qquad J=\bigcap_{N\ge1}\lambda^NR,
 \qquad S=R/J=\cO_v/P_\infty,
 \qquad M=\Frac(S)=\E w_\infty.
\]
The equalities are \eqref{eq:separated-identification} and
\eqref{eq:M-residue}, with $w_\infty=v\bmod H_\alpha$.
The residual valuation $v_H$ on $M$ has value group
$H_\alpha$. Its rank-one coarsening
$\nu=v_H\bmod\Delta$, where $\Delta$ consists of values
infinitesimal relative to $\alpha$, satisfies
$\nu(\lambda)>0$. The endomorphism $\Phi:S\to S$ kills
$\lambda$ and every element of positive $\nu$-value, by
\eqref{eq:phi-kills}. It is used only on $S$.

Let $U_i,W_i\in S^g$ be the images of the normalized vectors,
and put
\[
 X_i=\lambda U_i,\qquad Z_i=\Phi(W_i),\qquad H=[H_p]\in M_g(S),
\]
using integer representatives for the entries of $H_p$. Let
$\bar P_i\in A(M)$ be the point residues under $w_\infty$.
Their retained chart coordinates belong to $S$, with value at
least $\nu(\lambda)$ when nonzero, and
$t(\bar P_i)=\lambda W_i$. For each standard $N\ge1$,
\eqref{ab:normalized-reduction} yields
\begin{equation}\label{ab:boundary-congruence}
 X_i-\lambda HZ_i-
    \sum_{1\le|\beta|\le N}a_\beta t(\bar P_i)^\beta
 \in(\lambda^{N+1}S)^g.
\end{equation}

\begin{proposition}
\label{ab:boundary-rank}\label{ell:boundary-rank}
Put $\bar r=\dim_{\Q}\operatorname{Span}_{\Q}\{X_i\}$ and
$b=\td_{\Q}\Q(X,\bar P)$. Then $b\ge g\bar r$.
If $H=0$ and $\bar r>0$, then $b\ge g\bar r+1$.
\end{proposition}
\begin{proof}
Let $K=\Q(H_{ji}:1\le i,j\le g)$. This field lies in $S$,
is fixed pointwise by $\Phi$, and is trivially valued even for
$v_H$. To check this, evaluate a fixed rational polynomial at
the integer representatives of the matrix entries. Outside finitely
many primes its value is either a unit or divisible by $p$.
In the latter ultrafilter alternative its image in $S$ is zero,
since $1>N/(p-1)$ eventually for every standard $N$.
Every nonzero polynomial image is therefore a unit of value zero,
and its inverse lies in $S$ and is fixed by $\Phi$.

Let $r_0=\td_KK(Z)$, where $Z$ contains all scalar entries
of the vectors $Z_i$. Choose entries $Z_I$ forming a
transcendence basis over $K$, and set $K_0=K(W_I)$. For
each nonzero $f\in K[T_I]$,
\[
 \Phi(f(W_I))=f(Z_I)\ne0.
\]
Equation~\eqref{eq:phi-kills} gives $\nu(f(W_I))=0$, and the
same identity proves that $W_I$ is algebraically independent
over $K$. Thus $K_0\subset M$ is trivially valued for
$\nu$, and
$\td_{\Q}K_0=\td_{\Q}K+r_0$. The field $K_0$ need not
lie in $S$: its inverses may have negative $v_H$-value
infinitesimal relative to $\alpha$. Only the polynomials used
above are passed through $\Phi$. Choose by
Lemma~\ref{lem:coeff} a coefficient field $C\subset M$ for
$\nu$, containing $K_0$. Put
\[
 L=\Q(\lambda,X,\bar P,H,Z).
\]
This field contains $K_0$, because
$W_i=t(\bar P_i)/\lambda$. Since the entries of $Z$ are
algebraic over $K(Z_I)$,
\[
 \td_{\Q}L\le b+1+\td_{\Q}K+r_0.
\]
The compositum inequality therefore gives
\begin{equation}\label{ab:boundary-cancellation}
 \td_C C(L)\le\td_{K_0}L\le b+1.
\end{equation}
The matrix contributes no additional loss; only $\lambda$
remains in this bound.

Take a compatible Hahn embedding of $(M,\nu)$, fixing $C$,
as in \eqref{eq:hahn-embedding}. All retained chart coordinates
of $\bar P_i$ have positive value and hence select the formal
branch through $e$. Comparing
\eqref{ab:boundary-congruence} with the formal logarithm, whose
remainders have value at least $(N+1)\nu(\lambda)$, gives
\begin{equation}\label{ab:boundary-logarithm}
 T_i:=X_i-\lambda HZ_i=\ell_A(\bar P_i),
 \qquad \bar P_i=\operatorname{Exp}^{\mathrm{formal}}_A(T_i).
\end{equation}
Indeed, the multiples of $\nu(\lambda)$ are cofinal in the
Archimedean value group. Every nonzero scalar coordinate of $T_i$
has positive value.

For each standard integer row $q$, primewise homomorphy gives
\[
 \sum_i[q_i]P_{i,p}
  =\operatorname{Exp}_{A,p}\left(\sum_iq_i z_{i,p}\right).
\]
By \eqref{ab:isometry}, all coordinates of its argument vanish
under $w_\infty$ precisely when all parameters of its point
vanish. In that case \eqref{ab:chart-bound} shows that all the
retained chart coordinates vanish as well, so the point residue is
$e$. Conversely, identity reduction forces the parameter residues
to vanish. Properness of the constant abelian scheme makes reduction
compatible with the group law. Formal logarithmic injectivity now gives
\begin{equation}\label{ab:relation-kernel}
 \sum_iq_iX_i=0
 \quad\Longleftrightarrow\quad\sum_i[q_i]\bar P_i=e
 \quad\Longleftrightarrow\quad\sum_iq_iT_i=0.
\end{equation}
Clearing denominators identifies the rational relation kernels;
the vector families $X$ and $T$ have the same rank $\bar r$.
For $\bar r>0$, apply Lemma~\ref{ab:formal-ax} to an independent
subtuple of $T$. Its generated field lies in $C(L)$, and
\eqref{ab:boundary-cancellation} gives
$g\bar r+1\le b+1$. Enlarging the coefficient field cannot
increase the latter upper bound. Thus $b\ge g\bar r$, also
trivially when $\bar r=0$.

If $H=0$, equation~\eqref{ab:boundary-logarithm} reads
$T=X$. For $\bar r>0$, apply Lemma~\ref{ab:formal-ax}
directly using any coefficient field, without adjoining
$\lambda,H,Z$. This gives $b\ge g\bar r+1$.
\end{proof}

\subsection{Lifting through the valuation filtration}

\begin{lemma}
\label{ab:valuative}\label{ell:valuative}
Let $F$ be algebraically closed of finite transcendence degree
$d$ over $\Q$, and let $w$ be a valuation trivial on
$\Q$. Let $\mathcal L\subset\cO_w^g$ be a finite-dimensional
rational vector space, and let
$\mathcal F:\mathcal L\to A(F)$ be a homomorphism whose points
have integral retained chart coordinates. Put
$w_{\min}(a)=\min_jw(a_j)$. Suppose that for every
$a\in\mathcal L$, every retained chart function $f$, and
every $N\ge0$,
\begin{equation}\label{ab:exact-taylor}
 w\left(f(\mathcal F(a))-
                \sum_{|\beta|\le N}e_{f,\beta}a^\beta\right)
 \ge(N+1)w_{\min}(a).
\end{equation}
Set $s=\dim_{\Q}\ker(\mathcal L\to(Fw)^g)$. The ordered
rank $\ell_w$ of $wF$ is finite, and
\begin{equation}\label{ab:valuative-bound}
 d\ge\td_{\Q}Fw+gs+\ell_w.
\end{equation}
\end{lemma}
\begin{proof}
As in Lemma~\ref{lem:valuative}, rationally independent values
give algebraically independent elements, so the rational rank of
$wF$ is at most $d$. The chain of convex subgroups is
therefore finite. Factor $w$ into its $\ell_w$ nontrivial
rank-one residue valuations:
\[
 F=F_0\dashrightarrow F_1\dashrightarrow\cdots
   \dashrightarrow F_{\ell_w}=Fw.
\]
Each residue field is algebraically closed and has finite
transcendence degree over $\Q$.

We check descent of the group and Taylor data. At one step let
$u$ be the coarsest remaining rank-one valuation, $\rho$ its
residue map, and $\bar w$ the remaining valuation. Properness of
the constant abelian scheme over $\cO_u$ gives a reduction
homomorphism $A(F_i)\to A(F_{i+1})$. Integral projective-chart
ratios stay in that chart after reduction. If two argument vectors
have the same residue, all coordinates of their difference have
positive $u$-value. Equation~\eqref{ab:exact-taylor} at $N=0$
shows that all retained chart coordinates of its image reduce to
zero. Its image therefore reduces to $e$. Thus the point map
descends to a well-defined homomorphism on the residue image
$\mathcal L_{i+1}=\rho(\mathcal L_i)$.

For an argument vector with nonzero residue, its minimum
$u$-value is zero, and its minimum value for the composite
valuation lies in the convex subgroup defining $\bar w$.
Coordinates of positive $u$-value disappear under reduction;
the minimum among the surviving coordinates has the same remaining
value. A Taylor remainder of positive $u$-value reduces to zero;
otherwise it retains its lower bound in that convex subgroup.
Finite Taylor polynomials reduce coefficientwise because their
coefficients are rational. This proves descent of
\eqref{ab:exact-taylor}. If the argument residue is zero, its point
residue is $e$, so the estimate is immediate. All chart
coordinates remain integral for the remaining valuation.

Let $B_i=\ker(\mathcal L_i\to\mathcal L_{i+1})$,
$s_i=\dim_{\Q}B_i$, and $d_i=\td_{\Q}F_i$. The kernels
telescope, giving $\sum_i s_i=s$. Choose a coefficient field
$C_i\subset F_i$ at this rank-one stage. Equation
\eqref{eq:coeff-td} gives
\[
 \td_{C_i}F_i=d_i-d_{i+1}.
\]
If $s_i>0$, choose a rational basis of $B_i$. Every basis
vector has positive minimum value. In a compatible Hahn embedding,
the Taylor bounds identify all chart coordinates of its image
with the formal exponential: the bounds
$(N+1)u_{\min}(a)$ are cofinal, exactly as in
Lemma~\ref{lem:taylor-identification}. The value group has finite
rational rank, so Lemma~\ref{ab:formal-ax} applies with constants
exactly $C_i$, yielding
\[
 gs_i+1\le d_i-d_{i+1}.
\]
If $s_i=0$, this valuation is still nontrivial. A nonzero element
of positive value is transcendental over the trivially valued
field $C_i$, giving $1\le d_i-d_{i+1}$. Hence the same
bound $gs_i+1\le d_i-d_{i+1}$ holds at every stage. Summing
proves \eqref{ab:valuative-bound}. For the trivial valuation the
assertion is immediate.
\end{proof}

\begin{proof}[Proof of Theorem~\ref{ab:rank}]
Inside $\E$, put
\[
 F=\acl_{\E}\Q(z,P),\qquad
 \mathcal L=\operatorname{Span}_{\Q}\{z_i\},\qquad
 w=w_\infty|_F.
\]
The primewise exponentials define a homomorphism
$\mathcal F:\mathcal L\to A(F)$. Indeed, fixed rational
denominators are units at almost all primes, so each rational
combination stays in $D_p^g$. If $ma=\sum_iq_i z_i$,
then $[m]\mathcal F(a)=\sum_i[q_i]P_i$. Multiplication by
$m\ne0$ on $A$ is finite, so the coordinates of
$\mathcal F(a)$ are algebraic over the original point field.
They belong to $F$, and their retained chart coordinates are
integral. Coarsening \eqref{ab:taylor-loss} by $H_\alpha$
removes the factorial loss $N\alpha$, giving
\eqref{ab:exact-taylor}.

Write $s=\dim_{\Q}\ker(\mathcal L\to(Fw)^g)$, so that the residue
image has rank $r-s$. Because $Fw$ embeds in $M$ and contains
$(X,\bar P)$, combining Proposition~\ref{ab:boundary-rank} with
Lemma~\ref{ab:valuative} gives
\begin{equation}\label{ab:lifted-bound}
 d \ge \td_{\Q}Fw + gs + \ell_w
   \ge g(r-s) + gs + \ell_w = gr + \ell_w,
\end{equation}
and hence $d \ge gr$. In case~\textup{(i)}, a nonzero argument vector
lies in the residue kernel and therefore has a nonzero coordinate of
positive $w$-valuation, forcing $\ell_w \ge 1$ and $d \ge gr + 1$.

In case~\textup{(ii)} we have $H=0$: if $r - s > 0$ the sharper
boundary inequality already yields $d \ge gr + 1$, whereas if
$r - s = 0$ then $s = r > 0$, so $w$ is nontrivial and
\eqref{ab:lifted-bound} gives the same conclusion.
\end{proof}

\subsection{Uniform relations and rational subspaces}

\begin{proof}[Proof of Theorem~\ref{ab:finite-relations}]
Enumerate the nonzero integer rows as $q_1,q_2,\ldots$. If no
finite eventual list worked, choose strictly increasing allowed
primes and points on $V$ avoiding the first $j$ additive
relations at the $j$-th prime. Their nonprincipal ultraproduct
has $n$ rationally independent argument vectors, whereas its
fixed rational equations give
\[
 \td_{\Q}\Q(z,P)\le\dim V<gn.
\]
This contradicts Theorem~\ref{ab:rank}. The group relation follows
from the additive relation by homomorphy.

For the second assertion make the same choice among primes with
$H_p=0$. The resulting vector tuple is nonzero, and the stronger
rank inequality gives transcendence degree at least $gn+1$,
contradicting $\dim V\le gn$. This proves both assertions.
\end{proof}

For a rational subspace $L\subseteq\Q^n$, denote by
$L\otimes\operatorname{Lie}(A)\subseteq\operatorname{Lie}(A)^n$
the linear space defined by
$\sum_iq_i z_i=0$ for every rational row annihilating $L$.
It has dimension $g\dim L$. Equivalently, each of the $g$
scalar coordinate rows of $z$ belongs to $L$ after extension
of scalars.

\begin{corollary}\label{ab:subspaces}
Let $V/\Q\subseteq\operatorname{Lie}(A)^n\times A^n$ be fixed,
closed, and of dimension $d_V$. At all sufficiently large allowed
primes, its exponential points have argument vectors in a fixed
finite union of spaces $L\otimes\operatorname{Lie}(A)$, where
\[
 \dim_{\Q}L\le\min\bigl(\lfloor d_V/g\rfloor,n\bigr).
\]
At sufficiently large primes with $H_p=0$, the nonzero argument
tuples have such a cover with
\[
 \dim_{\Q}L\le\min\bigl(\lfloor(d_V-1)/g\rfloor,n\bigr)
 \qquad(d_V\ge1).
\]
If $d_V=0$, the only possible exponential point at sufficiently
large primes with $H_p=0$ is $(0,e^n)$.
\end{corollary}
\begin{proof}
A vector tuple has rational vector rank at most $k$ exactly when
it lies in one of the spaces $L\otimes\operatorname{Lie}(A)$
with $\dim L\le k$: take the annihilator in $\Q^n$ of
its rational relation kernel. Enumerate these rational subspaces
and apply the diagonal argument of
Corollary~\ref{cor:rational-subspaces}. Failure of a finite eventual
cover would give an ultraproduct of rank greater than the proposed
bound, with point-field transcendence degree at most $d_V$.
This contradicts the appropriate inequality in
Theorem~\ref{ab:rank}. In the $H_p=0$ case choose nonzero tuples
throughout; the zero-dimensional assertion follows from the strict
inequality for such tuples.
\end{proof}

For the elliptic specialization used below, fix a non-CM curve
$E/\Q$, choose a short Weierstrass equation
$y^2=x^3+a_4x+a_6$, and use $\omega=dx/(2y)$ to identify
its Lie algebra with $\Ga$. Outside $2,3$ and the primes
of bad or nonintegral reduction, this is the case $A=E$,
$g=1$ above.

\begin{corollary}\label{ell:subspaces}
For a fixed non-CM elliptic curve $E/\Q$, a fixed closed variety
$V\subseteq\operatorname{Lie}(E^n)\times E^n$ of dimension
$d_V$ has, at all sufficiently large good primes, its exponential
arguments in finitely many fixed rational subspaces of dimension
at most $\min(d_V,n)$. At sufficiently large supersingular
primes, the nonzero arguments lie in such subspaces of dimension
at most $\min(d_V-1,n)$ if $d_V\ge1$. If $d_V=0$,
only $(0,O^n)$ can occur at sufficiently large supersingular
primes.
\end{corollary}
\begin{proof}
Take $g=1$ in Corollary~\ref{ab:subspaces}.
\end{proof}

The simplicity and endomorphism hypotheses enter precisely in
Lemma~\ref{ab:formal-ax}, when a proper subgroup of $A^s$ is
converted into a rational vector relation. Integer elimination is
available: a primitive row extends to a matrix in
$\mathrm{GL}_n(\Z)$, acting compatibly on $A^n$ and its Lie
algebra. On the matched relation locus, one transformed vector
argument is zero and its group coordinate is $e$, so that pair
can be deleted. This specializes to the elliptic elimination used
in Section~\ref{sec:exceptional-geometry}.

\begin{remark}\label{ab:nilpotent-boundary}
The stronger conclusion uses $H_p=0$, rather than nilpotence
alone. A nonzero nilpotent matrix can still contribute
$\lambda HZ_i$ in \eqref{ab:boundary-logarithm}. Its varying
image need not be the Lie algebra of a characteristic-zero algebraic
subgroup; in a geometrically simple abelian variety no nontrivial
proper connected subgroup is available. The general inequality
$d\ge gr$ therefore applies, but this argument does not give
$d\ge gr+1$ merely from nonzero nilpotence.
\end{remark}

\subsection{Elliptic curves with complex multiplication}
\label{ell:cm-extension}

For elliptic curves the hypothesis on the endomorphism ring can be
removed. The relations must then be taken over that ring, and the
coefficient-field argument must allow the Frobenius action on a fixed
number field to be nontrivial.

Let $E/\Q$ be any elliptic curve, choose a nonzero invariant
differential over $\Q$, and use its dual to identify
$\operatorname{Lie}(E)$ with $\Ga$. Put
\[
 \cO_E=\operatorname{End}_{\overline\Q}(E),\qquad
 F_E=\cO_E\otimes_{\Z}\Q.
\]
Thus $F_E=\Q$ or an imaginary quadratic field, and $\cO_E$
need not be a maximal order. The differential at the identity embeds
$F_E$ in $\overline\Q$; scalar multiplication by an endomorphism
below always means its action through this embedding. Fix a finite
Galois extension $B/\Q$ containing these scalars and fields of
definition for a $\Z$-basis of $\cO_E$. Consequently all
endomorphisms in $\cO_E$ are defined over $B$.

At each prime choose an embedding
$\iota_p:\overline\Q\hookrightarrow\Cp$. Interpret algebraic
coefficients and endomorphisms through this embedding. As before we
work on the universal disc $D_p$, and exclude a fixed finite set
of primes so that the curve, differential, and chosen coordinates
have good integral models. Write $h_p\in\mathbb F_p$ for the
scalar restricted-power coefficient of the reduced invariant
derivation. In particular, $h_p=0$ exactly at the supersingular
good primes. No assertion about the maximal convergence disc is made.

\begin{theorem}
\label{ell:cm-rank}
Let $\U$ be a nonprincipal ultrafilter on allowed primes, and set
\[
 z_i=[z_{i,p}],\qquad
 P_i=[\operatorname{Exp}_{E,p}(z_{i,p})],\qquad z_{i,p}\in D_p.
\]
Use the embeddings $\iota_p$ to regard $F_E$ as a subfield of
$\E$, and put
\[
 r_E=\dim_{F_E}\Span_{F_E}\{z_1,\ldots,z_n\},\qquad
 d=\td_{\Q}\Q(z,P).
\]
Then $d\ge r_E$. If $r_E>0$, then $d\ge r_E+1$
in either of the following cases:
\begin{enumerate}[label=\textup{(\roman*)}]
\item some nonzero $a\in\Span_{F_E}\{z_i\}$ satisfies
      $v(a)>N\alpha$ for every standard positive integer $N$;
\item the primes are supersingular for $\U$-many $p$.
\end{enumerate}
The conclusions hold for any choices of the embeddings $\iota_p$.
\end{theorem}

\begin{lemma}
\label{ell:cm-formal-ax}
Let $C$ be an algebraically closed field containing $B$, let
$\Gamma'$ be an Archimedean ordered abelian group, and let
$a_1,\ldots,a_s\in C((t^{\Gamma'}))$ have positive valuation
and be linearly independent over $F_E$, with $s>0$. After
a possible algebraically closed coefficient-field extension
$C\subset C'$,
\[
 s+1\le\td_{C'}C'(a_1,\ldots,a_s,
       \operatorname{Exp}_Ea_1,\ldots,\operatorname{Exp}_Ea_s).
\]
If $\Gamma'$ has finite rational rank, one may take $C'=C$.
\end{lemma}
\begin{proof}
Use the Euler derivation of Lemma~\ref{lem:formal-ax}; its constants
are $C'$, and the formal exponential satisfies the differential
equation of $E^s$. If the inequality failed,
\cite[Theorem~3.8]{Kirby} would put the point in a constant coset
of the tangent bundle of a proper algebraic subgroup $H\subset E^s$.

There is a nonzero endomorphism row
$\eta=(\eta_1,\ldots,\eta_s)\in\cO_E^s$ annihilating
$\operatorname{Lie}(H)$. Indeed, the quotient of $E^s$
by $H^0$ is a nonzero abelian variety isogenous to a power of
$E$. Composing its quotient map with a nonzero homomorphism to
$E$, obtained by clearing an inverse isogeny and projecting,
gives such a row. Endomorphisms do not enlarge under algebraically
closed extensions of characteristic zero, as used in
Lemma~\ref{ab:formal-ax}. This argument does not require an
arbitrary subgroup of $E^s$ to have been given an
$\cO_E$-module structure.

It follows that $\sum_i\eta_i a_i$ is a constant. Every nonzero
such sum has positive valuation, whereas the coefficient field is
trivially valued, so the sum must be zero. This contradicts
$F_E$-linear independence. The final assertion follows from the
finite-rational-rank choice of Euler derivation in
Lemma~\ref{lem:formal-ax}.
\end{proof}

\begin{proof}[Proof of Theorem~\ref{ell:cm-rank}]
The integral-coordinate estimates and logarithmic reduction above
apply to every elliptic curve: their proofs did not use its
endomorphism ring. We use the notation $S,M,\nu,\lambda,\Phi$
of Section~\ref{sec:boundary}. The image of $B$ is a subfield
of $S$, trivially valued for $v_H$: every nonzero fixed
algebraic number is a unit at almost every prime. The same notation
$B$ will denote this image and its image in $M$.

First we record the action of $\Phi$ on these constants. Outside
the ramified primes of $B$, the embedding $\iota_p$ selects
a prime of $B$ over $p$, with a Frobenius element
$\sigma_p\in\operatorname{Gal}(B/\Q)$. For each fixed
$b\in B$, integrality at almost every prime gives
\[
 \iota_p(b)^p-\iota_p(\sigma_p b)\in p\cO_{\Cp}.
\]
Because the Galois group is finite, one element $\sigma$ equals
$\sigma_p$ for $\U$-many primes. Reduction in $S$ therefore
gives $\Phi(b)=\sigma(b)$ for every $b\in B$. Here the
element of $B$ denoted by $\sigma(b)$ uses the same chosen
embeddings. Thus the restriction is an automorphism, although it
need not be the identity.

In the scalar version of \eqref{ab:boundary-congruence}, put
\[
 X_i=\lambda U_i,\qquad Z_i=\Phi(W_i),\qquad
 h=[h_p]\in S,
\]
and let $\bar P_i\in E(M)$ be the reductions of the points.
Then
\begin{equation}\label{ell:cm-boundary-log}
 T_i=X_i-\lambda hZ_i=\ell_E(\bar P_i),\qquad
 \bar P_i=\operatorname{Exp}^{\mathrm{formal}}_E(T_i).
\end{equation}
The equality follows from the same separated-quotient and Hahn
series comparison as \eqref{ab:boundary-logarithm}; its derivation
is independent of the endomorphism hypothesis.

Let $A_0=B(h)$. The field $\Q(h)$ lies in $S$, is
trivially valued for $v_H$, and is fixed by $\Phi$, by
Lemma~\ref{lem:frobenius-fixed-field}. Since $A_0$
is algebraic over $\Q(h)$, it too is trivially valued for
$v_H$. In particular it is contained in $S$, including its
inverses. The restriction of $\Phi$ to $A_0$ is the
automorphism $\sigma$ on $B$ and the identity on $h$.
Its inverse on this field is supplied by $\sigma^{-1}$ on
$B$ and by fixing $h$; equivalently, a finite power of
$\Phi$ fixes the generating set $B\cup\{h\}$.

Put $r_0=\td_{A_0}A_0(Z)$, and choose entries $Z_I$ forming
a transcendence basis over $A_0$. For every nonzero
$f\in A_0[T_I]$, coefficientwise application of the
automorphism gives
\begin{equation}\label{ell:cm-semilinear-cancellation}
 \Phi\bigl(f(W_I)\bigr)=(\Phi f)(Z_I)\ne0.
\end{equation}
Indeed, $\Phi f$ is still a nonzero polynomial. Consequently
the $W_I$ are algebraically independent over $A_0$, and
\eqref{eq:phi-kills} gives $\nu(f(W_I))=0$. It follows that
$K_0=A_0(W_I)\subset M$ is trivially valued for $\nu$,
with
\[
 \td_{\Q}K_0=\td_{\Q}A_0+r_0.
\]
Only polynomials in $W_I$ have been passed through $\Phi$;
their inverses need not lie in $S$.

Choose a coefficient field $C$ for $\nu$ containing $K_0$,
and set
\[
 b=\td_{\Q}\Q(X,\bar P),\qquad
 L=B(\lambda,X,\bar P,h,Z).
\]
Since $W_i=t(\bar P_i)/\lambda$, the field $L$ contains
$K_0$. Its transcendence degree is at most
$b+1+\td_{\Q}A_0+r_0$, so
\begin{equation}\label{ell:cm-cancellation-bound}
 \td_C C(L)\le\td_{K_0}L\le b+1.
\end{equation}
This is the coefficient cancellation needed at the boundary; a
nontrivial action of $\Phi$ on $B$ introduces no new loss.

We next compare relations. For a row $\eta\in\cO_E^n$,
primewise endomorphism equivariance gives
\[
 \sum_i\eta_i(P_{i,p})
 =\operatorname{Exp}_{E,p}\left(\sum_i\iota_p(\eta_i)z_{i,p}\right).
\]
The scalars $\iota_p(\eta_i)$ are integral, so the argument
remains in $D_p$; this also follows after excluding finitely
many primes from the fixed row. Properness makes reduction
compatible with these endomorphisms. The parameter isometry,
the bounds for all retained chart coordinates, and the formal
logarithm in \eqref{ell:cm-boundary-log} yield
\begin{equation}\label{ell:cm-relation-kernel}
 \sum_i\eta_iX_i=0
 \quad\Longleftrightarrow\quad
 \sum_i\eta_i(\bar P_i)=O
 \quad\Longleftrightarrow\quad
 \sum_i\eta_iT_i=0.
\end{equation}
Every row over $F_E$ becomes a row over $\cO_E$ after
multiplication by a nonzero integer. Hence the tuples $X$
and $T$ have the same rank
$\bar r=\dim_{F_E}\Span_{F_E}\{X_i\}$.
Apply Lemma~\ref{ell:cm-formal-ax} to an independent subtuple
of $T$ in the compatible Hahn embedding. If $\bar r>0$,
\eqref{ell:cm-cancellation-bound} gives
$\bar r+1\le b+1$; extending $C$, if necessary, cannot
increase the upper bound. Thus $b\ge\bar r$, also when
$\bar r=0$. If $h=0$, then $T=X$, and the formal Ax
lemma can be applied using a coefficient field containing $B$
without adjoining $\lambda,h,Z$. It then gives
$b\ge\bar r+1$ when $\bar r>0$.

For completeness, the lifting argument also works over $F_E$.
Put
\[
 \mathcal K=\acl_{\E}\Q(z,P),\qquad
 \mathcal L=\Span_{F_E}\{z_i\},\qquad
 w=w_\infty|_{\mathcal K}.
\]
The field $\mathcal K$ contains $B$. The exponential
defines an $\cO_E$-equivariant additive map from
$\mathcal L$ into $E(\mathcal K)$. To see both the
domain and algebraicity, write any $a\in\mathcal L$ as
$ma=\sum_i\eta_i z_i$, with $0\ne m\in\Z$ and
$\eta_i\in\cO_E$. At almost every prime its argument lies
in $D_p$, and
\[
 [m]\operatorname{Exp}_E(a)=\sum_i\eta_i(P_i).
\]
The right side is defined over $B(P)$; multiplication by $m$
on $E$ is finite. The exponential point is therefore algebraic
over $\Q(z,P)$, as asserted. Homomorphy and equivariance
hold primewise and hence in the ultraproduct.

Coarsening the Taylor bounds by $H_\alpha$ removes the
factorial loss, exactly as in \eqref{ab:exact-taylor}.
Factor $w$ into its finitely many nontrivial rank-one residue
valuations. The constant field $F_E$ is trivially valued at
each stage, so the argument spaces, their residue images, and
their kernels are vector spaces over the corresponding copy of
$F_E$. Properness and the order-zero Taylor bound descend
the point map to each residue image, and the higher Taylor
bounds descend as in Lemma~\ref{ab:valuative}. Choose each
coefficient field to contain the image of $B$.

If a stage kernel has $F_E$-dimension $s_i>0$, a basis
has positive valuation, its point coordinates are identified
with the formal exponential by the Taylor bounds, and
Lemma~\ref{ell:cm-formal-ax} gives a transcendence-degree drop
of at least $s_i+1$. The value group at this stage has finite
rational rank, so no extra constants are needed. If $s_i=0$,
the nontrivial valuation still gives a drop of at least one.
Writing $\ell_w$ for the ordered rank of $w\mathcal K$,
and
\[
 s=\dim_{F_E}\ker(\mathcal L\longrightarrow\mathcal K w),
\]
the kernels telescope and give
\begin{equation}\label{ell:cm-valuative-bound}
 d\ge\td_{\Q}\mathcal K w+s+\ell_w.
\end{equation}
The image of $\mathcal L$ has $F_E$-rank $r_E-s$.
The boundary inequality already proved therefore yields
\[
 d\ge(r_E-s)+s+\ell_w=r_E+\ell_w.
\]
This proves the first assertion. In case \textup{(i)}, $w$
is nontrivial because a nonzero argument lies in its maximal
ideal, so $\ell_w\ge1$. In case \textup{(ii)}, $h=0$.
If the residue argument rank is positive, use the strict boundary
inequality; if it is zero, then $s=r_E>0$, so again
$\ell_w\ge1$. This proves both strict inequalities.
\end{proof}

\begin{corollary}
\label{ell:cm-finite-relations}
Let $E/\Q$ be any elliptic curve, and let
$V/\overline\Q\subseteq\operatorname{Lie}(E)^n\times E^n$
be a fixed closed subvariety with $\dim V<n$. There exist
a finite set
$\mathcal R_V\subset\cO_E^n\setminus\{0\}$ and a prime
threshold such that every sufficiently large good prime and every
point
\[
 (z,P)\in V^{\iota_p}(\Cp),\qquad
 z_i\in D_p,\qquad P_i=\operatorname{Exp}_{E,p}(z_i)
\]
satisfy, for some $\eta\in\mathcal R_V$,
\[
 \sum_i\iota_p(\eta_i)z_i=0,
 \qquad
 \sum_i\iota_p(\eta_i)(P_i)=O.
\]
The same conclusion holds under $\dim V\le n$ on restricting
to supersingular primes. The finite set and threshold can be chosen
independently of the embeddings $\iota_p$.

Equivalently, the arguments belong to the Lie algebras of finitely
many fixed proper algebraic subgroups of $E^n_{\overline\Q}$,
interpreted through the same embeddings.
\end{corollary}
\begin{proof}
Enlarge $B$ to include a number field of definition of $V$.
The rank theorem is unchanged, since adjoining fixed algebraic
coefficients does not change transcendence degree. Enumerate the
nonzero rows in the countable set $\cO_E^n$. If no finite
eventual list worked, choose increasing primes, embeddings, and
points avoiding the first $j$ rows at the $j$-th prime.
Their ultraproduct has $F_E$-rank $n$, but its fixed
algebraic equations give transcendence degree at most
$\dim V<n$. This contradicts Theorem~\ref{ell:cm-rank}.
The same diagonal argument among supersingular primes contradicts
the strict bound when $\dim V\le n$. Since the choices in
this contradiction may include the embeddings, it also proves
the asserted uniformity in them. The point relation follows
from the argument relation by the exponential homomorphism.

For each nonzero row $\eta$, let
\[
 H_\eta=\ker\left(E^n\longrightarrow E,
                  (P_i)\longmapsto\sum_i\eta_i(P_i)\right).
\]
A nonzero endomorphism of an elliptic curve is an isogeny, so
this homomorphism is surjective and $H_\eta$ is proper.
Its Lie algebra is the kernel of the corresponding differential
row. These are the required subgroups; their connectedness or
any additional module structure is unnecessary.
\end{proof}

\subsection{The first contact circle beyond the universal disc}
\label{ell:supersingular-contact}

Fix an elliptic curve $E/\Q$, a Weierstrass equation, and the
parameter $z=-x/y$ at the identity. Write its normalized formal
logarithm as
\[
 \ell_E(z)=\sum_{j\ge1}c_j\frac{z^j}{j},\qquad c_1=1,
 \qquad m=\operatorname{ord}_0(\ell_E(z)-z).
\]
The integer $m\ge2$ is finite. Indeed, equality $\ell_E=z$ would
identify the invariant differential with $dz$, whereas a nonconstant
rational function on a smooth proper curve has a pole and its
differential has a pole in characteristic zero. After excluding
finitely many primes, all $c_j$ are integral and $c_m/m$ is a unit.

\begin{proposition}
\label{ell:supersingular-contact-circle}
For every sufficiently large supersingular good prime $p$, the
equation $\ell_E(z)=z$ has exactly $p^2-m$ simple nonzero roots with
\[
 v_p(z)=\frac{1}{p^2-m},
\]
and no nonzero root with greater valuation. In particular, it has
no nonzero root on the universal disc $D_p$.
\end{proposition}
\begin{proof}
The Atkin--Swinnerton-Dyer congruences give
$c_p\equiv a_p(E)\pmod p$ and, with $c_{u/p}=0$ when $p\nmid u$,
\begin{equation}\label{ell:asd-contact-recurrence}
 c_{up}-a_p(E)c_u+pc_{u/p}\equiv0
       \pmod {p^{1+v_p(u)}}\qquad(u\ge1);
\end{equation}
see \cite[Corollary~2.1(c)]{Sadek}. At a supersingular prime $p>3$,
$a_p(E)=0$. Induction on $v_p(j)$ in
\eqref{ell:asd-contact-recurrence} therefore gives
\begin{equation}\label{ell:ss-coefficient-bound}
 v_p(c_j)\ge\left\lceil\frac{v_p(j)}2\right\rceil,
 \qquad
 v_p(c_j/j)\ge-\left\lfloor\frac{v_p(j)}2\right\rfloor.
\end{equation}
Taking $u=p$ also gives $c_{p^2}\equiv-p\pmod {p^2}$.

Assume $p>m$ and put $A=c_m/m$, a $p$-adic unit. Choose
$\rho\in\overline{\Q}_p$ with $\rho^{p^2-m}=p$. The series
\[
 H(U)=\rho^{-m}\bigl(\ell_E(\rho U)-\rho U\bigr)
\]
is restricted, by \eqref{ell:ss-coefficient-bound}. Its coefficient
of $U^m$ is $A$, and that of $U^{p^2}$ is $c_{p^2}/p\equiv-1
\pmod p$. Every other coefficient has positive valuation. For
$m<j<p^2$, this follows because $c_j/j$ is integral. For $j>p^2$,
set $h=\lfloor v_p(j)/2\rfloor$; the coefficient valuation is at
least
\[
 \frac{j-m}{p^2-m}-h>0.
\]
For $h=0,1$ the strict inequality is immediate. For $h\ge2$, use
$j\ge p^{2h}$ and
\[
 p^{2h}-m>h(p^2-m).
\]
Consequently
\[
 \overline H(U)=\overline A U^m-U^{p^2}.
\]
Its nonzero roots satisfy $U^{p^2-m}=\overline A$ and are all
simple, since $p\nmid m$. Hensel lifting gives precisely $p^2-m$
unit roots of $H$, each simple, and hence the asserted roots of
$\ell_E(z)-z$. If $v_p(z)>v_p(\rho)$, the degree-$m$ term strictly
dominates every later term, so no further nonzero root is possible
there. Finally, $1/(p^2-m)<1/(p-1)$ for $p>m$, which excludes
nonzero roots from $D_p$.
\end{proof}

For a short Weierstrass equation $y^2=x^3+Ax+B$, the expansion starts
\[
 \ell_E(z)=z+\frac{2A}{5}z^5+\frac{3B}{7}z^7+O(z^9).
\]
Thus $m=5$ if $A\ne0$, and $m=7$ if $A=0$; a quadratic contact
term is not intrinsic. The proposition identifies the first circle
of nonzero logarithmic contact beyond $D_p$. It makes no assertion
that these are all the roots in the full logarithm domain
$v_p(z)>0$, or that $D_p$ is the maximal convergence disc of the
elliptic exponential.

\section{Restricted powers and boundary contact}\label{sec:p-curvature}

The boundary correction also has a direct intersection-theoretic
interpretation.  If $D$ is an invariant vector field in characteristic
$p$, its restricted power $D^{[p]}$ is its $p$-fold iterate as a
derivation.  This operator identifies the divided-power Taylor terms
which can compete with the first nonzero term near the boundary of
$D_p$.  For a one-dimensional foliation, its transverse class is the
$p$-curvature of the foliation, in the sense recalled in
\cite[Section~2.1.1]{Bost}.  We use it here to count intersections at
individual primes.  Throughout this section, put
$\alpha_p=1/(p-1)$.

\subsection{The first transverse pairing}

Let $G/\Q$ be a smooth commutative algebraic group, let $D$ be an
invariant vector field over $\Q$, and let $F(T,P)$ be a rational
function regular near $q=(0,e)$ in $\mathbb A^1\times G$.  Write
\[
 \delta=\partial_T+D,\qquad
 f(T)=F\bigl(T,\operatorname{Exp}_G(TD)\bigr)
     =\sum_{n\ge0}b_n\frac{T^n}{n!},
 \qquad b_n=(\delta^nF)(q).
\]
Assume that $f$ has finite order $m\ge2$ at zero.  Spread the group,
the vector field, and the function over $\Z[1/N]$, on an open neighborhood
of the identity where $F$ is regular.  All $b_n$ are then integral
outside a single finite set of primes, independently of $n$.
In this subsection we also exclude $p\le m+1$ and the primes at
which $b_m$ is not a unit.

In characteristic $p$, the summands of $\overline\delta$ commute
and $\partial_T^p=0$, so
\[
 \overline\delta^{p}=\overline D^{[p]}.
\]
The transverse $p$-curvature of the line field generated by
$\overline\delta$ is its class modulo that line field.  Since
$\delta F(q)=0$, the pairing
\begin{equation}\label{pc:eq-pairing}
 \kappa_p
 =d\overline F_q\bigl([\overline\delta^{p}]
       \bmod\cO\overline\delta\bigr)
 =(\overline D^{[p]}\overline F)(q)
 =\overline b_p
\end{equation}
is well defined.

\begin{proposition}\label{pc:transverse-contact}
If $\kappa_p\ne0$, the function $f$ has exactly $p-m$ nonzero
zeros in $D_p$.  All are simple and satisfy
\[
 v_p(T)=\frac1{p-m}.
\]
If $\overline D^{[p]}=0$ as a derivation, then $f$ has no nonzero
zero in $D_p$.
\end{proposition}

\begin{proof}
Put $r=v_p(T)>\alpha_p$.  The degree-$m$ term has
valuation $mr$, and, when $\kappa_p\ne0$, the degree-$p$ term has
valuation $pr-1$.  Terms with $m<n<p$ have valuation greater than
$mr$.  If $n>p$, Legendre's formula, with $s_p(n)$ denoting the
base-$p$ digit sum, gives
\[
 v_p\left(b_n\frac{T^n}{n!}\right)-(pr-1)
 \ge(n-p)r+1-v_p(n!)
 >\frac{s_p(n)-1}{p-1}\ge0.
\]
Only degrees $m$ and $p$ can attain the minimum at a nonzero zero.
Their equality forces $r=1/(p-m)$.  Choose $\rho^{p-m}=p$.
The restricted series $\rho^{-m}f(\rho U)$ has integral
coefficients and reduction
\[
 \overline{b_m/m!}\,U^m-\kappa_pU^p,
\]
where the sign follows from Wilson's congruence.  After removing
$U^m$, the reduction has $p-m$ distinct nonzero roots.  Hensel
lifting and the valuation localization give the asserted count
and simplicity.

If $\overline D^{[p]}=0$, then $p\mid b_n$ for every $n\ge p$.
For these indices,
\[
 v_p\left(b_n\frac{T^n}{n!}\right)-mr
 \ge1+(n-m)r-v_p(n!)
 >1+\frac{1-m}{p-1}>0.
\]
All terms of degrees $m<n<p$ also have valuation greater than
$mr$.  Thus the degree-$m$ term is the unique minimum.
\end{proof}

This proposition extends the two-term contact calculation of
Section~\ref{sec:formal-counting} to flows in groups of arbitrary
dimension.  Its proof requires only an integral vector field and
the displayed coefficient identity, so the same assertion holds
for a regular algebraic vector field on a smooth pointed variety.

\begin{remark}\label{pc:pairing-versus-operator}
The condition $\kappa_p=0$ is weaker than
$\overline D^{[p]}=0$.  On $\Gm^2$, take
\[
 D=Y_1\partial_{Y_1}+Y_2\partial_{Y_2},\qquad
 F=Y_1-Y_2+(Y_1-1-T)^2.
\]
The hypersurface is smooth at $(0,1,1)$, while its pullback is
$(e^T-1-T)^2$.  Its first transverse pairing vanishes, but it has
$p-2$ distinct nonzero zeros in $D_p$, each of multiplicity two.
Higher differential jets can therefore contribute when the first
pairing vanishes.  Their finite determination under restricted-power
nilpotence is treated in Appendix~\ref{app:finite-jets}.
\end{remark}

\subsection{Coupled quadratic contact}

The first case in which two invariant directions interact admits
an exact count.  Let $G/\Z_p$ be smooth and commutative, with
commuting integral invariant fields $D_1,D_2$, and suppose that
$p>2$ and
\begin{equation}\label{pc:eq-rank-one-nilpotent}
 \overline D_1^{[p]}=c\overline D_2,\qquad
 \overline D_2^{[p]}=0,\qquad c\in\mathbb F_p^\times.
\end{equation}
Let $F_1,F_2$ be integral regular functions near $(0,e)$ in
$\mathbb A^2\times G$, and set
\[
 \delta_i=\partial_{T_i}+D_i,\qquad
 f_a(T)=F_a\bigl(T,\operatorname{Exp}_G(T_1D_1+T_2D_2)\bigr).
\]
Assume that $f_a=Q_a+O((T_1,T_2)^3)$, where $Q_1,Q_2$ are
integral homogeneous quadratics whose reductions have no common
zero in $\mathbb P^1(\overline{\mathbb F}_p)$.  Define
\begin{equation}\label{pc:eq-coupled-pairing}
 \kappa_a=c(\overline D_2\overline F_a)(0,e),\qquad
 \kappa=(\kappa_1,\kappa_2),\qquad
 g(s)=\det\bigl(\overline Q(1,s),\kappa\bigr).
\end{equation}

\begin{theorem}\label{pc:coupled-count}
Suppose $\kappa\ne0$ and $g$ has degree two and two distinct
roots over $\overline{\mathbb F}_p$.  Then $f_1=f_2=0$ has
exactly $2(p-2)$ nonzero solutions in $D_p^2$.  Each solution
is simple and satisfies
\begin{equation}\label{pc:eq-coupled-radius}
 \min\{v_p(T_1),v_p(T_2)\}=v_p(T_1)=\frac1{p-2}.
\end{equation}
The intersection multiplicity at the origin is four.
\end{theorem}

\begin{proof}
Write the integral divided-power coefficients as
\[
 f_j(T)=\sum_{a,b\ge0}b_{j,(a,b)}\frac{T_1^aT_2^b}{a!b!},
 \qquad b_{j,(a,b)}=(\delta_1^a\delta_2^bF_j)(0,e)\in\Z_p.
\]
Equation~\eqref{pc:eq-rank-one-nilpotent} implies
\[
 \overline\delta_1^{p}=c\overline D_2,\qquad
 \overline\delta_1^{p^2}=0,\qquad
 \overline\delta_2^{p}=0.
\]
Consequently $p\mid b_{j,(a,b)}$ if $a\ge p^2$ or $b\ge p$.
Among the remaining indices of total degree at least three, the
only one with $s_p(a)+s_p(b)=1$ is $(p,0)$, whose coefficient
residue is $\kappa_j$.

At a nonzero point of $D_p^2$, put
$r=\min(v_p(T_1),v_p(T_2))$.  For $a+b>2$, the valuation of
the corresponding term minus $2r$ is at least
\begin{equation}\label{pc:eq-multidegree-estimate}
 v_p(b_{j,(a,b)})
 +\frac{s_p(a)+s_p(b)-2}{p-1}
 +(a+b-2)(r-\alpha_p).
\end{equation}
This is positive if $p\mid b_{j,(a,b)}$, since $p>2$, or if
the digit sum is at least two.  Therefore
\begin{equation}\label{pc:eq-two-vector-terms}
 f(T)=Q(T)+B\frac{T_1^p}{p!}+R(T),
 \qquad B\in\Z_p^2,\quad \overline B=\kappa,
\end{equation}
where both components of $R(T)$ have valuation greater than
$2r$.  This estimate holds for the sum of the omitted terms:
factorial integrality gives convergence on a slightly larger
closed polydisc still contained in $D_p^2$, so their valuations
tend to infinity.

Choose $\tau$ with $v_p(\tau)=r$.  The reduced vector
$\overline{T/\tau}$ is nonzero.  The hypothesis on $Q$ implies
that some component of $Q(T)$ has valuation exactly $2r$.
Since some component of $B$ is a unit, a common zero in
\eqref{pc:eq-two-vector-terms} requires
\begin{equation}\label{pc:eq-balance}
 p\,v_p(T_1)-1=2r.
\end{equation}
If $v_p(T_1)>r$, its projective residue direction is $[0:1]$.
Dividing by $\tau^2$ and reducing would then make
$\overline Q(0,1)$ proportional to $\kappa$.  This contradicts
the degree-two hypothesis on $g$, whose leading coefficient is
$\det(\overline Q(0,1),\kappa)$.  Hence $v_p(T_1)=r$, and
\eqref{pc:eq-balance} proves~\eqref{pc:eq-coupled-radius}.

Choosing $\zeta$ with $\zeta^{p-2} = p$, the rescaled series
$\zeta^{-2}f(\zeta U)$ form an integral restricted system on the closed
unit bidisc whose reduction, by Wilson's congruence, is
\begin{equation}\label{pc:eq-reduced-coupled-system}
 \overline Q(U)-\kappa U_1^p=0.
\end{equation}
Since any nonzero solution has $U_1 \ne 0$, writing $U = t(1,s)$
forces $s$ to be one of the two roots of $g$; for each such $s$
there is a unique $a_s \ne 0$ with $\overline Q(1,s) = a_s\kappa$,
leaving $t^{p-2} = a_s$, which has $p - 2$ distinct nonzero solutions.

Because the Frobenius term in~\eqref{pc:eq-reduced-coupled-system} has
zero derivative, homogeneity of $Q$ gives at each solution
\[
 \det D\overline Q\bigl(t(1,s)\bigr)
       =-2t^2a_sg'(s)\ne0.
\]
Multivariate Hensel lifting gives a unique simple zero in each
of these $2(p-2)$ residue classes.  The localization already
proved shows that every nonzero analytic solution belongs to
one of them.  Finally, the quadratic initial forms have no
common projective zero and form a homogeneous regular sequence;
their complete-intersection length is $2\cdot2=4$.  The same
length is the local intersection multiplicity of $f_1,f_2$ at
the origin.
\end{proof}

\subsection{A fixed Jacobian and a fixed surface}

The coupled case occurs for characteristic-zero algebraic data
independent of $p$.  Let
\[
 C/\Q:\ y^2=x^5-1,\qquad A=\operatorname{Jac}(C).
\]
The curve and its Jacobian have good reduction away from $2,5$.
Let $D_1,D_2$ be the invariant fields dual to
$\omega_1=dx/y$, $\omega_2=x\,dx/y$, viewed as invariant
differentials on $A$.

For an odd good prime, write
\[
 (x^5-1)^{(p-1)/2}=\sum_r c_rx^r.
\]
Cartier acts by
\begin{equation}\label{pc:eq-cartier}
 \mathcal C\omega_j=\sum_{i=1}^2c_{pi-j}^{1/p}\omega_i.
\end{equation}
Indeed, apply Cartier to
$x^{j-1}(x^5-1)^{(p-1)/2}dx/y^p$; precisely the monomials
of degree $pi-1$ survive.  This is the hyperelliptic formula
with the column-vector convention of
\cite[Sections~2.4 and~3.1]{AchterHowe}.
Cartier's duality identity~\cite[formula~(6)]{Cartier} gives
\[
 \langle\mathcal C\omega,D\rangle^p
 =\langle\omega,D^{[p]}\rangle
       -D^{p-1}\langle\omega,D\rangle.
\]
For invariant forms and fields the last term is zero.  Pairing
\eqref{pc:eq-cartier} with $D_k$ therefore yields
\begin{equation}\label{pc:eq-cartier-transpose}
 D_k^{[p]}=\sum_{j=1}^2c_{pk-j}D_j.
\end{equation}
Thus over $\mathbb F_p$ the restricted-power matrix on the Lie
algebra is the transpose of the displayed Cartier matrix.

The nonzero coefficients in the polynomial are exactly
\[
 c_{5k}=(-1)^{(p-1)/2-k}\binom{(p-1)/2}{k},
 \qquad 0\le k\le(p-1)/2,
\]
all of which are nonzero modulo $p$.  Substitution in
\eqref{pc:eq-cartier-transpose} gives
\begin{equation}\label{pc:eq-prime-classes}
\begin{array}{c|cc}
 p\bmod5 & D_1^{[p]} & D_2^{[p]}\\ \hline
 2 & c_{p-2}D_2\ne0 & 0\\
 3 & 0 & c_{2p-1}D_1\ne0\\
 4 & 0 & 0.
\end{array}
\end{equation}
In the first two rows the restricted-power operator has rank
one and square zero.  The indices $(p-2)/5$ and $(2p-1)/5$
lie in the stated binomial range whenever their rows apply.

Choose rational local parameters $u_1,u_2$ on an affine
neighborhood $U$ of $e$, with $u_i(e)=0$ and
$du_i(e)=\omega_i(e)$.  Write
\[
 u_i\bigl(\operatorname{Exp}_A(T_1D_1+T_2D_2)\bigr)
     =T_i+B_i(T)+O((T_1,T_2)^3),
\]
where $B_i$ are fixed homogeneous quadratics over $\Q$.
Set
\[
 Q_1=T_1^2+T_2^2,\qquad Q_2=T_1^2+2T_2^2,
\]
and define functions on $\mathbb A^2\times U$ by
\begin{equation}\label{pc:eq-fixed-surface}
 F_i(T,P)=u_i(P)-T_i-B_i(T)+Q_i(T).
\end{equation}
Their differentials at $q=(0,e)$ are $du_i-dT_i$, which are
independent.  Their zero locus is thus a surface smooth at $q$.
Its unique geometric irreducible component through $q$ is
Galois invariant, because $q$ is rational, and is defined over
$\Q$.  Let $V$ be its closure in $\operatorname{Lie}(A)\times A$.

The passage to this component does not change the analytic
intersection under study.  Shrink an ambient neighborhood of
$q$ so that it meets no other geometric component and the zero
locus is smooth there.  On that neighborhood $V$ is defined by
\eqref{pc:eq-fixed-surface}.  After spreading out and excluding
finitely many primes, this equality persists on an integral
open neighborhood of the reduction of $q$.  Every point of
the formal residue neighborhood of $q$ lies in this open set.
For $T\in D_p^2$, both $T$ and the parameters of
$\operatorname{Exp}_{A,p}(T)$ have positive valuation, so all
the exponential points in question belong to it.

\begin{corollary}
\label{pc:fixed-jacobian-example}
The fixed surface $V/\Q$ just constructed has exactly $2(p-2)$
nonzero exponential intersections
\[
 (T,\operatorname{Exp}_{A,p}(T))\in V(\Cp),\qquad T\in D_p^2,
\]
at every sufficiently large prime $p\equiv2,3\pmod5$.  All are
simple, and $\min_i v_p(T_i)=1/(p-2)$.  The origin has
intersection multiplicity four.  At every sufficiently large
prime $p\equiv4\pmod5$, there is no nonzero intersection in
$D_p^2$.
\end{corollary}

\begin{proof}
For $p\equiv2\pmod5$, put $c=c_{p-2}$.  Since
$D_ju_i(e)=\delta_{ij}$, the pairing vector is $\kappa=(0,c)$
and $g(s)=c(1+s^2)$.  The two quadratics have no common
projective zero, and $g$ has distinct roots for $p>2$.
Theorem~\ref{pc:coupled-count} applies.

For $p\equiv3\pmod5$, interchange the input coordinates and
fields: $S_1=T_2$, $S_2=T_1$.  Then
\[
 Q(S)=(S_1^2+S_2^2,\ 2S_1^2+S_2^2),\qquad
 \kappa=(c_{2p-1},0),
\]
so $g(s)=-c_{2p-1}(2+s^2)$ again has degree two and distinct
roots, and the same theorem applies.

For $p\equiv4\pmod5$, both restricted powers are zero.
The divided-power coefficient is then divisible by $p$
whenever either index is at least $p$.  Every other index of
total degree greater than two has digit sum greater than two.
Estimate~\eqref{pc:eq-multidegree-estimate} now puts every
higher term strictly above $2r$, whereas some component of
$Q(T)$ has valuation $2r$ at each nonzero $T$.  A common zero
is impossible.
\end{proof}

\begin{corollary}\label{pc:hyperplane-avoidance}
For every finite collection of nonzero rational linear forms
in $T_1,T_2$, all the nonzero points of
Corollary~\ref{pc:fixed-jacobian-example} avoid their zero sets
at every sufficiently large prime $p\equiv2,3\pmod5$.
\end{corollary}

\begin{proof}
Clear denominators and write a form as $aT_1+bT_2$, with
$(a,b)\in\Z^2\setminus\{(0,0)\}$.  In the class $2$, the
leading residue of $T_2/T_1$ satisfies $s^2=-1$.  An exact
relation $aT_1+bT_2=0$ therefore forces
$p\mid a^2+b^2$, after discarding primes at which $(a,b)$
reduces to $(0,0)$.  In the class $3$, the leading residue of
$T_1/T_2$ satisfies $s^2=-2$, and the relation forces
$p\mid b^2+2a^2$.  Both positive integers are nonzero, so each
form accounts for only finitely many primes.
\end{proof}

\begin{remark}\label{pc:nilpotence-limitation}
The same fixed characteristic-zero data therefore exhibit
$2(p-2)$ transverse intersections when the restricted-power
operator is nonzero nilpotent, and none when it is zero.
In particular, nilpotence alone does not imply a finite
rational-hyperplane cover at the dimension threshold
$\dim V=\dim A=2$.

This example is separate from the abelian rigidity theorem
with endomorphism ring $\Z$.  The automorphism
$(x,y)\mapsto(\zeta_5x,y)$ induces an embedding
\[
 \Q(\zeta_5)\hookrightarrow
       \operatorname{End}_{\overline\Q}(A)\otimes\Q.
\]
Indeed it has order five, acts nontrivially on the regular
differentials with eigenvalues $\zeta_5,\zeta_5^2$, and has
minimal polynomial $\Phi_5$.  This gives complex multiplication
by a degree-four CM field.  No assertion about primes
$p\equiv1\pmod5$ is needed for the comparison above.
\end{remark}

\section{Exceptional subgroup geometry}\label{sec:exceptional-geometry}

The strict rank inequalities give a more precise geometric reduction
than the full-domain multiplicative theorem. We treat together the
following two settings:
\begin{enumerate}[label=\textup{(\roman*)}]
\item $A=E$ is the fixed elliptic curve of
Section~\ref{sec:elliptic}, with
$\operatorname{End}_{\overline\Q}(E)=\Z$; the primes are supersingular
primes of good reduction and the domain is
$D_p=\{z\in\Cp:v_p(z)>1/(p-1)\}$.
\item $A=\Gm$; a real number $c>1$ is fixed, the primes are all
sufficiently large primes, and the domain is
$D_{p,c}=\{z\in\Cp:v_p(z)\ge c/(p-1)\}$.
\end{enumerate}
We identify $\operatorname{Lie}(A)$ with $\Ga$ using the chosen
invariant differential. Put $G=\Ga\times A$, write $e_A$ for the
identity of $A$, and let $\mathbf e_n=(0,e_A^n)\in G^n$.
In either setting, $\Gamma_{A,p}^{(n)}$ denotes the exponential
graph on the indicated domain in $n$ variables. Every ultraproduct
tuple on these graphs with $z\ne0$ satisfies
\begin{equation}\label{geo:strict-rank}
 \td_{\Q}\Q(z,P)\ge\ldim_{\Q}z+1.
\end{equation}
This is Theorem~\ref{ell:rank} in the elliptic case and the inequality
proved in Proposition~\ref{prop:margin} in the multiplicative case.
Prime thresholds below are restricted to the indicated primes and
may depend on $c$ in setting~\textup{(ii)}.

\subsection{Matched subgroups and terminal dimensions}

For a rational subspace $L\subseteq\Q^n$ of dimension $r$, let
$L_{\Ga}\subseteq\Ga^n$ be its associated algebraic linear subspace.
Choose an integer basis of the saturated lattice $L\cap\Z^n$ and
extend it to the columns of a matrix $M\in\mathrm{GL}_n(\Z)$.
Let $M_A$ be the automorphism of $A^n$ induced by that integer
matrix. Define
\[
 B_L=M_A\bigl(A^r\times\{e_A\}^{n-r}\bigr),
 \qquad H_L=L_{\Ga}\times B_L\subseteq G^n.
\]
These definitions are independent of the chosen basis and completion:
$B_L$ is equivalently the common kernel of the homomorphisms
$q:A^n\to A$ for $q\in L^\perp\cap\Z^n$.
Here $q(P)=\sum_i[q_i]P_i$ for an elliptic curve and
$q(P)=\prod_iP_i^{q_i}$ for $\Gm$.
In particular, $H_L$ is connected, has dimension $2r$, and the map
\begin{equation}\label{geo:matched-embedding}
 \psi_L:G^r\longrightarrow H_L,\qquad
 (u,Q)\longmapsto\bigl(M(u,0),M_A(Q,e_A^{n-r})\bigr)
\end{equation}
is an isomorphism over $\Q$. Both $M$ and $M^{-1}$ have integer
entries. Consequently this identification preserves the chosen
valuation domains and exponential graphs in both directions.

\begin{proposition}
\label{geo:terminal}
In either setting above, let $V/\Q\subseteq G^n$ be a nonempty
closed variety of dimension $d\le n$. There is a finite list of
embeddings $\psi_j:G^{r_j}\hookrightarrow G^n$ of the form
\eqref{geo:matched-embedding}, with images $H_{L_j}$, such that
$W_j=\psi_j^{-1}(V)$ is nonempty and satisfies either
\[
 r_j=0,\quad W_j=G^0,
 \qquad\text{or}\qquad
 1\le r_j\le d-1,\quad \dim W_j=r_j+1.
\]
For every sufficiently large allowed prime,
\[
 V(\Cp)\cap\Gamma_{A,p}^{(n)}
 =\bigcup_j\psi_j\bigl(W_j(\Cp)\cap\Gamma_{A,p}^{(r_j)}\bigr).
\]
The list can be empty. The rank-zero branch, when present, maps to
$\mathbf e_n$.
\end{proposition}
\begin{proof}
Use the integer-coordinate elimination of
Proposition~\ref{prop:successive-elimination}. The change is its
stopping rule: Theorem~\ref{ell:finite-relations}, respectively
Proposition~\ref{prop:margin}, supplies a finite list of nonzero
relations on a variety $Z\subseteq G^r$ whenever $\dim Z\le r$.
Make every row primitive. It extends to a unimodular matrix, which
identifies its matched relation locus with $G^{r-1}$.
Each child is the inverse image of the original $V$ under the
composite embedding, and has dimension at most $\dim Z$.

Continue whenever the child is nonempty, its rank is positive, and
its dimension does not exceed that rank. A positive-rank terminal
child of rank $r$ has dimension greater than $r$. Immediately before
the last step, however, its parent had dimension at most $r+1$.
Its dimension is therefore exactly $r+1$. Dimensions never increase,
so $r+1\le d$. A nonempty rank-zero child is the single origin.
The tree has finite depth and finite branching; the maximum of its
prime thresholds works for all branches. The graph-preserving
identifications give the asserted equality.
\end{proof}

Thus the ordinary full-domain stopping dimension $\dim W=r$ becomes
$\dim W=r+1$ in the two strict-rank settings. As in
Section~\ref{subsec:successive-elimination}, a step with no dimension
drop on an irreducible component means that the component is
contained in the imposed matched subgroup.

\begin{corollary}
\label{geo:intersection-criterion}
Under the hypotheses of Proposition~\ref{geo:terminal}, suppose
\[
 \dim(V\cap H_L)\le\dim L
 \quad\text{for every rational }L\subseteq\Q^n
 \text{ with }1\le\dim L\le d-1.
\]
Then, for every sufficiently large allowed prime,
$V(\Cp)\cap\Gamma_{A,p}^{(n)}\subseteq\{\mathbf e_n\}$.
In particular this conclusion holds without further hypotheses
when $d\le1$.
\end{corollary}
\begin{proof}
The displayed inequality excludes each positive-rank terminal branch,
since $\dim(V\cap H_{L_j})=\dim W_j=r_j+1$.
\end{proof}

\subsection{Exact classification for surfaces}

\begin{theorem}
\label{geo:surfaces}
In either setting, let $n\ge2$ and let $V/\Q\subseteq G^n$ be a
closed variety with $\dim V\le2$. The set
\[
 \mathcal L(V)=\{L\subseteq\Q^n:\dim L=1,\ H_L\subseteq V\}
\]
is finite. For every sufficiently large allowed prime,
\begin{equation}\label{geo:surface-equality}
 V(\Cp)\cap\Gamma_{A,p}^{(n)}
 =\bigl(V(\Cp)\cap\{\mathbf e_n\}\bigr)
 \cup\bigcup_{L\in\mathcal L(V)}
       \bigl(H_L(\Cp)\cap\Gamma_{A,p}^{(n)}\bigr).
\end{equation}
In particular, an irreducible surface either equals $H_L$ for a
rational line $L$, or has only the possible origin on the specified
exponential graphs at all sufficiently large allowed primes.
\end{theorem}
\begin{proof}
Each $H_L$ is an irreducible surface. If it is contained in $V$,
it is an irreducible component of $V$. Distinct lines give distinct
additive projections, so $\mathcal L(V)$ is finite.
By Proposition~\ref{geo:terminal}, a positive-rank terminal branch
has rank $r\le1$ and dimension $r+1$. Hence $r=1$ and
$W\subseteq G$ has dimension two. Since $G$ is an irreducible
surface, $W=G$ and the corresponding $H_L$ is contained in $V$.
The terminal covering gives one inclusion in
\eqref{geo:surface-equality}; the reverse inclusion is immediate.
\end{proof}

For elliptic curves this describes the graph on the entire universal
disc at sufficiently large supersingular primes. For $\Gm$ it
describes every fixed-margin graph. It makes no corresponding
claim for the full multiplicative convergence domain, where the
boundary examples of Section~\ref{subsec:scalar-sharpness} apply.

\subsection{A projection criterion in arbitrary dimension}

\begin{proposition}
\label{geo:quasifinite}
In either setting, let $V/\Q\subseteq G^n$ be any closed variety.
Let $U$ be the quasi-finite locus of the additive projection
$\pi_a:V\to\Ga^n$, and put $N=V\setminus U$. Then $N$ is a
fixed closed subvariety defined over $\Q$, and
\[
 V(\Cp)\cap\Gamma_{A,p}^{(n)}
 \subseteq N(\Cp)\cup\{\mathbf e_n\}
\]
for every sufficiently large allowed prime. If every fiber of
$\pi_a$ is finite, only the origin can occur. If $V$ is irreducible
and $\pi_a$ is generically finite onto its image, $N$ is proper.
There is no dimension restriction on $V$ in this proposition.
\end{proposition}
\begin{proof}
The quasi-finite locus of a finite-type morphism is open. At a point
of this locus, the extension of residue fields over its image is
finite; see \cite[Tag~01TC]{Stacks}. Thus a field-valued point
$(z,P)\in U$ satisfies
\[
 \td_{\Q}\Q(z,P)=\td_{\Q}\Q(z).
\]
If nonzero graph points in $U$ existed at unbounded allowed primes,
choose such points at an increasing sequence of primes and form
their nonprincipal ultraproduct. Membership in the fixed open set
$U$ persists. Writing $r=\ldim_{\Q}z$, inequality
\eqref{geo:strict-rank} would give
\[
 r+1\le\td_{\Q}\Q(z,P)
      =\td_{\Q}\Q(z)\le r,
\]
a contradiction. The last inequality follows by expressing all
coordinates of $z$ as rational linear combinations of $r$ of them.
Finite fibers make the entire morphism quasi-finite. Generic
finiteness on an irreducible variety gives a nonempty quasi-finite
locus, proving the remaining statements.
\end{proof}

\subsection{A threefold obstruction to finite coset descriptions}

The surface classification has a precise limit: in higher dimensions
the graph intersection need not be covered by finitely many
algebraic-group cosets contained in the variety, even at a single
prime. This failure occurs in both settings above.

In $G^4$ consider the fixed variety
\begin{equation}\label{geo:threefold}
 V=\{z_3=z_4=0,\quad P_3=P_4=e_A,\quad z_2=z_1^2\}.
\end{equation}
The coordinates $P_1,P_2$ are unrestricted, so
$V\simeq\mathbb A^1\times A^2$ is an irreducible threefold and
$\dim V=3<4$. For every allowed prime it contains the graph points
\[
 \bigl(t,t^2,0,0;
   \operatorname{Exp}_{A,p}(t),
   \operatorname{Exp}_{A,p}(t^2),e_A,e_A\bigr)
\]
for all $t$ in the chosen domain. Indeed, positive valuation of $t$
ensures that $t^2$ lies in that domain as well. These points form an
infinite set, even after restricting $t$ to any sufficiently small
disc of fixed positive depth.

Let $C\subseteq V$ be an algebraic-group coset over $\Cp$. Its
image under the additive projection is a coset of an algebraic
subgroup of $\Ga^4$, hence an affine linear subspace in
characteristic zero. This remains true for disconnected subgroups.
That image is contained in the parabola
\[
 \{(t,t^2,0,0):t\in\Cp\},
\]
which contains no affine line. Consequently the image is a single
point. An exponential graph has at most one point above a given
additive tuple, so $C$ contains at most one of the graph points.
No finite collection of such cosets can cover the infinite
intersection in \eqref{geo:threefold}.

Here the matched relations delete the last two coordinate pairs.
The remaining variety has dimension three in two pairs, exactly the
terminal equality $\dim W=r+1$ of
Proposition~\ref{geo:terminal}. The general conclusion is therefore
a finite reduction to matched subgroup intersections of specified
dimensions. Those terminal intersections can still contain
nonlinear analytic families.

\section{Formal families and complex exponential intersections}
\label{sec:formal-complex}

The fixed-depth result has consequences for ordinary formal
exponentiation over every characteristic-zero coefficient field.
They use the finite lists of standard rational relations, rather
than an identification of an arbitrary power-series field with the
ultraproduct. In this section put $G=\Ga\times\Gm$ and
$\mathbf e_n=(0,1)\in G^n$. For a rational subspace $L\subseteq\Q^n$,
write $H_L=L_{\Ga}\times T_L$, where
\[
 T_L=\{Y\in\Gm^n:Y^q=1\text{ for every }
                      q\in L^\perp\cap\Z^n\}.
\]
These are the multiplicative matched subgroups of
Section~\ref{sec:exceptional-geometry}.

\subsection{Transfer to formal families and successive elimination}

\begin{proposition}
\label{formal:transfer}
Let $V/\Q\subseteq G^n$ be closed with $\dim V\le n$.
The finite set $\mathcal Q_V$ in Corollary~\ref{cor:fixed-depth}
may be chosen so that, for every characteristic-zero field $K$,
every integer $\ell\ge1$, and
\[
 R=K[[t_1,\ldots,t_\ell]],\qquad
 \mathfrak m=(t_1,\ldots,t_\ell),
\]
one has
\[
 x\in\mathfrak m^n,\quad (x,\exp x)\in V(R)
 \quad\Longrightarrow\quad q\cdot x=0
       \text{ for some }q\in\mathcal Q_V.
\]
The relation is an identity in all parameters. The same finite list
covers the complex analytic germ of the exponential intersection at
$\mathbf e_n$.
\end{proposition}
\begin{proof}
Choose Laurent-polynomial equations $F_1,\ldots,F_m$ over $\Q$
for $V$, and put
\[
 f_i(X)=F_i(X,\exp X)\in\Q[[X]],\qquad
 H(X)=\prod_{q\in\mathcal Q_V}(q\cdot X).
\]
If the list is empty, use the convention $H=1$.
Choose one prime $p>2$ large enough for
Corollary~\ref{cor:fixed-depth} at depth $1$.
The series $f_i(pZ)$ belong to the Tate algebra
$\Cp\langle Z_1,\ldots,Z_n\rangle$. At every common zero in its
closed unit polydisc, $H(pZ)$ vanishes. The Nullstellensatz for
Tate algebras over an algebraically closed complete valued field
therefore gives an integer $a\ge1$ such that
\[
 H(pZ)^a\in(f_1(pZ),\ldots,f_m(pZ))
                       \Cp\langle Z\rangle;
\]
see \cite[Corollary~7.18]{AschenbrennerSrhir}.
Pass to formal series and make the invertible formal change
$X=pZ$. This gives
\[
 H(X)^a=\sum_i f_i(X)g_i(X),\qquad g_i\in\Cp[[X]].
\]
Choose a $\Q$-linear map $\rho:\Cp\to\Q$ fixing $\Q$, and apply it
coefficientwise to the $g_i$. Each coefficient of a product is a
finite sum, and each $f_i$ has rational coefficients. Consequently
\begin{equation}\label{formal:certificate}
 H^a\in(f_1,\ldots,f_m)\Q[[X]].
\end{equation}
No convergence of the descended coefficients is required.

Substitute $x\in\mathfrak m^n$ into this identity. Since $R$ is an
integral domain, $H(x)^a=0$ forces one factor $q\cdot x$ to vanish.
The certificate and the list are independent of $K$ and $\ell$.

For the analytic assertion, let $A=\mathbb C\{X\}$ be the local
ring of convergent power series. The $f_i$ belong to $A$.
Its completion $A\to\mathbb C[[X]]$ is faithfully flat, so
\eqref{formal:certificate} implies
$H^a\in(f_1,\ldots,f_m)A$. Hence $H$ vanishes on the analytic
intersection germ, proving the assertion.
\end{proof}

\begin{theorem}
\label{formal:elimination}
Let $V/\Q\subseteq G^n$ be closed with $d=\dim V\le n$.
There is a finite list of rational subspaces
$L_1,\ldots,L_N\subseteq\Q^n$ and matched embeddings
$\psi_j:G^{r_j}\to G^n$, with image $H_{L_j}$ and
$r_j=\dim L_j$, such that every normalized formal exponential
family on $V$, over every $K$ and with every finite number of
parameters, is contained in one $H_{L_j}$.
For $W_j=\psi_j^{-1}(V)$, each retained branch satisfies
\[
 r_j=0,\quad W_j=G^0,
 \qquad\text{or}\qquad
 1\le r_j\le d-1,\quad \dim W_j=r_j+1.
\]
The list may be empty. In particular, when $1\le d\le n$, the
additive families are covered by finitely many rational subspaces
of dimension at most $d-1$. Equivalently, one matrix from a fixed
finite list satisfies
\[
 M_jx=0,\qquad \operatorname{rank}M_j\ge n-d+1.
\]
\end{theorem}
\begin{proof}
Apply Proposition~\ref{formal:transfer} at every nonempty node
$Z/\Q\subseteq G^r$ with $r>0$ and $\dim Z\le r$.
A primitive relation $q\cdot x=0$ also gives
$(\exp x)^q=1$. Completing $q$ to a row of a unimodular integer
matrix identifies its matched kernel with $G^{r-1}$, as in
Proposition~\ref{prop:successive-elimination}.
Intersect with that kernel and delete the last coordinate pair.
Discard branches not containing the identity, since they support
no normalized formal families.

Continue whenever the number of remaining pairs is positive and
the variety dimension does not exceed that number. Each step
decreases the number of pairs; each node has only finitely many
children. Thus the tree is finite, uniformly in $K$ and the
parameters. At a positive-rank terminal node of rank $r$, its
dimension exceeds $r$, but its parent had dimension at most $r+1$.
Its dimension is therefore $r+1\le d$. A rank-zero branch is the
identity. The composed matched embeddings give the assertion.
\end{proof}

A dimension drop is not required at every elimination step.
On an irreducible component, equality of dimensions before and
after a cut means that the component lies in the imposed matched
kernel. The coordinate pair can still be removed. The stopping
dimension $r+1$ explains why terminal families can be nonlinear.

\begin{corollary}
\label{formal:surfaces}
A variety of dimension at most one has no nonzero normalized
formal exponential family. If $n\ge2$ and $\dim V\le2$, all nonzero
normalized formal exponential families are contained in the finitely many
$H_L\subseteq V$ with $L$ a rational line. For an irreducible surface, a
nonzero family exists if and only if $V=H_L$ for such a line.
\end{corollary}
\begin{proof}
The first assertion follows from the terminal dimensions.
For a surface, a positive-rank terminal branch has $r=1$ and
$W\subseteq G$ of dimension two, hence $W=G$.
Each $H_L$ so obtained is an irreducible surface contained in $V$,
and is therefore an irreducible component. There are finitely
many such components. Conversely, an integer vector spanning
$L$ gives the nonzero family $(at,\exp(at))$ on $H_L$.
\end{proof}

\subsection{Independent parameters and constants}

The number of symbols used as parameters need not equal the
number of independent directions of variation. The following
bound is elementary; its proof does not use the finite relation
lists or Ax's theorem.

\begin{lemma}\label{formal:independent}
Let $u_1,\ldots,u_r$ belong to
$(t_1,\ldots,t_\ell)K[[t_1,\ldots,t_\ell]]$, with
$\operatorname{char}K=0$. If their Jacobian has rank $r$ over the
fraction field, then substitution $U_i\mapsto u_i$ defines an
injective map
\[
 K[[U_1,\ldots,U_r]]\longrightarrow K[[t_1,\ldots,t_\ell]].
\]
The formal exponential graph $(U,\exp U)$ is Zariski dense in
$G^r$ over $K$.
\end{lemma}
\begin{proof}
The substitution kernel is stable under all $\partial/\partial U_i$:
differentiate a relation, apply the chain rule, and use the full
row rank of the Jacobian. A nonzero kernel element of minimum
order would have a nonzero partial derivative of smaller order.
A series of order zero is a unit and cannot belong to the kernel,
so the kernel is zero.

For density, a Laurent-polynomial relation on the graph would be
an identity
\[
 \sum_{b\in B}P_b(U)\exp(b\cdot U)=0
\]
with distinct integer vectors $b$ and polynomial coefficients.
Restrict to a rational line $U=aT$, choosing $a$ so that the
frequencies $b\cdot a$ are distinct and at least one nonzero
coefficient remains nonzero. Such a choice avoids finitely many
proper polynomial conditions. Distinct exponential series in
one variable are linearly independent over $K[T]$, as follows
by successive application of the operators
$d/dT-b\cdot a$. This is a contradiction.
\end{proof}

\begin{proposition}\label{formal:parameter-rank}
Let $V/K\subseteq G^n$ be a closed variety and let
$x\in(t_1,\ldots,t_\ell)K[[t_1,\ldots,t_\ell]]^n$ satisfy
$(x,\exp x)\in V$. If
\[
 \rho=\operatorname{rank}
       \left(\frac{\partial x_i}{\partial t_a}\right),
\]
then $2\rho\le\dim V$. In particular a family with $\ell$
independent directions requires $\dim V\ge2\ell$.
\end{proposition}
\begin{proof}
Choose $\rho$ input coordinates with independent differentials.
By Lemma~\ref{formal:independent}, their formal substitution is
injective and their paired exponential graph is Zariski dense
in $G^\rho$. The projection of $V$ onto those coordinate pairs
is therefore dominant. Thus $\dim V\ge2\rho$.
\end{proof}

\begin{corollary}
\label{formal:family-constants}
Suppose $\dim V\le3$ and $x$ is a normalized family as above with
$\partial x/\partial t_1\ne0$. If a fixed rational matrix $M$
satisfies
\[
 Mx=c(t_2,\ldots,t_\ell),
\]
then $c=0$.
\end{corollary}
\begin{proof}
Proposition~\ref{formal:parameter-rank} gives Jacobian rank at
most one. Every other parameter derivative of $x$ is therefore
a scalar multiple of $\partial x/\partial t_1$ over the fraction
field. Since $M\partial x/\partial t_1=0$, all parameter
derivatives of $c$ vanish. In characteristic zero this makes $c$
constant in $K$. Its value at the origin is zero.
\end{proof}

More generally, constants relative to one derivative can still
vary in the remaining parameters. From $Mx=c(t_2,\ldots,t_\ell)$,
a further rational relation $Ac=b(t_3,\ldots,t_\ell)$ pulls back
to $AMx=b$. When all parameter dependence has been removed,
normalization makes the final constant zero. Applying a theorem
to each intermediate tuple requires its own coefficient-field
and dimension hypotheses; the first relation alone does not
supply them. For instance, $s$ and $s+1$ are rationally independent
as functions, but dependent modulo constants.

The parameter-rank bound is sharp: in $G^{2r}$ the variety
$G^r\times\{\mathbf e_r\}$ has dimension $2r$ and contains
$x=(t_1,\ldots,t_r,0,\ldots,0)$. Nonlinear one-parameter families
remain possible on threefolds, as in
\eqref{geo:threefold}. A general statement about nonzero complex
basepoints does not follow by translating the rational-coefficient
formal theorem: the translation introduces the basepoint and its
exponential into the coefficients.

\subsection{Local complex exclusion and uniform counting}

\begin{corollary}\label{formal:local-complex}
Let $V/\Q\subseteq G^n$ have dimension $1\le d\le n$.
For the subspaces in Theorem~\ref{formal:elimination}, there is
a complex neighbourhood $U_V$ of $0$ such that
\[
 z\in U_V,\quad (z,e^z)\in V(\mathbb C)
 \quad\Longrightarrow\quad
 z\in\bigcup_j(L_j\otimes_{\Q}\mathbb C).
\]
Consequently any $z\in U_V$ with
$\ldim_{\Q}(z_1,\ldots,z_n)\ge d$ lies outside this intersection.
\end{corollary}
\begin{proof}
The analytic conclusion of Proposition~\ref{formal:transfer}
can be applied at every node of the finite elimination tree.
Unimodular changes and deletion of identity pairs preserve
analytic exponential germs. Shrinking the neighbourhood at its
finitely many nodes gives the asserted covering.
Each rational subspace of dimension at most $d-1$ imposes enough
independent rational equations to force rational rank at most
$d-1$ on every tuple it contains.
\end{proof}

\begin{theorem}
\label{formal:line-counting}
Fix $V$ and $L_j$ as in Corollary~\ref{formal:local-complex}, and
put $E_V=\bigcup_j(L_j\otimes_{\Q}\mathbb C)$.
There is an integer $B(V)$ such that for every real direction
$a\in\mathbb R^n\setminus E_V$,
\[
 \#\{\lambda\in\mathbb R:
             (\lambda a,e^{\lambda a})\in V(\mathbb C)\}
 \le B(V).
\]
For every fixed real $T>0$, there is an integer $B(V,T)$ such
that for every $a\in\mathbb C^n\setminus E_V$,
\[
 \#\left\{\lambda\in\mathbb C:
     (\lambda a,e^{\lambda a})\in V(\mathbb C),\
     |\operatorname{Im}(\lambda a_i)|\le T\ \text{for all }i
       \right\}\le B(V,T).
\]
Neither bound depends on $a$. No bound on the real parts is imposed.
\end{theorem}
\begin{proof}
For each allowed $a$, not all the entire functions
$F_i(\lambda a,e^{\lambda a})$ vanish identically. Otherwise the
normalized formal family $x=\lambda a$ would contradict
Theorem~\ref{formal:elimination}. Their common zero set in
$\mathbb C$ is therefore discrete.

For real $a$ and real $\lambda$, these zero sets form a definable
family in the o-minimal real exponential field. Definable discrete
fibres are finite, and uniform finiteness gives $B(V)$.
For complex variables, split coordinates into real and imaginary
parts and use
\[
 e^{u+iv}=e^u(\cos v+i\sin v).
\]
When $|v|\le T$, sine and cosine are restricted analytic functions.
The displayed tube and its intersection sets thus form a definable
family in $\mathbb R_{\mathrm{an},\exp}$, which is o-minimal
by \cite{DMM}. Its discrete fibres are finite and uniformly
bounded; see \cite[Corollary~2.26]{Starchenko}.
This gives $B(V,T)$.
\end{proof}

These statements concern a fixed variety. They give joint control
of formal families, local exclusion of complex points, and uniform
counts on nonexceptional lines. The neighbourhood in
Corollary~\ref{formal:local-complex} depends on $V$, and the
counting bounds permit isolated solutions. They do not assert a
new numerical transcendence theorem for a specified complex
exponential value. The finite rational exceptional data come
from Corollary~\ref{cor:fixed-depth}; the parameter-rank bound is
elementary, and uniform counting uses standard o-minimal
finiteness. Related differential uniformity is supplied by
\cite[Theorem~4.3]{Kirby}.

\appendix
\section{Moving rational coefficients}\label{app:moving}

The coefficient field in Theorem~\ref{thm:main} can be allowed to vary in
certain cases. Throughout this appendix, $\U$ is a nonprincipal ultrafilter
on a set of primes, $\E=\prod_p\Cp/\U$, and
\[
 x_i=[x_{i,p}],\qquad y_i=[\exp_p(x_{i,p})],\qquad
 v_p(x_{i,p})>\frac1{p-1}.
\]
The embedded field $\Q^{\U}\subset\E$ consists of classes of rational
sequences. Let $K\subset\Q^{\U}$ be a finitely generated field over $\Q$.
Thus a variety over $K$ is described by finitely many equations of standard
finite degree, although its rational coefficients may vary with $p$.
All linear ranks below are over the \emph{standard} field $\Q$.

\subsection{The coefficient-field loss}

Keep the coarsening from Section~\ref{sec:boundary}:
\[
 \alpha=\left[\frac1{p-1}\right],\qquad
 H_\alpha=\{\gamma:|\gamma|\le N\alpha
                  \text{ for some }N\in\Z_{>0}\},\qquad
 w_\infty=v\bmod H_\alpha.
\]
Set
\[
 k=Kw_\infty,\qquad
 \delta=\td_{\Q}K,\qquad \kappa=\td_{\Q}k,
 \qquad F=\acl_{\E}K(x,y).
\]
Let $\ell$ be the ordered rank of $w_\infty(F^\times)$, equivalently
the number of nontrivial rank-one stages in the valuation filtration of
$w_\infty|_F$; in particular, $\ell=0$ for the trivial valuation. Restriction
of an ordered valuation cannot increase its ordered rank, so
\[
 \ell\ge\operatorname{rank}(w_\infty|_K).
\]

\begin{proposition}\label{app:relative}
With this notation,
\begin{equation}\label{app:eq-relative}
 \ldim_{\Q}(x)
 \le \td_K K(x,y)+\delta-\kappa-\ell.
\end{equation}
Consequently, if $(x,y)\in V(\E)$ for a variety $V/K$ of dimension $d$,
then
\[
 \ldim_{\Q}(x)\le d+\delta-\kappa-\ell.
\]
\end{proposition}

\begin{proof}
Every element of $K^\times$ has original valuation in
${}^{*}\Z=\prod_p\Z/\U$, and
\[
 H_\alpha\cap{}^{*}\Z=\{0\}.
\]
Indeed, an integer bounded in absolute value by $N/(p-1)$ is zero for
$p>N+1$. The quotient map on value groups is therefore injective on
$v(K^\times)$ and preserves the sign of every nonzero value. Thus
$w_\infty|_K$ and $v|_K$ have the same valuation ring, maximal ideal,
and residue field:
\begin{equation}\label{app:eq-same-residue}
 k=Kw_\infty=Kv,\qquad
 \operatorname{rank}(w_\infty|_K)=\operatorname{rank}(v|_K).
\end{equation}
Here $Kv$ denotes the full residue field of the restricted valuation.
In particular, every nonzero residue in $k$ is represented by rational
$p$-adic units at $\U$-many primes. It follows that $k$ embeds in the
separated valuation domain $S$ of Section~\ref{sec:boundary}, is trivially
valued for its residual valuation, and is fixed by $\Phi$. The last
assertion follows because rational $p$-adic units reduce to elements of
$\mathbb F_p$, on which Frobenius is the identity.

The proof of Proposition~\ref{prop:boundary} therefore works over $k$.
Here are the details of the necessary change of base. Put
$b=\td_k k(X,Y)$, let $Z=\Phi(W)$, and select coordinates $Z_I$ forming a
transcendence basis of $k(Z)/k$, of cardinality $r$. For every nonzero
$P\in k[T_I]$,
\[
 \Phi(P(W_I))=P(Z_I)\ne0.
\]
The implication that positive boundary valuation forces vanishing under
$\Phi$ shows that $K_0=k(W_I)$ is trivially valued for the rank-one
boundary valuation. It has transcendence degree $r$ over $k$.
Choose a coefficient field $C$ containing $K_0$, and put
$L=k(\lambda,U,W,Z)$. Then
\[
 \td_C C(L)\le\td_{K_0}L\le b+1.
\]
Equation~\eqref{eq:boundary-log} and the same differential Ax argument
as in Proposition~\ref{prop:boundary} give
\begin{equation}\label{app:eq-boundary}
 \ldim_{\Q}(X)\le\td_k k(X,Y).
\end{equation}
In particular, extending the coefficient field does not change the
rational field over which Ax measures linear independence.

Apply Lemma~\ref{lem:valuative} to
$A=\operatorname{span}_{\Q}(x)\subset F$ and $w=w_\infty|_F$.
The exponential values of $A$ belong to $F$: after clearing a rational
denominator, each is a root of a monomial in the $y_i$.
The Taylor estimates established in the proof of
Theorem~\ref{thm:ultrarank} remain unchanged. Writing
$s=\dim_{\Q}\ker(A\to\overline A)$, the lemma yields
\[
 \td_{\Q}F\ge\td_{\Q}Fw+s+\ell.
\]
Since $k\subset Fw$ and $\overline A$ is spanned by $X$, equation
\eqref{app:eq-boundary} implies
\[
 \ldim_{\Q}(X)\le\td_{\Q}Fw-\kappa.
\]
Add these inequalities, use
$\ldim_{\Q}(x)=s+\ldim_{\Q}(X)$, and substitute
$\td_{\Q}F=\delta+\td_K K(x,y)$.
\end{proof}

The term $\ell$ includes layers with zero additive kernel. At such a
layer, a nonzero positive-valued element is transcendental over a
coefficient field, because algebraic extensions of trivially valued
fields are trivially valued. The transcendence-degree drop is therefore
at least one even when no additive direction disappears. This part of
Lemma~\ref{lem:valuative} is essential in the next result.

\subsection{One moving parameter}

\begin{theorem}\label{app:one-parameter}
Suppose $\td_{\Q}K\le1$. Then
\begin{equation}\label{app:eq-one-parameter}
 \ldim_{\Q}(x)\le\td_K K(x,y).
\end{equation}
In particular, if $(x,y)$ lies on a variety $V/K$ of dimension less than
$n$, its additive coordinates satisfy a nonzero standard rational
linear relation. No height or valuation bound on the coefficient
sequences is required.
\end{theorem}

\begin{proof}
If $w_\infty$ is trivial on $K$, reduction identifies $K$ with $k$, so
$\delta=\kappa$, and Proposition~\ref{app:relative} applies.
If it is nontrivial on $K$, then $\delta=1$: an algebraic extension of
$\Q$ cannot carry a nontrivial valuation extending the trivial valuation
on $\Q$. Moreover, $w_\infty|_F$ is nontrivial, whence $\ell\ge1$.
Thus $\delta-\kappa-\ell\le0$, and the same proposition proves the
claim.
\end{proof}

There is a uniform algebraic-family version. In particular, its finite
set of relations does not depend on a chosen sequence of parameter
values.

\Needspace{16\baselineskip}
\begin{corollary}\label{app:family}
Fix Laurent polynomials
\[
 f_1,\ldots,f_m\in
 \Q[T,X_1,\ldots,X_n,Y_1^{\pm1},\ldots,Y_n^{\pm1}],
\]
and let $V_t\subset(\Ga\times\Gm)^n$ be the common zero locus of
$f_j(t,X,Y)$. For each integer $0\le d<n$, there are $p_0(d)$ and a
finite set $\mathcal L_d$ of rational linear subspaces of $\Ga^n$, each
of dimension at most $d$, such that, for every prime $p>p_0(d)$, every
$t\in\Q$ with $\dim V_t\le d$, and every $x\in D_p^n$,
\[
 (x,\exp_p x)\in V_t(\Cp)
 \quad\Longrightarrow\quad
 x\in\bigcup_{L\in\mathcal L_d}L(\Cp).
\]
In particular, a finite set of standard rational hyperplanes works
simultaneously for all rational parameters with $\dim V_t<n$.
The same conclusions hold for coefficients given by fixed rational
functions of $t$, restricted to parameters where their denominators
are nonzero.
\end{corollary}

\begin{proof}
Fix $d<n$ and suppose the assertion fails. Enumerate the rational
linear subspaces of $\Ga^n$ of dimension at most $d$, repeating the zero subspace when $d=0$. Choose a strictly
increasing sequence of primes, rational parameters $t_p$, and exponential
points on fibers of dimension at most $d$, with the $j$th point avoiding
the first $j$ subspaces. Their ultraproduct lies in no standard rational
linear subspace of dimension at most $d$, so its additive coordinates
have rational linear rank greater than $d$. Put $t=[t_p]$ and
$K=\Q(t)$; then $\td_{\Q}K\le1$.

The ultraproduct fiber $V_t$ still has dimension at most $d$.
To justify this assertion, fiber dimension is constructible for the
fixed finite-type family over $\mathbb A^1_{\Q}$
\cite[Lemmas~37.30.2--37.30.3]{Stacks}, so the locus of parameters with
fiber dimension at most $d$ is described by a finite Boolean combination
of polynomial equations over $\Q$. These conditions transfer to $t$
by \L o\'s's theorem. Thus
$\td_K K(x,y)\le\dim V_t\le d$, contradicting
Theorem~\ref{app:one-parameter}. Taking $d=n-1$ and containing each
subspace in a rational hyperplane gives the stated hyperplane consequence.
Clearing the fixed parameter denominators proves the rational-function
version.
\end{proof}

\subsection{Several parameters of small height}\label{app:small-height}

\begin{corollary}\label{app:trivial}
If the original valuation is trivial on $K$, then
\[
 \ldim_{\Q}(x)\le\td_K K(x,y).
\]
A sufficient condition is that $K$ be generated by finitely many
$c_j=[c_{j,p}]\in\Q^{\U}$ satisfying
\[
 H(c_{j,p})=p^{o(1)},\qquad
 H(a/b)=\max\{|a|,|b|\}\quad\text{for coprime }a,b\in\Z.
\]
\end{corollary}

\begin{proof}
Triviality gives $\delta=\kappa$ in
Proposition~\ref{app:relative}. For the sufficient condition, evaluate
any fixed rational function in the generators and clear denominators.
Its numerator and denominator are integers of absolute size
$p^{o(1)}$. At sufficiently large primes where the value is defined
and nonzero, both nonzero integers have absolute size less than $p$,
and therefore neither is divisible by $p$. Every nonzero element of
$K$ consequently has valuation zero.
\end{proof}

For example, $c_p=\lfloor\log p\rfloor$ gives a genuinely varying
coefficient with this property. Requiring only that each displayed
coefficient be a $p$-adic unit is weaker than requiring triviality on
the field they generate.

For polynomial height bounds the restricted valuation need no longer be
trivial. Write $K=\Q(c_1,\ldots,c_m)$, with $c_j=[c_{j,p}]$, and suppose
that for some fixed $A\ge0$,
\begin{equation}\label{app:eq-height}
 H(1:c_{1,p}:\cdots:c_{m,p})\le p^A
 \quad\text{for $\U$-many primes.}
\end{equation}
The height here is the maximum absolute value of the primitive integral
homogeneous coordinates. Individual bounds $H(c_{j,p})\le p^{A_j}$
imply \eqref{app:eq-height} with $A=\sum_j A_j$, by taking the product
of their denominators; the individual exponent must not be silently
used as the common projective exponent.

\begin{proposition}
\label{app:abhyankar}
Assume \eqref{app:eq-height}. Then $v(K^\times)\subseteq\Z$, where
$\Z$ denotes the standard integers. Thus $v|_K$ is either trivial or
discrete of ordered and rational rank one. If it is trivial, or if it
satisfies Abhyankar equality
\begin{equation}\label{app:eq-abhyankar}
 \td_{\Q}K=\td_{\Q}Kv+1,
\end{equation}
then
\[
 \ldim_{\Q}(x)\le\td_K K(x,y).
\]
\end{proposition}

\begin{proof}
For each fixed polynomial $P\in\Q[T_1,\ldots,T_m]$ of degree $D$,
clearing its coefficients and the common coordinate denominator writes
$P(c_p)=N_p/(L B_p^D)$, where $L$ is fixed and
$|N_p|\le C_Pp^{AD}$, $1\le B_p\le p^A$. If $P(c)\ne0$, both
$v_p(N_p)$ and $v_p(B_p)$ range over fixed finite sets for $\U$-many
primes. Hence $v(P(c))$ is a standard integer. Every element of
$K^\times$ is a quotient of two nonzero polynomial values, proving the
first claim. This is also the valuation-interval argument of
\cite[Proposition~1.1]{BleybelHeight}.

By \eqref{app:eq-same-residue}, the coarsening has the same residue
field and the same ordered rank on $K$. If $v|_K$ is trivial, then
$\delta=\kappa$. If it is nontrivial and \eqref{app:eq-abhyankar}
holds, then $\delta-\kappa=1$ and $\ell\ge1$. In both cases
$\delta-\kappa-\ell\le0$, so Proposition~\ref{app:relative} proves
the rank bound.
\end{proof}

\begin{corollary}\label{app:finite-residue}
Assume \eqref{app:eq-height} and $[Kv:\Q]<\infty$. Then
$\td_{\Q}K\le1$ and
\[
 \ldim_{\Q}(x)\le\td_K K(x,y).
\]
\end{corollary}

\begin{proof}
We give a direct proof of $\td_{\Q}K\le1$
(cf.~\cite[Theorem~1.2]{BleybelHeight}) and then apply
Theorem~\ref{app:one-parameter}. Put $s=[Kv:\Q]$ and let $W_D$ be the
$\Q$-vector space of values $P(c)$ for $P\in\Q[T_1,\ldots,T_m]$ of total
degree at most $D$. With $B_p$ as in the proof of
Proposition~\ref{app:abhyankar}, set $\beta=[v_p(B_p)]\in\Z$. For every
nonzero $w=P(c)\in W_D$, writing $P(c_p)=N_p/(L B_p^D)$ with $L$ fixed
and $|N_p|\le C_P p^{AD}$ yields $0\le v_p(N_p)\le\lfloor AD\rfloor$ for
all sufficiently large primes in the $\U$-set (since
$v_p(N_p)\ge\lfloor AD\rfloor+1$ would force
$p^{\lfloor AD\rfloor+1-AD}\le C_P$), and hence
\[
 -D\beta \le v(w) \le \lfloor AD\rfloor - D\beta,
 \qquad v(w)+D\beta\in\{0,1,\ldots,\lfloor AD\rfloor\}.
\]
Filtering $W_D$ by the standard integer values of $v$, each nonempty
graded piece embeds $\Q$-linearly into $Kv$ upon dividing by an element
of that valuation and reducing, so
$\dim_{\Q}W_D\le s(\lfloor AD\rfloor+1)$. If $\td_{\Q}K\ge2$, two
algebraically independent generators among $c_1,\ldots,c_m$ would yield
$\binom{D+2}{2}$ linearly independent monomials in $W_D$, contradicting
this linear bound for large $D$. Thus $\td_{\Q}K\le1$.
\end{proof}

The word \emph{full} is essential: the residues of the displayed
coefficients may generate a strictly smaller field. For example,
\cite[Example~2.6]{BleybelHeight} constructs two polynomial-height
coefficients with displayed residues both equal to $1$, although their
full residue field has transcendence degree one. Their coefficient field
has transcendence degree two and satisfies
\eqref{app:eq-abhyankar}, so Proposition~\ref{app:abhyankar} applies.

\subsection{The unrestricted obstruction and the arithmetic question}\label{app:question}

Unrestricted moving coefficients do not satisfy the standard-character
conclusion, even with degree one and fixed positive depth. For odd
primes put
\[
 c_p=1+p,\qquad a_p=1+p^2,\qquad
 b_p=a_p^{c_p},\qquad t_p=\log_p(a_p).
\]
Then $v_p(t_p)=2$, and the rational affine line
\begin{equation}\label{app:eq-line}
 X_2=c_pX_1,\qquad Y_1=a_p,\qquad Y_2=b_p
\end{equation}
contains the exponential point
\[
 (t_p,c_pt_p,a_p,b_p).
\]
All nonzero displayed coefficients in the defining equations are
$p$-adic units. Nevertheless, for any nonzero fixed
$(q_1,q_2)\in\Z^2$,
\[
 q_1t_p+q_2c_pt_p=(q_1+q_2(1+p))t_p
\]
vanishes at at most one prime. No finite set of standard rational
hyperplanes covers these points at all sufficiently large primes.

This example has precisely two coefficient parameters. If
$C=[c_p]$ and $B=[b_p]$, then $[a_p]=1+(C-1)^2$ and the coefficient
field is $\Q(C,B)$, of transcendence degree two over $\Q$.
Indeed, $C$ is transcendental, and $b_p$ grows faster in the ordinary
absolute value than every fixed power of $p$. In any nonzero polynomial
$P(c_p,b_p)$, the term of highest $b_p$-degree therefore dominates the
others for large $p$, after its nonzero polynomial coefficient in
$c_p$ is evaluated. Thus $P(C,B)\ne0$.
There is no contradiction with Theorem~\ref{app:one-parameter}.
The tuple remains dependent over $\Q^{\U}$, through
$x_2-Cx_1=0$. Accordingly, the example does not disprove a statement
allowing rational relation vectors to vary with the prime.

This example is outside the polynomial-height hypothesis
\eqref{app:eq-height}: $H(b_p)=(1+p^2)^{p+1}$ exceeds every fixed
power of $p$. No calculation of its full residue field is needed for
the counterexample. In particular, it gives no counterexample to the
polynomial-height case.

The sufficient valuation-theoretic condition for that case is the
following precise arithmetic question. Given a finitely generated field
$K=\Q(c_1,\ldots,c_m)\subset\Q^{\U}$ with a generating tuple satisfying
\eqref{app:eq-height}, and with $v|_K$ nontrivial, must
\[
 \td_{\Q}K=1+\td_{\Q}Kv?
\]
This is \cite[Question~7.1]{BleybelHeight}. Its version with the additional
hypothesis that $Kv/\Q$ is finitely generated is
\cite[Question~7.2]{BleybelHeight}. The two questions must be distinguished:
an infinite algebraic residue field falls within the first and outside
the second. Corollary~\ref{app:finite-residue} settles the finite-residue
case, whereas polynomial height alone has not been proved to force the
equality in general.

An affirmative answer to the general arithmetic question would imply
the no-loss exponential rank bound by Proposition~\ref{app:abhyankar}.
Conversely, a failure of that rank bound under
\eqref{app:eq-height} would require a coefficient valuation with
positive transcendence defect: triviality is already sufficient, and
in the nontrivial case $\ell\ge1$, so \eqref{app:eq-relative} forces
$\delta-\kappa>1$. This necessity does not establish an equivalence:
a coefficient field with defect need not supply exponential points
violating the rank bound.

The digit formulation remains useful. Several one-digit coefficients
$0\le c_{j,p}<p$ have common height at most $p$, but need not generate
a trivially valued field: $c_p=p-1$ gives $c+1=[p]$ of positive
valuation. More generally, \cite[Proposition~4.1 and Lemma~4.2]{BleybelHeight}
reduce the general arithmetic question for polynomial-height fields to
fields generated by $\pi=[p]$ and finitely many one-digit elements.
That reduction does not preserve a separate finite-generation assumption
on the residue field. The linear-growth counterexample of
\cite[Theorem~5.1]{BleybelHeight} is purely valuation-theoretic; its
realization by polynomial-height rational sequences is not established.
Thus it does not settle either the arithmetic question or the moving-
coefficient exponential problem.

\section{The Artin--Hasse comparison}\label{app:artin-hasse}

The Artin--Hasse series
\[
 \operatorname{AH}_p(T)
 =\exp\left(\sum_{r\ge0}\frac{T^{p^r}}{p^r}\right)
 \in 1+T\Z_p[[T]]
\]
converges whenever $v_p(T)>0$. Its coefficients through degree $p-1$
are $1/k!$; see~\cite[Theorem~2.1 and the following expansion]{ConradAH}.

\Needspace{8\baselineskip}
For nonzero $a=[a_p]$ with $v(a)>0$, put
$A(a)=[\operatorname{AH}_p(a_p)]$. Integrality and these initial
coefficients give, for every standard $N\ge0$,
\begin{equation}\label{eq:AH-taylor}
 v\left(A(a)-\sum_{k=0}^N\frac{a^k}{k!}\right)=(N+1)v(a).
\end{equation}
Indeed, for $p>N+1$, the first omitted coefficient is a unit and every
subsequent term has strictly larger valuation.

These estimates recover a precise rank-one version of the Taylor
identification proposed in the earlier paper. Fix $\gamma=v(a)>0$, and set
\begin{align*}
 H_\gamma&=\{\eta:|\eta|\le m\gamma\text{ for some }m\in\N\},\\
 \Delta_\gamma&=\{\eta\in H_\gamma:
    m|\eta|<\gamma\text{ for every }m\ge1\}.
\end{align*}
Take the residue field $M=\E(v\bmod H_\gamma)$, with its induced
valuation $v_H$, and equip $M$ with the rank-one valuation
$u=v_H\bmod\Delta_\gamma$. The images $b,e$ of $a,A(a)$ are
defined, $u(b)>0$, and~\eqref{eq:AH-taylor} descends to the corresponding
Taylor inequalities for $b,e$. Lemma~\ref{lem:taylor-identification}
therefore gives $\iota(e)=\exp(\iota(b))$ in a compatible Hahn
embedding of $(M,u)$. This assertion concerns the rank-one residue field,
and does not identify $A$ with a formal exponential on the original
ultraproduct.

In fact, no single valued-field embedding can make that identification for every
positive-valued argument. Let $a=[p]$. At every odd prime,
\[
 \log_p\frac{\operatorname{AH}_p(2p)}
                  {\operatorname{AH}_p(p)^2}
 =\sum_{r\ge1}(2^{p^r}-2)p^{p^r-r}\ne0.
\]
The first summand has valuation
$p-1+v_p(2^p-2)<2p-1$, whereas every later summand has valuation
at least $p^2-2$. The displayed logarithmic identity is valid because
$p,2p\in D_p$; see~\cite[Theorem~2.4]{ConradAH}.
Thus $A(2a)\ne A(a)^2$, contradicting the identity that a simultaneous
identification with the formal exponential would impose.

The Artin--Hasse series consequently supplies exact Taylor estimates on
a larger domain and a useful comparison with the rank-one argument.
It is not an additive-to-multiplicative homomorphism, so it cannot directly
replace the homomorphism in Lemma~\ref{lem:valuative} or the ordinary
exponential in the proof at the convergence boundary.

There is also a direct scalar consequence of integrality.

\begin{proposition}
\label{prop:AH-scalar}
For every nonzero $P\in\Q[X,Y]$, all sufficiently large primes satisfy
\[
 P(a,\operatorname{AH}_p(a))\ne0
 \qquad\text{for every }a\in\Cp\text{ with }0<v_p(a)<\infty.
\]
\end{proposition}
\begin{proof}
The formal series $P(T,e^T)$ is nonzero. Let $m$ be its first
nonzero degree, with coefficient $c_m\in\Q^\times$. For $p>m$
outside the finitely many primes dividing the denominators of the
coefficients of $P$ or the numerator or denominator of $c_m$,
the series $P(T,\operatorname{AH}_p(T))$ has integral coefficients,
vanishes through degree $m-1$, and has unit coefficient $c_m$
in degree $m$. At every nonzero argument of positive valuation,
its degree-$m$ term is the unique term of least valuation.
\end{proof}

This scalar statement applies on the whole Artin--Hasse convergence
disc. Its elementary proof does not require a global compatibility
between transported and formal exponentiation.

The comparison in Section~\ref{subsec:tilting} suggests seeking an
intrinsic description of boundary corrections for suitably uniform
families of formal-group logarithms. The abelian case treated here already
provides a correction through the restricted $p$-power matrix.
For Lubin--Tate families, a further rank theorem would have to specify
the local residue cardinality, the uniformizer, and the endomorphism ring,
and prove a compatible differential transcendence inequality together
with uniform control of the correction as the prime varies.
For Artin--Hasse, a Witt-vector formulation would also have to replace
the scalar homomorphism property that fails above. These are proposed
extensions, not consequences of tilting alone; an unqualified extension
of the same rank bound to all formal groups is false, as the additive
formal group has $\operatorname{Exp}(T)=T$.

\section{Finite jets and algebraic strata for nilpotent contact}
\label{app:finite-jets}

This appendix gives a direct analysis of one-parameter contact under
nilpotence of the reduced restricted-power operation. The result controls
the entire universal convergence disc by finitely many differential jets.
For fixed rational data, these jets give a finite algebraic stratification
on which root counts are polynomial in the residue characteristic. All
counts in this appendix include multiplicity unless simplicity is stated
explicitly.

\subsection{Fixed data and the finite-jet theorem}

Let $G/\Q$ be a smooth commutative algebraic group, let $D$ be a fixed
invariant vector field, and let $F(T,P)$ be a rational function regular
near $q=(0,e)$ in $\mathbb A^1\times G$. Put
\begin{equation}\label{fj:flow}
 \delta=\partial_T+D,\qquad
 f(T)=F\bigl(T,\operatorname{Exp}_G(TD)\bigr)
     =\sum_{n\ge0}b_n\frac{T^n}{n!},\qquad
 b_n=(\delta^nF)(q).
\end{equation}
Assume that $f$ has finite order $m\ge1$ at zero. Spread the group,
vector field, function and point over $R=\Z[1/N]$, enlarging $N$ so
that $b_m$ is a unit. Applying integral derivations to the local
coordinate algebra shows that
\[
 b_n\in R\quad\text{for every }n\ge0.
\]
Thus one finite set of bad primes suffices for all coefficients. A
denominator in $F$ may be inverted after ensuring that its value at
$q$ is a unit.

Fix a remaining good prime $p>m+1$. We write $f_p$ for the analytic
series obtained from \eqref{fj:flow}, and retain the notation
\[
 \alpha_p=\frac1{p-1},\qquad
 D_p=\{T\in\Cp:v_p(T)>\alpha_p\}.
\]
The factorial coefficient bound proves convergence on $D_p$. The
coefficients lie in the unramified field $\Q_p$; the roots are allowed
to lie anywhere in $\Cp$, without a ramification bound.

The notation $\overline D^{[p^h]}$ means the $h$-fold restricted
power of the reduced invariant field; as a differential operator, it is
its $p^h$-th iterate. If
\begin{equation}\label{fj:nilpotence}
 \overline D^{[p^h]}=0
 \qquad(h\ge1),
\end{equation}
then commutation with $\partial_T$ and
$\partial_T^p=0$ in characteristic $p$ give
$\overline\delta^{p^h}=0$. In particular,
\begin{equation}\label{fj:tail-divisibility}
 b_n\in p\Z_p\qquad(n\ge p^h).
\end{equation}
Write $s_p(n)$ for the sum of the base-$p$ digits of $n$.

\begin{theorem}\label{fj:finite-jets}
Under \eqref{fj:nilpotence}, the Newton-polygon segments corresponding to
nonzero roots of $f_p$ in $D_p$ are exactly the segments of slope
$-r<-\alpha_p$ in the lower convex hull of
\begin{equation}\label{fj:points}
 (m,0),\qquad
 \left(n,-\frac{n-s_p(n)}{p-1}\right)
 \quad
 \substack{m<n<p^h,\ s_p(n)<m,\ \overline b_n\ne0}.
\end{equation}
A segment of horizontal length $d$ contributes exactly $d$ roots of
valuation $r$, counted with multiplicity.

Let $\mathcal I_p$ be the set of indices displayed in
\eqref{fj:points}, including $m$, and set
\begin{equation}\label{fj:first-minimum}
 s=\min_{n\in\mathcal I_p}s_p(n),\qquad
 K=\min\{n\in\mathcal I_p:s_p(n)=s\}.
\end{equation}
There are exactly $K-m$ nonzero roots in $D_p$, and exactly $K$
roots if the origin is included. Moreover,
\begin{equation}\label{fj:count-bound}
 K\le\max\{m,(m-1)p^{h-1}\}.
\end{equation}
There are at most $m-1$ distinct valuations of nonzero roots.
\end{theorem}

\begin{proof}
For $r=\alpha_p+\varepsilon$, where $\varepsilon>0$, Legendre's
formula gives, for each nonzero coefficient with $n>m$,
\begin{equation}\label{fj:comparison}
 v_p\left(b_n\frac{T^n}{n!}\right)-mr
 =v_p(b_n)+\frac{s_p(n)-m}{p-1}+(n-m)\varepsilon
 \qquad(v_p(T)=r).
\end{equation}
If $b_n\in p\Z_p$, the right side is at least
\[
 1+\frac{1-m}{p-1}+(n-m)\varepsilon>0.
\]
If $b_n$ is a unit and $s_p(n)\ge m$, it is again positive.
Equation~\eqref{fj:tail-divisibility} therefore shows that every omitted
term has strictly greater valuation than the degree-$m$ term throughout
$D_p$. For the remaining terms, the coefficient valuation is precisely
$-v_p(n!)=-(n-s_p(n))/(p-1)$, while the degree-$m$ coefficient is a
unit. This proves that \eqref{fj:points} gives every relevant Newton
segment. The Newton-polygon theorem on closed discs strictly inside
$D_p$ \cite[Theorem~3.9]{Benedetto} gives the valuation and
multiplicity assertion. All such
segments form a finite set, so exhaustion by these closed discs loses no
roots.

For the total count, apply the shear and positive rescaling
\begin{equation}\label{fj:shear}
 (x,y)\longmapsto\bigl(x,(p-1)y+x\bigr).
\end{equation}
The points in \eqref{fj:points} become
\[
 (m,m),\qquad(n,s_p(n)).
\]
The transformation preserves the lower hull and turns a slope $-r$
into $1-(p-1)r$. Hence the roots inside $D_p$ correspond precisely
to the negative-slope part of this transformed hull. It starts at
$(m,m)$ and ends at $(K,s)$, the first point with minimum ordinate.
Its total horizontal length is $K-m$. The origin has multiplicity
$m$, proving the total count.

If $s=m$, the only point needed is $(m,m)$, and $K=m$. If
$s<m$, the base-$p$ digits of $K<p^h$ sum to at most $m-1$;
therefore $K\le(m-1)p^{h-1}$. Finally, along successive negative-slope
segments the positive integer ordinates decrease strictly, starting at
$m$. There are at most $m-1$ such segments.
\end{proof}

The coefficient residues in this theorem are differential jets of bounded
order. Indeed, for
$n=\sum_{i=0}^{h-1}n_ip^i$, put
\[
 E_0=\overline\delta,\qquad
 E_i=\overline D^{[p^i]}\quad(1\le i<h).
\]
These operators commute, and
\begin{equation}\label{fj:jet-identity}
 \overline b_n=
 \bigl(E_0^{n_0}E_1^{n_1}\cdots E_{h-1}^{n_{h-1}}\overline F\bigr)(q).
\end{equation}
Only indices with $\sum_i n_i<m$ and at least one nonzero higher
digit can occur in \eqref{fj:points}. Their number is at most
\begin{equation}\label{fj:jet-number}
 \binom{m+h-1}{h}-m,
\end{equation}
independently of $p$. In particular, restricted-power nilpotence turns
the infinite Taylor expansion into a bounded collection of ordinary
differential jets in the directions $E_i$. The integer $h$ here is a
nilpotence index of the restricted-power operation, not the height of a
formal group.

\subsection{The first nilpotent case and cubic contact}

Suppose that
\[
 E=\overline D^{[p]}\ne0,\qquad E^{[p]}=0.
\]
Then $h=2$ applies. For $n=kp+j<p^2$,
\[
 \overline b_{kp+j}=(\overline\delta^jE^k\overline F)(q).
\]
The relevant pairs have $k\ge1$ and $k+j<m$, and their Newton
points are $(kp+j,-k)$. At cubic contact, only three residue jets
remain.

\begin{corollary}\label{fj:cubic}
Assume $m=3$ and $p>4$, and put
\[
 A=(E\overline F)(q),\qquad
 B=(\overline\delta E\overline F)(q),\qquad
 C=(E^2\overline F)(q).
\]
The nonzero roots of $f_p$ in $D_p$ are described by the following
table. Every root in the first three rows is simple.
\begin{center}
\small
\renewcommand{\arraystretch}{1.25}
\begin{tabular}{lll}
\hline
Residue condition & Number of roots & Valuation \\
\hline
$A\ne0$ & $p-3$ & $1/(p-3)$ \\
$A=0,\ B\ne0$ & $p-2$ & $1/(p-2)$ \\
$A=B=0,\ C\ne0$ & $2p-3$ & $2/(2p-3)$ \\
$A=B=C=0$ & $0$ & --- \\
\hline
\end{tabular}
\end{center}
\end{corollary}

\begin{proof}
The possible points beyond $(3,0)$ are
\[
 (p,-1),\qquad(p+1,-1),\qquad(2p,-2),
\]
present exactly when $A$, $B$, and $C$, respectively, are
nonzero. If $A\ne0$, the first of these dominates the other two
throughout $D_p$. If $A=0$ and $B\ne0$, the degree-$2p$ term
is strictly dominated by the degree-$p+1$ term, since
\[
 (2pr-2)-((p+1)r-1)=(p-1)r-1>0.
\]
Thus the relevant segment has endpoints at degrees $(3,p)$,
$(3,p+1)$, or $(3,2p)$ in the first three cases. Its horizontal
length and negative slope give the table by
Theorem~\ref{fj:finite-jets}.

Scaling $T$ to the indicated valuation leaves only the two endpoint
monomials in the initial polynomial; after factoring out $T^3$, one
obtains a binomial of degree $p - 3$, $p - 2$, or $2p - 3$, each
prime to $p$. Its nonzero residue roots are therefore simple and lift
uniquely by Hensel's lemma, while if all three jets vanish there can be
no nonzero root.
\end{proof}

In particular, vanishing of the first transverse pairing does not settle
higher contact, as the next two jets can yield different counts on
different annuli; note also that simplicity here depends on the specific
binomials above rather than on nilpotence alone.

\subsection{A fixed algebraic stratification}

Return to fixed rational data as in \eqref{fj:flow}, and write
$g=\dim G\ge1$. Choose a rational basis $D_1,\ldots,D_g$ of
invariant fields and a fixed column $a=(a_1,\ldots,a_g)^t$ such that
$D=\sum_j a_jD_j$. Enlarge $N$ so that this basis and all its
coefficients are integral over $R=\Z[1/N]$.

At a good prime, define the restricted-power matrix using column vectors:
\begin{equation}\label{fj:matrix}
 \overline D_j^{[p]}=\sum_i(H_p)_{ij}\overline D_i.
\end{equation}
We restrict to primes at which $H_p^g=0$. Since the fixed rational
data reduce over $\mathbb F_p$, the restricted-power operation is
linear on their $\mathbb F_p$-rational span, and
\begin{equation}\label{fj:iterated-matrix}
 \overline D^{[p^i]}=
 \sum_j(H_p^ia)_j\overline D_j\qquad(i\ge1).
\end{equation}
The use of $\mathbb F_p$ here is essential: over a larger residue
field, iterating a semilinear operation would involve Frobenius-twisted
matrix products.

Let $\mathcal N_g$ be the closed locus $H^g=0$ in the affine
space of $g\times g$ matrices over $R$. This is an ambient parameter
space; its points need not all occur as reductions of the fixed group.
Consider the finite set
\begin{equation}\label{fj:digit-set}
 \mathcal D=
 \left\{d\in\Z_{\ge0}^{g}:
     \sum_{i=0}^{g-1}d_i<m,\quad\sum_{i=1}^{g-1}d_i>0\right\}.
\end{equation}
For $d\in\mathcal D$, define
\[
 s_d=\sum_i d_i,\qquad
 n_d(X)=\sum_{i=0}^{g-1}d_iX^i,
\]
and the polynomial in the matrix entries
\begin{equation}\label{fj:jet-polynomial}
 P_d(H)=
 \left[
  \delta^{d_0}
  \prod_{i=1}^{g-1}
  \left(\sum_j(H^ia)_jD_j\right)^{d_i}F
 \right](q).
\end{equation}
The entries of $H$ are constant parameters for the differential
operators in this expression. Commutation of invariant fields removes
any ordering ambiguity. Thus $P_d\in R[H_{ij}]$; it uses derivatives
of total order $s_d<m$, and
\begin{equation}\label{fj:polynomial-degree}
 \deg_H P_d\le\sum_{i=1}^{g-1}i d_i
 \le(g-1)(m-1).
\end{equation}

\begin{theorem}
\label{fj:stratification}
There is a finite partition of $\mathcal N_g$ into locally closed
subsets over $R$, called strata, with the following properties. At every good prime
$p>m+1$ with $H_p^g=0$, the stratum containing $H_p$ determines
the complete Newton-polygon data for the nonzero roots of $f_p$ in
$D_p$.
\begin{enumerate}
\item On each stratum, the number of nonzero roots is a fixed integer
polynomial in $p$, of degree at most $g-1$.
\item After a further finite prime threshold, the distinct root
valuations on each stratum are given by a fixed finite list of rational
functions in $p$. Their multiplicities are integer polynomials in
$p$, of degree at most $g-1$.
\end{enumerate}
The additional threshold can be chosen simultaneously for all strata,
depending only on $g$ and $m$. There are at most
\begin{equation}\label{fj:strata-bound}
 2^{\binom{m+g-1}{g}-m}
\end{equation}
strata, at most $m-1$ distinct root valuations, and at most
\begin{equation}\label{fj:uniform-root-bound}
 \max\{m,(m-1)p^{g-1}\}-m
\end{equation}
nonzero roots, counted with multiplicity.
\end{theorem}

\begin{proof}
For each subset $S\subseteq\mathcal D$, take the locally closed locus
\begin{equation}\label{fj:strata}
 \mathcal S_S=
 \{H\in\mathcal N_g:
   P_d(H)\ne0\ (d\in S),\quad P_d(H)=0\ (d\notin S)\}.
\end{equation}
These loci partition $\mathcal N_g$; empty ones may be discarded.
For $p>m+1$, every entry of $d$ is less than $p$, so the
base-$p$ digits of $n_d(p)$ are exactly $d$. Equations
\eqref{fj:jet-identity} and \eqref{fj:iterated-matrix} imply
\begin{equation}\label{fj:residue-polynomial}
 \overline b_{n_d(p)}=P_d(H_p).
\end{equation}
Moreover, $H_p^g=0$ implies
$\overline\delta^{p^g}=0$. By Theorem~\ref{fj:finite-jets}, if
$H_p\in\mathcal S_S(\mathbb F_p)$, the entire relevant set of
coefficient points is
\begin{equation}\label{fj:stratum-points}
 (m,0),\qquad
 \left(n_d(p),-\frac{n_d(p)-s_d}{p-1}\right)
 \quad(d\in S).
\end{equation}
Hence the vanishing pattern alone determines the required polygon.
The nonzero residues affect its residual polynomials but not its slopes
or horizontal lengths.

If $S$ is empty, the number of nonzero roots is zero. Otherwise let
$s=\min_{d\in S}s_d$, and among the digit vectors of weight $s$
choose $d_*$ which is smallest when the digits are compared from the
highest place to the lowest. This ordering is independent of $p>m$.
The index in \eqref{fj:first-minimum} is therefore
$K=n_{d_*}(p)$, and the number of nonzero roots is
\begin{equation}\label{fj:count-polynomial}
 n_{d_*}(p)-m.
\end{equation}
This proves the first assertion, including the degree bound.

For the full list of valuations, apply the shear \eqref{fj:shear} to
\eqref{fj:stratum-points}. The resulting points are
\begin{equation}\label{fj:sheared-stratum}
 (m,m),\qquad(n_d(p),s_d)\quad(d\in S).
\end{equation}
Their abscissas are integer polynomials in $p$, and their ordinates
are fixed integers. Every orientation determinant of a triple of these
points is consequently an integer polynomial in $p$. Each such
polynomial either vanishes identically or has constant sign for all
sufficiently large real $p$. There are only finitely many triples in
the full candidate set. A single bound, depending only on $g,m$,
therefore makes the lower-hull combinatorics constant for every subset
$S$. Identical vanishing gives a permanent collinearity, which is
handled by combining collinear edges.

Consider a negative-slope edge of this stabilized hull, with endpoints
$(n(p),s)$ and $(n'(p),s')$, where $n'(p)>n(p)$ and $s'<s$.
The associated roots have valuation
\begin{equation}\label{fj:valuation-function}
 r(p)=\frac1{p-1}
      +\frac{s-s'}{(p-1)(n'(p)-n(p))},
\end{equation}
and total multiplicity $n'(p)-n(p)$. Include
$(n(p),s)=(m,m)$ when the initial point is an endpoint. These are,
respectively, a rational function and an integer polynomial in $p$,
and the latter has degree at most $g-1$.

Finally, $|\mathcal D|=\binom{m+g-1}{g}-m$, which proves
\eqref{fj:strata-bound}. The remaining uniform bounds follow from
Theorem~\ref{fj:finite-jets} with $h=g$.
\end{proof}

\begin{remark}\label{fj:scope}
The strata classify those primes whose actual restricted-power matrix
belongs to the indicated locus; the theorem makes no assertion about
which strata occur, or how frequently. The root counts are geometric
counts in $\Cp$, with multiplicity. Simplicity requires additional
information about edge polynomials, as in Corollary~\ref{fj:cubic}.
The result supplies algebraic control by fixed differential jets and
Newton geometry; no motivic integration statement is needed for it.
\end{remark}

\section*{Acknowledgement}

Large language models were used during the preparation and revision of
this manuscript to refine arguments, check details, and assist with
exposition; the author reviewed and assumes full responsibility for all
results.

\end{document}